\documentclass{hybridart}
\usepackage[normalem]{ulem}
\usepackage{lipsum}
\usepackage{amsfonts}
\usepackage{graphicx}
\usepackage{epstopdf}
\usepackage{algorithmic}
\usepackage{amsmath}
\usepackage{mathabx}
\usepackage{float}
\ifpdf
  \DeclareGraphicsExtensions{.eps,.pdf,.png,.jpg}
\else
  \DeclareGraphicsExtensions{.eps}
\fi

\newsiamremark{remark}{Remark}
\newsiamremark{hypothesis}{Hypothesis}
\crefname{hypothesis}{Hypothesis}{Hypotheses}
\newsiamthm{claim}{Claim}

\headers{Block HLSH}{M. Martínez Aguilar, and L. Grigori}

\title{Block leverage score homogenizers for parallel, optimal-dimension subspace embeddings \thanks{
This work was funded by the European Research Council (ERC) under the European Union’s Horizon 2020 research and innovation program (grant agreement No 810367)}}

\author{Mariana Martínez Aguilar\thanks{Institute of Mathematics, EPFL, Lausanne, Switzerland (mariana.martinezaguilar@epfl.ch)}
\and Laura Grigori\thanks{Institute of Mathematics, EPFL, Lausanne, and PSI Center for Scientific Computing, Theory and Data, Villigen PSI, Switzerland (laura.grigori@epfl.ch)} }

\usepackage{amsopn}

\makeatletter
\newcommand*{\addFileDependency}[1]{% argument=file name and extension
  \typeout{(#1)}% latexmk will find this if $recorder=0 (however, in that case, it will ignore #1 if it is a .aux or .pdf file etc and it exists! if it doesn't exist, it will appear in the list of dependents regardless)
  \@addtofilelist{#1}% if you want it to appear in \listfiles, not really necessary and latexmk doesn't use this
  \IfFileExists{#1}{}{\typeout{No file #1.}}% latexmk will find this message if #1 doesn't exist (yet)
}
\makeatother

\nolinenumbers
\usepackage{dirtytalk}
\usepackage{subcaption}
\usepackage{float}
\usepackage[dvipsnames]{xcolor}

\newcommand\R{{\ensuremath{\mathbb{R}}}}                  % Real numbers
\newcommand\N{{\ensuremath{\mathbb{N}}}}                  % Natural numbers
\newcommand\Prob[1]{{\ensuremath{\mathbb{P}\left(#1\right)}}}        % Probability
\newcommand\ExV[1]{{\ensuremath{\mathbb{E}\left[#1\right]}}}         % Expected value
\newcommand\var[1]{{\ensuremath{\mathbb{\text{var}}\left(#1\right)}}}         % Variance
\newcommand\cov[1]{{\ensuremath{\mathbb{\text{cov}}\left(#1\right)}}}         % Covaricne
\newcommand\bigO[1]{{\ensuremath{\mathcal{O}\left(#1\right)}}}       % Big O
\newcommand\bigOTilde[1]{{\ensuremath{\tilde{\mathcal{O}}\left(#1\right)}}}       % Big O tilde (ignores logarithmic factors)
\newcommand\bigOmega[1]{{\ensuremath{\Omega\left(#1\right)}}}       % Big Omega (asymptotic lower bound)
\newcommand\setOrth[1]{{\ensuremath{\text{O}\left(#1\right)}}}       % Big O
\newcommand\tr[1]{{\ensuremath{\text{tr}\left(#1\right)}}}           % Trace operator
\newcommand\diag[1]{{\ensuremath{\text{diag}\left(#1\right)}}}       % diagonal operator
\newcommand\spec[1]{{\ensuremath{\text{spec}\left(#1\right)}}}         % spectrum
\newcommand\expP[1]{{\ensuremath{\text{exp}\left(#1\right)}}}         % exponential
\newcommand\sphere[2]{{\ensuremath{\mathcal{S}^{ #1 }_{ #2 } } }} % #1 dimensional sphere with radius #2
\newcommand\ball[2]{{\ensuremath{\mathcal{B}^{ #1 }_{ #2 } } }} % #1 dimensional ball with radius #2
\newcommand\unif[1]{{\ensuremath{\text{Unif}\left( #1 \right) } }} % # Uniform distribution
\newcommand{\kron}{\otimes}    % kronecker product

\newcommand\qr[1]{{\ensuremath{\text{qr}\left(#1\right)}}}         % augmented operator

\DeclareMathOperator{\arctantwo}{arctan2}

\usepackage{aliascnt}
\makeatletter
\newcommand{\aliasthm}[4]{% #1 environment, #2 style, #3 name, #4 plural
  \expandafter\let\csname #1\endcsname\@undefined
  \expandafter\let\csname end#1\endcsname\@undefined
  \newaliascnt{#1}{theorem}%
  \theoremstyle{#2}%
  \newtheorem{#1}[#1]{#3}%
  \aliascntresetthe{#1}%
  \crefname{#1}{#3}{#4}%
  \Crefname{#1}{#3}{#4}}
\makeatother
\aliasthm{lemma}{plain}{Lemma}{Lemmas}
\aliasthm{corollary}{plain}{Corollary}{Corollaries}
\aliasthm{proposition}{plain}{Proposition}{Propositions}
\aliasthm{definition}{definition}{Definition}{Definitions}
\aliasthm{remark}{hybremark}{Remark}{Remarks}
\theoremstyle{plain}
\usepackage{pifont}
\ifpdf
\hypersetup{
  pdftitle={Block HLSH},
  pdfauthor={M. Martínez Aguilar and L. Grigori}
}
\fi

\begin{document}

\maketitle

% REQUIRED
\begin{abstract}
    Oblivious subspace embeddings (OSEs) are matrices $\Omega \in \R^{\ell \times m}$ used to compress high-dimensional data, matrices $A \in \R^{m \times n}, m \gg n$, while preserving essential geometric properties with high probability. We want the sketch $\Omega A \in \R^{\ell \times n}$ to be fast to compute and small (small $\ell$). Gaussian matrices achieve the optimal sketching dimension $\ell = \bigO{\varepsilon^{-2}(n + \log(1/\delta))}$ and although sketching can be done in parallel, it involves dense matrix operations which are often slow. Randomized trigonometric transforms, such as the subsampled randomized Hadamard transform (SRHT), rely on a global FFT-like transform that is fast but hard to parallelize, and some of them do not achieve the optimal sketching dimension. In this work, we introduce leverage score homogenizers, a new class of random matrices that generalize the randomized Hadamard transform to block-structured settings. We prove that composing such matrices with sparse sketching ones yields OSEs that have optimal sketching dimension, can be applied with fast transforms and sparse products, and are naturally parallelizable. We give three such constructions, one of which is based on random Givens rotations and reflections and needs no fast Walsh--Hadamard transform package. Our analysis builds on recent Gaussian universality results, extending the approach of Chenakkod, Dereziński, Dong, and Rudelson to block structured matrices that are not necessarily orthogonal. Numerical experiments include the randomized SVD, injection and dilation estimations, and sketch and solve problem. Such experiments illustrate the performance of these block constructions and show how parameters, such as $\ell$, can be selected in practice.
\end{abstract}

% REQUIRED

% REQUIRED

\section{Introduction}
A growing number of problems in scientific computing and data science benefit from data compression. Sketching a matrix $A \in \R^{m \times n}$ with $m \gg n$ involves compressing it using a random matrix $\Omega \in \R^{\ell\times m}$ while approximately preserving its geometric properties. Such $\Omega$ is said to be an $(\varepsilon, \delta, n)$ oblivious subspace embedding (OSE) if, for any $n$-dimensional subspace, it preserves vector norms within a factor of $\varepsilon$ with probability at least $1 - \delta$. The OSE property is fundamental to accelerating classical linear algebra algorithms while maintaining their accuracy \cite{balabanov_randomized_2022, DrineasNystrom, halko_finding_2010}. A central challenge is to construct such an $\Omega$ that achieves a small sketching dimension $\ell$, can be applied efficiently, and admits parallel implementation.

Matrices with independent Gaussian entries are the usual choice for many applications and for obtaining theoretical results \cite{halko_finding_2010, rudelson_non-asymptotic_2010} since they achieve the minimal embedding dimension $\ell = \bigO{\varepsilon^{-2}(n + \log(1/\delta))}$, such that the OSE property is satisfied. Although the sketched matrix, $\Omega A$, can be computed in parallel, the use of dense matrix–matrix multiplication makes this approach computationally expensive. Randomized trigonometric transforms \cite{balabanov_block_2022, tropp_improved_2011} are scaled, structured random matrices of the form $\Omega = S\Phi D$, where $S$ is a subsampling matrix, $\Phi$ is a trigonometric transform (Fourier, Hadamard), and $D$ is a diagonal matrix of random signs. These matrices have recently been used in numerous applications \cite{boutsidis_improved_2013, NIPS2013_621bf66d, NEURIPS2020_6e69ebbf, tropp_improved_2011} thanks to their fast, FFT-based matrix--matrix multiplication. However, they are hard to parallelize \cite{chu_fft_1998}, and some of them do not achieve the optimal sketching dimension. Matrices that exploit the benefits of randomized trigonometric transforms and yield optimal sketching dimensions can be found in \cite{cartis_hashing_2021, chenakkod_optimal_2024}, but computing $\Omega A$ in parallel is not straightforward. Sparse sketching matrices such as OSNAP or SparseStack \cite{osi_2025, chenakkod_optimal_2025, nelson_osnap_2012} can achieve optimal $\ell$ up to polylogarithmic factors and are parallelizable, but tend to fail when the input matrix has non-uniform leverage scores, unless $s$ is large enough.

Leverage scores measure how the information in a matrix is distributed across its rows. When they are approximately uniform or well spread out, sparse sketching matrices perform well. In contrast, when they are concentrated on just a few rows, sparse sketches tend to miss this important information. For instance, the matrix $U = \begin{bmatrix} I & 0 \end{bmatrix}^{\top}$ concentrates all its information in the first rows. A sparse sketch with few nonzeros per column can map these rows onto colliding rows and lose rank. Randomized trigonometric transforms address this by evenly spreading the leverage scores \cite{tropp_improved_2011}. Since they operate globally across all rows, parallelizing them results in a difficult task \cite{chu_fft_1998}.

\paragraph{Our idea} We introduce \textit{leverage score homogenizers} (LSH), random matrices $\hat{H}$ whose task is to homogenize leverage scores while admitting block-structured constructions. They do not have to be orthogonal; they only need to be close to orthogonal on any fixed $n$-dimensional subspace with high probability. Composing $\hat{H}$ with a sparse matrix $S$ that has $s$ nonzero elements per column results in an oblivious subspace embedding, $\Omega = S \hat{H}$, with optimal sketching dimension $\ell$ and a parallelizable structure. We call this type of sketching matrix \textit{Hashed Leverage Score Homogenizers} (HLSH).

\subsection{Main results and constructions}
\label{subsec:main_results_and_constructions}

Our main contributions are three new block structured sketching matrices which satisfy the OSE property with optimal sketching dimension $\ell$. We believe that these constructions, belonging to the family of Leverage Score Homogenizers (LSH), offer different computational advantages. Our first construction, in \cref{sec:block-diagonal_HRHT}, is a block diagonal version of the hashed randomized Hadamard transform (HRHT), where a sparse sketching matrix $S$ is combined with a Hadamard matrix $H$. Our structure has the following form
\begin{align*}
    \begin{bmatrix}
        HD^{1} & \ldots & 0 \\ \vdots & \ddots & \vdots \\ 0 & \ldots & HD^{p}
    \end{bmatrix},
\end{align*}

where $H \in \R^{r \times r}$ is a Hadamard matrix, $D^{i} \in \R^{r \times r}$ are independent diagonal Rademacher matrices. We call this matrix the block-diagonal randomized Hadamard transform (bd-RHT); pairing it with a sparse random matrix with $s$ nonzero elements per column gives our block-diagonal hashed randomized Hadamard transform (bd-HRHT). 

Our second construction is similar to that of \cite{balabanov_block_2022} but we again combine the 1D randomized Hadamard transform with a sparse random matrix with $s$ nonzero elements per column. The structure of the 1D randomized Hadamard transform, explained in \cref{subsec:unaligned_singular_vectors_via_sign_flips}, is as follows
\begin{align*}
    \begin{bmatrix} \tilde{D}^{1}HD^{1} & \tilde{D}^{2}HD^{2}& \ldots & \tilde{D}^{p}HD^{p} \end{bmatrix},
\end{align*}

where $\tilde{D}^{i}$ and $D^{i}$ are independent $r \times r$ diagonal Rademacher matrices and $H$ is the $r \times r$ scaled Hadamard matrix. Finally, we introduce a new structure in \cref{subsec:unaligned_singular_vectors_via_random_givens_rotations} which is not based on Hadamard or Fourier transforms yet can be applied in $\bigO{r\log(r)}$ time. This block structure has the form
\begin{align*}
    \begin{bmatrix} K_{N}^{1} & K_{N}^{2} & \hdots & K_{N}^{p} \end{bmatrix},
\end{align*}

where each $K_{N}^{k} \in \R^{r \times r}$ is a product of $N$ random Givens rotations and reflections, which we call a modified Kac's walk (MKW). We call this matrix the 1D MKW and its combination with $S$ the 1D HMKW. We show that $N \approx \bigO{r \log( m/(\varepsilon \delta) )}$ reflections and rotations are enough. This particular construction using rotations and reflections is new. Random Givens rotations have been used in combination with Hadamard and Fourier transforms in previous work, and Jain et al. \cite{jain_kac_2022} proved dimension reduction guarantees for the Kac walk, but the OSE property for block constructions was not shown.

Our main theorems obtain the optimal sketching dimension while bounding the number of blocks allowed and the number of nonzero elements per column in the matrix $S$. Most of our contribution comes from showing the above constructions are LSH; that they are then optimal OSEs follows from \cref{theorem:sj-hashing_LSS_IND_COL_matrices_as_a_non_oblivious_subspace_embeddings}, which adapts the proof of Theorem 3.4 in \cite{chenakkod_optimal_2024}.

In the theorems below, $S$ is a sparse random matrix with exactly $s$ nonzero elements per column, each equal to $\pm 1/\sqrt{s}$ with independent random signs, where $1 \leq s \leq \ell$ and $s$ divides $\ell$. The columns of $S$ are independent and $S$ is drawn independently of $\hat{H}$. In each column, the positions of the nonzero elements are either chosen one uniformly at random in each of $s$ blocks of $\ell/s$ consecutive rows, as in the OSNAP-IND-COL/SparseStack matrices of \cite{chenakkod_optimal_2024, osi_2025}, or sampled uniformly without replacement from the $\ell$ entries of the column, as in $s$-hashing matrices. Both families are defined formally in \cref{subsec:Sparse_sketching_matrices}.

\begin{theorem}[Sparse + bd-RHT, see \cref{theorem:bd-HRHT_is_an_oblivious_subspace_embedding}]
    Let $\hat{H} \in \R^{m \times m}$ be the bd-RHT, let $S \in \R^{\ell \times m}$ be a sparse matrix as above, and let $\Omega = S \hat{H}$ be the bd-HRHT. Then $\Omega$ satisfies the OSE property for $\ell = \bigO{ \varepsilon^{-2}(n + \log(1/\delta)) }$, $\ell \leq (n/(\varepsilon\delta))^{c}$ for some constant $c$, $s = \bigO{ \varepsilon^{-4}\log^{4}(n \varepsilon^{-1}\delta^{-1}) }$, and $r = \bigOmega{ \varepsilon^{-2}(n + \log(m/\delta)) }$.
\end{theorem}

\begin{theorem}[Sparse + 1D RHT, see \cref{theorem:1d_hrht_is_an_oblivious_subspace_embedding}]
    Let $\hat{H} \in \R^{r \times m}$ be the 1D RHT, let $S \in \R^{\ell \times r}$ be a sparse matrix as above, and let $\Omega = S \hat{H}$ be the 1D HRHT. Then $\Omega$ satisfies the OSE property for $\ell = \bigO{ \varepsilon^{-2}(n + \log(1/\delta)) }$, $\ell \leq (n/(\varepsilon\delta))^{c}$ for some constant $c$, $s = \bigO{ \varepsilon^{-4} \log^{4}( n \varepsilon^{-1}\delta^{-1})/\log(n/\delta)}$, and $r = \bigOmega{ \varepsilon^{-2}\left(n + \log(r/\delta)\right)\log(n/\delta) }$.
\end{theorem}

\begin{theorem}[Sparse + 1D MKW, see \cref{theorem:1d_hmkw_is_an_oblivious_subspace_embedding}]
    Let $\hat{H} \in \R^{r \times m}$ be the 1D MKW, let $S \in \R^{\ell \times r}$ be a sparse matrix as above, and let $\Omega = S \hat{H}$ be the 1D HMKW. Then $\Omega$ satisfies the OSE property for $\ell = \bigO{ \varepsilon^{-2}(n + \log(1/\delta)) }$, $\ell \leq (n/(\varepsilon\delta))^{c}$ for some constant $c$, $s = \bigO{ \varepsilon^{-4} \log^{4}( n \varepsilon^{-1}\delta^{-1})/\log(n/\delta)}$, $r = \bigOmega{ \varepsilon^{-2}\left(n + \log(r/(\delta\varepsilon))\right)\log(n/\delta) }$, and $N = \bigOmega{r \log( m/(\varepsilon \delta) )}$.
\end{theorem}

The constant $c$ in the above set of theorems is the same for all of them. In all three theorems we assume $\delta \leq 1/2$, so that numerical factors inside the logarithms can be absorbed into the constants, and the stated value of $s$ must not exceed $\ell$; outside this range the theorems make no claim. We assume that, when $\Omega$ is applied to a matrix $A$, $A$ is already distributed across $p$ processors in a 1D fashion (here, 1D means that $\hat{H}$ is split into $p$ column blocks, one per processor, matching a block-row distribution of $A$). The sparse plus bd-RHT (bd-HRHT) needs no reduction after multiplying each block of $\hat{H}$ with the blocks of $A$, preserves orthogonality if $A$ is orthogonal, and is arguably easier to implement. On the other hand, if the result $\Omega A$ is needed globally, the block-diagonal structure no longer helps: $\hat{H}A$ stays distributed across the processors, and applying $S$ combines rows from all blocks. The 1D structures can be seen as two rounds of compression: the first is performed by applying $\hat{H}$, the second is done by $S$. Due to this, the matrix $\hat{H}A$ could be much smaller than in the block diagonal case and hence easier to handle. Working with the bd-RHT or 1D RHT assumes that a good, fast implementation of the Hadamard transform is available, which is not always easy to obtain. Implementing this transform from scratch can be difficult, so we offer an alternative using random Givens rotations and reflections via the 1D MKW. A naive implementation of random Givens rotations/reflections takes only a few lines of code and is already reasonably fast.

\subsection{Related work}
\label{subsec:Related_work}

\paragraph{Sparse subspace embeddings}
The CountSketch matrix is a random matrix with only one nonzero element per column. It originated in the streaming work of Charikar, Chen, and Farach-Colton \cite{charikar_countsketch_2004}, and Clarkson and Woodruff \cite{clarkson_low_2013} showed it is a subspace embedding with $\ell = \bigO{\varepsilon^{-2}n^{2}}$ for constant failure probability. Nelson and Nguyen introduced the OSNAP framework in \cite{nelson_osnap_2012} and conjectured that $s = \bigO{\varepsilon^{-1}\log(n)}$ nonzeros per column is enough to obtain an OSE with optimal sketching dimension. Cohen \cite{CohenNearlyTight} achieved $\ell = \bigO{\varepsilon^{-2}n\log(n)}$ with $s = \bigO{\varepsilon^{-1}\log(n)}$ using trace inequalities. Chenakkod, Dereziński, Dong, and Rudelson \cite{chenakkod_optimal_2024} obtained the optimal sketching dimension, $\bigO{\varepsilon^{-2}n}$ with $s = \bigOTilde{\varepsilon^{-6}}$ using the same Gaussian universality result \cite{brailovskaya_universality_2023} as we do. Chenakkod, Dereziński, and Dong then reduced the sparsity to $s = \bigOTilde{\varepsilon^{-1}}$ while keeping the optimal sketching dimension when $1/(\varepsilon\delta) \leq \mathrm{poly}(n)$ \cite{chenakkod_icalp_2025}, and later obtained $s = \bigOTilde{\varepsilon^{-1}\log(n)}$ with $\ell = \bigOTilde{\varepsilon^{-2}n}$ for $\varepsilon \geq n^{-\mathcal{O}(1)}$, resolving the Nelson--Nguyen conjecture up to sub-polylogarithmic factors \cite{chenakkod_optimal_2025}. Camaño, Epperly, Meyer, and Tropp \cite{osi_2025} considered new bounds for matrices with $s$ nonzero elements per column by introducing the Oblivious Subspace Injection (OSI), which requires isotropy in expectation and only the lower side of the OSE bound, $(1 - \varepsilon)\leq \sigma_{\min}( \Omega V )$.

\paragraph{Structured transforms}
Structured random matrices that take advantage of fast transforms, such as the fast Fourier transform, were introduced by Ailon and Chazelle in \cite{ailon_fast_2009} with the Fast Johnson--Lindenstrauss Transform (FJLT). Tropp \cite{tropp_improved_2011} refined the analysis of the subsampled randomized Hadamard transform (SRHT), which achieves a suboptimal sketching dimension $\ell = \bigO{\varepsilon^{-2}(n + \log(m/\delta)) \log(n/\delta)}$. Cartis, Fiala, and Shao \cite{cartis_hashing_2021} analyzed a similar construction, but with a sparse random matrix that has more than one nonzero element per column (a hashing matrix). Balabanov, Beaupère, Grigori, and Lederer \cite{balabanov_block_2022} proposed a block structured randomized Hadamard construction combined with a uniform sampling matrix and demonstrated its benefits when combined with the Nyström approximation. Our 1D HRHT construction achieves the optimal sketching dimension by exploiting the near-orthonormality of the block structure and increasing the sparsity $s > 1$; see \cref{subsec:unaligned_singular_vectors_via_sign_flips}. We consider another block structure using random Givens rotations instead of the Hadamard transform in \cref{subsec:unaligned_singular_vectors_via_random_givens_rotations}. Both attain similar flop counts, but the Givens rotation approach is easier to implement from scratch.

\paragraph{Random Givens rotations} Random Givens rotations have been used in combination with Hadamard and Fourier transforms and random sign matrices to obtain better sketching matrices \cite{halko_finding_2010, pan_fast_2016, rokhlin_fast_2008}. In \cite{epperly_sharp_2026}, a single block consisting of a sequence of $\approx 4n \log(n)$ random Givens rotations performed similarly to random orthogonal matrices, although the authors note that applying it is slow. Jain, Pillai, Sah, Sawhney, and Smith \cite{jain_kac_2022} proved Johnson--Lindenstrauss guarantees for the Kac walk and analyzed the proportional coupling we use in \cref{subsec:unaligned_singular_vectors_via_random_givens_rotations}. To our knowledge, combining rotations and reflections in a block format with OSE-type guarantees is new.

\paragraph{Leverage score sparsification}
The idea of having a different number of nonzero elements per column depending on the leverage score of a matrix was introduced by Dereziński, Liao, Dobriban, and Mahoney in \cite{pmlr-v134-derezinski21a}. Further improvements have been made in \cite{derezinski_algo}. The LESS-IND-ROWS construction of \cite{chenakkod_optimal_2024} and the LESS-IC construction of \cite{chenakkod_icalp_2025} are the most directly related to our leverage score dependent sparse matrices, as discussed in \cref{subsec:Sparse_sketching_with_controlled_leverage_scores}. 

\paragraph{Random matrix universality}
Our analysis relies on the Gaussian universality results from Brailovskaya and van Handel \cite{brailovskaya_universality_2023}, which provide Hausdorff distance bounds between the spectra of sums of independent random matrices and those of Gaussian matrices with the same covariance structure. These build on the sharp Gaussian matrix concentration theory of Bandeira, Boedihardjo, and van Handel \cite{bandeira_2024}. These results were first applied in the subspace embedding context in \cite{chenakkod_optimal_2024}. Recently, Tropp \cite{tropp_comparison_2026} provided new proof techniques for bounds on the singular values of random matrices. 

\subsection{Organization}
This work is structured as follows: our notation and necessary preliminaries can be found in \cref{sec:preliminaries_and_notation}; \cref{sec:Leverage_score_homogenizers_and_main_results} proves a non-oblivious result, conditional on $\hat{H}$, based on \cite{chenakkod_optimal_2024}; \cref{sec:block-diagonal_HRHT,sec:1d_constructions} show that the block-diagonal and 1D constructions are LSH. Numerical experiments involving analyzing the spectra of the sketched matrices, randomized SVD, and the sketch and solve problem, can be found in \cref{sec:Numerical_experiments}.

\section{Preliminaries and Notation}
\label{sec:preliminaries_and_notation}

In this section, we present the notation, definitions, and previously established results that are essential for proving our main theorems.

\subsection{Notation} 
We use MATLAB-like notation: the $(i,j)$ entry of the matrix $A$ is denoted by $A(i,j)$, the $i$-th row is $A(i, :)$, the $j$-th column is $A(:, j)$. We make use of subscripts and superscripts to denote blocks of rows and blocks of columns respectively. For example, for row blocks $A = \begin{bmatrix} A_{1}^{\top} & A_{2}^{\top} \end{bmatrix}^{\top}$ and for column blocks $A = \begin{bmatrix} A^{1} & A^{2} \end{bmatrix}$. In general, $m$ and $n$ are reserved for the dimensions of a deterministic matrix while $r$ and $\ell$  are reserved for sketching dimensions and $p$ is the number of processors used. 

The expected value of a random variable $X$ is denoted $\ExV{X}$ and the set of all orthogonal matrices of size $n \times n$ is $\setOrth{n}$---not to be confused with $\bigO{n}$ from big-O notation. Here, $\sphere{r}{\alpha}$ and $\ball{r}{\alpha}$ denote the $r$-dimensional sphere and ball with radius $\alpha$ respectively. If no subscript is specified, $\| \cdot \|$ is the $\ell_2$ norm. Here $\lceil \cdot \rceil$ denotes the ceiling function. The set of natural numbers up to $n$ is denoted as $[n]$, i.e. $[n] = \{1, 2, ..., n\}$.

The (reduced) SVD factorization of a rank $k$ matrix $A \in \R^{m \times n}$ with $m \geq n$ is written as $A = U \Sigma V^{\top}$, where $U \in \R^{m \times k}$ and $V \in \R^{n \times k}$ have orthonormal columns and $\Sigma \in \R^{k \times k}$ is a diagonal matrix with the nonzero singular values of $A$. The maximum and minimum singular values of a matrix $A$ are denoted $\sigma_{\max}(A)$ and $\sigma_{\min}(A)$ respectively. The set of singular values of a matrix $A$ is denoted $\spec{A} = \{ \sigma_{1}(A), ..., \sigma_{n}(A) \}$, with the convention $\sigma_{\max}(A) = \sigma_{1}(A) \geq \cdots \geq \sigma_{n}(A) = \sigma_{\min}(A)$. The pseudo-inverse of a matrix, $A^{\dagger}$, is defined via the SVD as $A^{\dagger} = V \Sigma^{-1} U^{\top}$. 

A symmetric matrix $A \in \R^{n \times n}$ is positive semidefinite when $x^{\top} A x \geq 0$ for all $x \in \R^{n}$. This implies that all its eigenvalues are nonnegative, $\sigma_{k}(A) \geq 0$. This gives the semidefinite order: for $A, B \in \R^{n \times n}$ we write $A \preceq B$ whenever $B - A$ is a positive semidefinite matrix, written as $B - A \succeq 0 $.

The indicator function of a subset $B$ of a set $X$ is denoted $\mathbb{I}_{B}$: for $x \in X$, $\mathbb{I}_{B}(x) = 1$ if $x \in B$ and $0$ otherwise. $\unif{B}$ is the uniform distribution over the set $B$. $G \in \R^{\ell\times n}$ denotes an $\ell\times n$ standard Gaussian matrix, a matrix with i.i.d. $N(0, 1)$ entries, while $\hat{G} \in \R^{\ell\times n}$ denotes a Gaussian matrix with zero mean and specified covariance. The random variables $\xi$ follow a Rademacher distribution. 

The covariance operator of a $d \times d$ random matrix $X$ is a fourth-order tensor, $\cov{X} \in \R^{d \times d \times d \times d}$. We use its matricization, also denoted $\cov{X} \in \R^{d^2 \times d^2}$, defined entrywise as $\cov{X}(ij,kw) = \ExV{ \left(X- \ExV{X}\right)(i,j)  \left( X - \ExV{X}\right)(k,w) }$.

A Givens rotation is a rotation in a two-dimensional plane. When applied to a matrix from the left, it rotates two of its rows by the same angle. Given an angle $\theta$ and the index of two rows $a, b$ with $a < b$, a Givens rotation is represented by a matrix $G(a, b, \theta)$ such that its diagonal entries are $1$, the $(a, a)$-th and $(b, b)$-th entries are $\cos{\theta}$, the $(a, b)$-th is $-\sin{\theta}$, and the $(b, a)$-th is $\sin{\theta}$. 

\begin{align}
    \label{def:givens_rotation}
    G(a, b, \theta) &= \begin{bmatrix}
        1 & \ldots & 0 & \ldots & 0 & \ldots & 0 \\
        \vdots & \ddots & \vdots & \ddots & \vdots & \ddots & \vdots \\
        0 & \ldots & \cos{\theta} & \ldots & -\sin{\theta} & \ldots & 0 \\
        \vdots & \ddots & \vdots & \ddots & \vdots & \ddots & \vdots \\
        0 & \ldots & \sin{\theta} & \ldots & \cos{\theta} & \ldots & 0 \\
        \vdots & \ddots & \vdots & \ddots & \vdots & \ddots & \vdots \\
        0 & \ldots & 0 & \ldots & 0 & \ldots & 1
    \end{bmatrix}.
\end{align}

Similarly, we define a Givens reflection, $R(a, b, \theta)$, as
\begin{align}
    \label{def:givens_reflection}
    R(a, b, \theta) &= \begin{bmatrix}
        1 & \ldots & 0 & \ldots & 0 & \ldots & 0 \\
        \vdots & \ddots & \vdots & \ddots & \vdots & \ddots & \vdots \\
        0 & \ldots & \cos{\theta} & \ldots & \sin{\theta} & \ldots & 0 \\
        \vdots & \ddots & \vdots & \ddots & \vdots & \ddots & \vdots \\
        0 & \ldots & \sin{\theta} & \ldots & -\cos{\theta} & \ldots & 0 \\
        \vdots & \ddots & \vdots & \ddots & \vdots & \ddots & \vdots \\
        0 & \ldots & 0 & \ldots & 0 & \ldots & 1
    \end{bmatrix}.
\end{align}

\subsection{Subspace embeddings}
\label{subsec:Subspace_embeddings}
A random matrix $\Omega \in \R^{\ell\times m}$ is an $(\varepsilon, \delta, n)$-subspace embedding for a matrix with orthonormal columns $V \in \R^{m \times n}$, with $n \leq \ell\leq m$ and $\varepsilon \in (0,1)$, if with probability greater than or equal to $1- \delta$ the following holds simultaneously for all $x \in \R^{n}$
\begin{align}
    \label{eq:epsilon_subspace_embedding_norm}
    (1 - \varepsilon) \| V x \|_{2} \leq \| \Omega V x \|_{2} \leq (1 + \varepsilon) \| V x \|_{2}. 
\end{align}
We usually refer to such $\Omega$ as an $\varepsilon$-subspace embedding. If, for \textit{every} fixed matrix with orthonormal columns $V \in \R^{m \times n}$ chosen independently of $\Omega$, $\Omega$ is an $(\varepsilon, \delta, n)$-subspace embedding for $V$, then $\Omega$ is an $(\varepsilon, \delta, n)$-oblivious subspace embedding (OSE) \cite{cartis_hashing_2021}. Notice that \cref{eq:epsilon_subspace_embedding_norm} can be rephrased in terms of the sketched singular values as
\begin{align}
    \label{eq:epsilon_subspace_embedding}
    1 - \varepsilon \leq \sigma_{i}\left( \Omega V \right) \leq 1 + \varepsilon \;\;\;\;  \forall \; i = 1, ..., n.
    % \rr{\text{I would personally put } \|Vx\|_2 \text{ instead of }\|x\|_2}
\end{align}

We say that an OSE achieves the \textit{optimal sketching dimension} if $\ell = \bigO{ \varepsilon^{-2}\left(n + \log(1/\delta)\right) }$. This threshold is sharp: Nelson and Nguyen \cite{nelson_lower_2013} showed that any OSE must satisfy $\ell = \Omega\left(\varepsilon^{-2}n\right)$. Gaussian matrices attain the optimal sketching dimension as a consequence of classical bounds on the extreme singular values of Gaussian matrices. Throughout this paper, when we say that a sketching matrix has optimal sketching dimension, we mean that its embedding dimension matches this Gaussian benchmark up to constants.

\subsection{Leverage scores}
\label{subsec:Leverage_scores}

As mentioned in the introduction, leverage scores quantify how the information in a matrix is distributed across its rows. 
\begin{definition}[Leverage scores]
\label{def:Leverage_scores}
    Let $A \in \R^{m \times n}$ be a matrix of rank $k$ such that its SVD factorization is $A = U \Sigma V^{\top}$ with $U \in \R^{m \times k}, \Sigma \in \R^{k \times k}, V \in \R^{n \times k}$. The leverage scores of $A$, $\left\{ l_{j}(A) \right\}_{j = 1}^{m}$ are the squared norms of the rows of $U$, i.e. $l_{j}(A) := \| U(j, :) \|^{2}_2$.
\end{definition}

Another useful expression for the leverage scores, from \cite{murray_randomized_2023}, is
\begin{align}
    l_{j}(A) = A_{j} \left( A^{\top}A \right)^{\dagger} A_{j}^{\top}. \label{eq:murray_leverage_scores_eq}
\end{align}

Leverage scores depend only on the column space of A, not on the choice of basis. When $A \in \R^{m \times n}$ has orthonormal columns, its leverage scores are the squared norms of its rows.

Leverage scores satisfy two important properties: each $l_{j}(A)$ lies in the interval $[0,1]$, and their sum equals the rank of $A$. A matrix whose leverage scores are all approximately equal to the rank of $A$ divided by $m$ is said to have \say{homogeneous} leverage scores. On the other hand, a matrix can concentrate all of its leverage scores on a few rows; for example, the block matrix $U = [I \; 0 ]^{\top}$ has $n$ leverage scores equal to $1$ and $m-n$ equal to $0$.

\subsection{Sparse sketching matrices}
\label{subsec:Sparse_sketching_matrices}
The Oblivious Sparse Norm Approximating Projections (OSNAPs), proposed by Nelson and Nguyen \cite{nelson_osnap_2012}, are sparse OSEs with $s$ nonzero elements per column. Only two properties are required for $S \in \R^{\ell\times r}$ in \cite{nelson_osnap_2012} to be an OSNAP. Let $S(i,j) = \delta_{i,j} \xi_{i,j}/\sqrt{s}$ where $\delta_{i,j}$ is the indicator function for the event $S(i,j) \neq 0$ and $\xi_{i,j}$ is a Rademacher random variable. The required properties are:
\begin{enumerate}
    \item $\sum_{i = 1}^{\ell} \delta_{i,j} = s$ with probability $1$ for all $j = 1, ..., r$
    \item For any $T \subseteq [\ell] \times [r]$, $\ExV{ \Pi_{(i,j) \in T} \delta_{i,j} } \leq (s/\ell)^{|T|}$.
\end{enumerate}
The first property states that with probability 1, $S$ has $s$ nonzero elements per column. The second property ensures that the $\delta_{i,j} \in T$ are negatively correlated, meaning that the nonzero entries are not concentrated only in particular areas of the matrix. We work with two types of OSNAP in particular: the OSNAP-IND-COL or SparseStack defined in \cite{chenakkod_optimal_2024} and the $s$-hashing matrix as defined in \cite{cartis_hashing_2021}.

\begin{definition}[OSNAP-IND-COL/SparseStack, Definition 2.3 in \cite{chenakkod_optimal_2024}, Definition 1.7 in \cite{osi_2025}]
    Let $s, b \in \N$ and $\ell = sb$. Let
    \begin{align*}
        S &= \frac{1}{\sqrt{s}}\begin{bmatrix}
            C_{1} \\ \vdots \\ C_{s}
        \end{bmatrix} \in \R^{\ell \times r} & \text{where } \; C_{i}(:, j) = \xi_{i,j}e_{\gamma_{i,j}} \in \R^{b},
    \end{align*}
    $\xi_{i,j}$ are independent Rademacher variables, and $\gamma_{i,j}$ are uniform and independent on $[b]$. 
\end{definition}

Note that the matrices $C_{i}$ in the previous definition are independent CountSketch matrices. Each column of $S$ has exactly $s$ nonzero elements, one per block. Here we use the transpose of the original SparseStack definition of \cite{osi_2025} as we report our results when sketching from the left, $\Omega A$.

An $s$-hashing matrix $S \in \R^{\ell \times r}$ as in \cite{cartis_hashing_2021} is a sparse matrix whose columns each have exactly $s$ nonzero entries, each equal to $\pm 1/\sqrt{s}$ with equal probability. 

\begin{definition}[$s$-hashing matrix, Definition 5 in \cite{cartis_hashing_2021}, Section 2 in \cite{clarkson_low_2013}]
    A random matrix $S \in \R^{\ell \times r}$ is an $s$-hashing matrix if, independently for each $j \in [r]$, we sample without replacement $i_{1}, i_{2}, ..., i_{s} \in [\ell]$ uniformly at random and let $S(i_k,j) = \xi_{i_k, j}/\sqrt{s}$ for $k = 1, ..., s$, where $\xi_{i_k, j}$ are independent Rademacher variables.
\end{definition}

\subsection{Hadamard transform}
\label{subsec:Hadamard_transfrom}
The Hadamard matrix is a structured orthogonal matrix that admits fast matrix--vector products, in the same fashion as the Fast Fourier Transform. The $d$-th order unnormalized version, $\tilde{H}(d) \in \R^{d \times d}$, is defined recursively via the Kronecker product as
\begin{align*}
    \tilde{H}(2) &= \begin{bmatrix}
    1 & 1 \\ 1 & -1
\end{bmatrix}, & \tilde{H}(d) = \tilde{H}(2) \otimes \tilde{H}(d/2).
\end{align*}
The normalized Hadamard matrix is $H(d) = d^{-1/2} \tilde{H}(d)$. To simplify notation, we write $H$ instead of $H(d)$ and specify its size, $H \in \R^{d \times d}$.
The matrix $H$ is orthogonal and symmetric, with all its entries equal to $\pm d^{-1/2}$. The matrix--vector product $Hx$ can be evaluated in $\bigO{d \log(d)}$ operations via the fast Hadamard transform, rather than the $\bigO{d^{2}}$ cost of a general matrix--vector product. 

The randomized Hadamard transform pairs $H$ with a random sign flip. It is a structured matrix of the form $\hat{H} = HD$ with $D \in \R^{d\times d}$, where $D$ is a diagonal matrix with independent Rademacher entries. The following result, due to Tropp \cite{tropp_improved_2011}, shows that the randomized Hadamard transform makes the row norms of any matrix with orthonormal columns approximately uniform with high probability.
\begin{lemma}[Randomized Hadamard row norms homogenization, Lemma 3.3 in \cite{tropp_improved_2011}]
    \label{lemma:Randomized_hadamard_row_norms_homogenization}
    Let $U \in \R^{m \times n}$ be a matrix with orthonormal columns. Then $HDU$ is an $m \times n$ matrix with orthonormal columns and
    \[ \Prob{ \max_{j \in [m]} \| e^{\top}_j HDU \|_2 \leq \sqrt{\frac{n}{m}} + \sqrt{\frac{8 \log(m/\delta) }{m}} } \geq 1 - \delta. \]
\end{lemma}
The proof technique behind this lemma serves as the template for our leverage score homogenization results in \cref{sec:block-diagonal_HRHT}, where we adapt it to block structured transforms.

\subsection{Random matrix bounds}
\label{subsec:random_matrix_bounds}

The leverage score homogenization results in \cref{sec:block-diagonal_HRHT,sec:1d_constructions} rely on showing that functions of Rademacher random variables concentrate around their mean. The following result is a classical inequality introduced in \cite{rademacherBound} used in this work to prove our norm homogenization results similar to \cref{lemma:Randomized_hadamard_row_norms_homogenization}.

\begin{proposition}[Rademacher tail bound]
\label{Prop:Rademacher_tail_bound}
Suppose $f$ is a convex function on vectors that satisfies the Lipschitz bound for all $x, y \in \R^{n}$, i.e. $| f(x) - f(y) | \leq L \|x - y\|_2$. Let $\xi$ be a Rademacher vector, then for all $t\geq 0$
\[ \Prob{ f(\xi) \geq \ExV{f(\xi)} + Lt } \leq e^{-t^2/8}. \]
\end{proposition}

We also use the Hanson--Wright bound for Rademacher vectors, a bound for quadratic forms.

\begin{proposition}[Hanson--Wright]
\label{prop:hanson_wright}
    Let $\xi \in \R^{n}$ be a Rademacher vector with i.i.d. entries and $X \in \R^{n \times n}$. Then there exists a constant $\kappa > 0$ such that for every $t \geq 0$,
    \begin{align*}
        \Prob{ | \xi^{\top} X \xi - \ExV{\xi^{\top} X \xi} | > t } \leq 2 \expP{ -\kappa \min\{ t^{2}/ \| X \|_{F}^{2}, t/\| X\|_{2} \} }.
    \end{align*}
\end{proposition}

We make use of two classical random matrix bounds, provided in \cite{tropp_user-friendly_2012}. 
The first one is a modified version of the matrix Chernoff bound, Theorem 1.1 found in \cite{tropp_user-friendly_2012}. For the probability bounds we make use of the identities $\frac{e^{-\varepsilon}}{(1-\varepsilon)^{1-\varepsilon}} \leq e^{-\varepsilon^{2}/2}$ and $\frac{e^{\varepsilon}}{(1 + \varepsilon)^{1 + \varepsilon}} \leq e^{-\varepsilon^{2}/3}$ for $\varepsilon \in [0, 1)$.

\begin{theorem}[Matrix Chernoff, modified Theorem 1.1 in \cite{tropp_user-friendly_2012}]
    \label{theorem:matrix_chernoff}
    Consider a finite sequence $\{X_{k}\}$ of independent, random, self-adjoint matrices with dimension $n$. Assume that each random matrix satisfies
    \begin{align*}
        X_{k} &\succeq 0 & \text{ and } & & \lambda_{\max}(X_{k}) \leq R \text{ almost surely.}
    \end{align*}
    Define
    \begin{align*}
        \mu_{\min} &= \lambda_{\min}\left( \sum_{k} \ExV{X_{k}} \right) & \text{and} && \mu_{\max} = \lambda_{\max}\left( \sum_{k} \ExV{X_{k}} \right).
    \end{align*}
    Then for $\varepsilon \in [0, 1)$
    \begin{align*}
        \Prob{ \lambda_{\min}\left( \sum_{k} X_{k} \right) \leq (1-\varepsilon)\mu_{\min} } &\leq n e^{-\varepsilon^{2} \mu_{\min}/(2R) } \\
        \Prob{ \lambda_{\max}\left( \sum_{k} X_{k} \right) \geq (1 +\varepsilon)\mu_{\max} } &\leq n e^{-\varepsilon^{2} \mu_{\max}/(3R)}.
    \end{align*}
\end{theorem}

The second matrix bound is the subexponential case of the matrix Bernstein bound. 

\begin{theorem}[Matrix Bernstein: Subexponential case, Theorem 6.2 in \cite{tropp_user-friendly_2012}]
\label{theorem:matrix_bernstein_subexponential_case}
    Consider a finite sequence $\{X_{k}\}$ of independent, random, self-adjoint matrices with dimension $d$. Assume that each random matrix satisfies
    \begin{align*}
        \ExV{X_{k}} &= 0 & \text{and} && \ExV{X_{k}^{p}} \preceq \frac{p!}{2}R^{p-2} B_{k}^{2} \;\; p = 2, 3, 4, ...
    \end{align*}
    for some fixed, deterministic self-adjoint matrices $B_{k}$. Compute $\sigma^{2} = \| \sum_{k} B_{k}^{2} \|_{2}$. Then for all $t \geq 0$,
    \begin{align*}
        \Prob{ \lambda_{\max}\left( \sum_{k} X_{k} \right) \geq t } &\leq d \expP{ \frac{-t^{2}/2}{\sigma^{2} + Rt} } \\
        & \leq \begin{cases}
            d \expP{-t^{2}/4\sigma^{2}} & \text{for } t \leq \sigma^{2}/R \\
            d \expP{-t/4R} & \text{for } t > \sigma^{2}/R.
        \end{cases}
    \end{align*}
\end{theorem}

\subsection{Gaussian universality}
\label{subsec:Gaussian_universality}
The universality principle \cite{brailovskaya_universality_2023} shows that the spectrum of a sum of independent random matrices is close to the spectrum of a Gaussian matrix with matching mean and covariance, provided that the individual summands are not too large. The metric we use to relate the singular values is the Hausdorff distance.
\begin{definition}[Hausdorff distance]
    Let $A, B \subseteq \R^{n}$. The Hausdorff distance between them is defined as
    \[ d_H(A,B) = \inf\left\{ \varepsilon > 0 : A \subseteq B_{\varepsilon} \text{ and } B \subseteq A_{\varepsilon} \right\}, \]
    where $A_{\varepsilon}$ (respectively $B_{\varepsilon}$) denotes the $\varepsilon$-neighborhood of $A$.
\end{definition}

We now define the basic random matrix model \cite{brailovskaya_universality_2023} in the real case. Fix $d \geq 2$ and $N \in \N$, let $Z_0 \in \R^{d \times d}$ be any deterministic symmetric matrix, and let $Z_1, ..., Z_N$ be any independent $d \times d$ symmetric random matrices with zero mean $\ExV{Z_i} = 0$. The basic random matrix model is of the form $X := Z_{0} + \sum_{k = 1}^{N} Z_{k}$ with associated parameters
\begin{align}
    \sigma(X) &= \left\| \ExV{ \left( X - \ExV{X} \right)^2 } \right\|_2^{1/2} \label{def:sigma} \\
    \sigma_{*}(X) &= \sup_{\|v\| = \|w\| = 1} \ExV{ \left| \langle v, \left( X - \ExV{X} \right)w \rangle \right|^2 }^{1/2} \label{def:sigma_star} \\
    R(X) &= \left\| \max_{1 \leq k \leq N} \| Z_{k} \|_{2} \right\|_{L^{\infty}}, \label{def:R(X)}
\end{align}

Its associated Gaussian model $\hat{G} \in \R^{d \times d}$ is a matrix whose entries are jointly Gaussian with the same mean and covariance structure. Here $\| \cdot \|_{L^{\infty}}$ denotes the essential supremum, so $R(X)$ is an almost sure bound on the norms of the summands. \cref{theorem:spectrum_universality} gives us a way of relating the spectrum of a basic random matrix model to the spectrum of its Gaussian model $\hat{G}$ in the Hausdorff distance.

\begin{theorem}[Spectrum universality, Theorem 2.5 in \cite{brailovskaya_universality_2023}]
\label{theorem:spectrum_universality}
    Let $X$ be a basic random matrix model and $\hat{G}$ its associated Gaussian model. For any $t \geq 0$, we have
    \[ \Prob{ d_{H}( \spec{X}, \spec{\hat{G}} ) > c_{0} h(t) } \leq d e^{-t}, \]
    where $c_{0}$ is a universal constant and
    \[ h(t) = \sigma_{*}(X)t^{1/2} + R(X)^{1/3}\sigma(X)^{2/3}t^{2/3} + R(X)t. \]
\end{theorem}
The function $h(t)$ reflects how close the spectra can be and it reflects three regimes: for small perturbations the weak variance $\sigma_{*}$ dominates, for moderate perturbations $R$ and $\sigma$ control the bound, and for large perturbations $R$ takes over. These bounds can be compared to classical matrix concentration inequalities, such as matrix Bernstein \cite{tropp_user-friendly_2012} since \cref{theorem:spectrum_universality} yields a bound of order $\sigma(X)$ without the extra $\sqrt{\log(d)}$ factor, provided that $\sigma_{*}$ and $R$ are sufficiently small. 

\subsection{Gaussian singular value bounds}
\label{subsec:Gaussian_singular_value_bounds}

The universality theorem, \cref{theorem:spectrum_universality}, reduces the study of the spectrum of $S\hat{H}V$ to that of a Gaussian matrix with matching covariance structure. Our main tool to do so is the following lemma.

\begin{lemma}[Theorem 2.6 in \cite{rudelson_non-asymptotic_2010}]
\label{lemma:bound_singular_values_Gaussian}
    Let $G$ be an $\ell \times n$ matrix with $\ell\geq n$ whose entries are independent standard normal variables. Then for all $t \geq 0$
    \[ \Prob{ \sqrt{\ell} - \sqrt{n} - t \leq \sigma_{\min}(G) \leq \sigma_{\max}(G) \leq \sqrt{\ell} + \sqrt{n} + t  } \geq 1 - 2e^{-t^2 /2}. \]
\end{lemma}

When $\ell/n$ is large (bounded away from 1), \cref{lemma:bound_singular_values_Gaussian} implies that the spectrum of the scaled matrix $1/\sqrt{\ell}G$ is clustered around $1$. Setting $t = \sqrt{2 \log(4/\delta)}$ yields the necessary sketching dimension $\ell = \bigO{\varepsilon^{-2}(n + \log(1/\delta))}$. This is the Gaussian optimal sketching dimension, which we prove our constructions match.

\section{Leverage score homogenizers and main results}
\label{sec:Leverage_score_homogenizers_and_main_results}

In this section we present our results for \say{abstract} matrices. \Cref{sec:block-diagonal_HRHT,sec:1d_constructions} present results for specific block structured matrices. We start by introducing leverage score homogenizers, a new class of random matrices that generalize the randomized Hadamard transform, introduced in \cref{subsec:Hadamard_transfrom}. Our first theorem, \cref{theorem:sj-hashing_LSS_IND_COL_matrices_as_a_non_oblivious_subspace_embeddings}, is a non-oblivious result: it shows that a leverage score aware sparse matrix is a non-oblivious subspace embedding with optimal sketching dimension.

\subsection{Leverage score homogenizers}
\label{subsec:Leverage_score_homogenizers}

As explained in \cref{subsec:Hadamard_transfrom}, the randomized Hadamard transform, $HD$, homogenizes the leverage scores of any matrix, \cref{lemma:Randomized_hadamard_row_norms_homogenization}. Applying the Hadamard transform is difficult to parallelize \cite{chu_fft_1998}. We introduce a broader class of randomized transforms that achieve a similar effect while admitting block structured implementations, making them easier to parallelize. An analogous class of matrices can be defined in the complex case; we limit ourselves to the real case.

\begin{definition}[Leverage score homogenizers (LSH)]
\label{def:leverage_score_homogenizers_(LSH)}
    A random matrix $\hat{H} \in \R^{r \times m}$ with $ m \geq r \geq n$ is called a leverage score homogenizer (LSH) with parameters $(\varepsilon_{0}, L, \delta)$, $\varepsilon_{0} \in [0,1)$, if for any $V \in \R^{m \times n}$ with orthonormal columns, the following properties hold:
    \begin{enumerate}
        \item The leverage scores of $U = \hat{H}V$ are homogenized with high probability, i.e. $\Prob{ \max_{j}( l_{j}(U) ) \leq L(n, r, m, \delta) } \geq 1 - \delta$, where $L$ is a deterministic function. \label{def:leverage_score_homogenizers_(LSH)_prop1}
        \item $\Prob{\| U^{\top} U - I \|_{2} \leq \varepsilon_{0}} \geq 1 - \delta$.
    \end{enumerate}
\end{definition} 

\Cref{def:leverage_score_homogenizers_(LSH)_prop1} ensures the homogenization of the leverage scores with high probability via the function $L$, which is independent of $V$, making this construction oblivious. Since leverage scores never exceed $1$, the first property is informative only when $L < 1$; the smaller $L$, the sparser $S$ can be in \cref{theorem:sj-hashing_LSS_IND_COL_matrices_as_a_non_oblivious_subspace_embeddings}. Both properties hold simultaneously with probability at least $1 - 2\delta$. The last property replaces the orthogonality of the randomized Hadamard transform with a probabilistic bound on the orthogonality loss, which is the key relaxation that allows non-orthogonal block structures to be OSEs.

\begin{remark}
    The randomized Hadamard transform satisfies these properties with $U^{\top}U = I$ and $L(r, m, \delta) = \bigO{(n + \log(m/\delta))/m}$ due to \cref{lemma:Randomized_hadamard_row_norms_homogenization}. The block-diagonal and column block constructions introduced in \cref{sec:block-diagonal_HRHT}, \cref{subsec:unaligned_singular_vectors_via_sign_flips}, and \cref{subsec:unaligned_singular_vectors_via_random_givens_rotations} satisfy them with different parameters.
\end{remark}

\subsection{Sparse sketching with controlled leverage scores}
\label{subsec:Sparse_sketching_with_controlled_leverage_scores}

Our first main result shows that, given a random matrix $U$ with controlled leverage scores, a sparse random matrix $\hat{S}$ makes $\hat{S}U$ a subspace embedding with optimal sketching dimension. The sparsity pattern of $\hat{S}$ depends on the leverage scores of $U$; hence, $\hat{S}$ is not an \textit{oblivious} subspace embedding.

\begin{definition}[Leverage score aware sketches]
    \label{def:leverage_score_aware_sketches}
    Let $s_{1}, ..., s_{r} \in [\ell]$. Consider $\hat{S} \in \R^{\ell \times r}$ of the following form
    \begin{align*}
        \hat{S} &= \sum_{j = 1}^{r} \sum_{k = 1}^{s_{j}} Y_{j,k} & \text{where } \;\; Y_{j,k} = \frac{\xi_{j,k}}{\sqrt{s_{j}}} e_{\gamma_{j,k}} e_{j}^{\top},
    \end{align*}
    and $\xi_{j,k}$ are independent Rademacher variables independent of $\gamma_{j,k}$. $\hat{S}$ is an $s_{j}$-hashing matrix if the $\gamma_{j,k}$ are $s_{j}$ samples without replacement of $[\ell]$. $\hat{S}$ is a LESS-IND-COL if $s_{j}| \ell$ and $\gamma_{j,k}$ are independent, with $\gamma_{j,k}$ uniform on the $k$-th block of a partition of $[\ell]$ into $s_{j}$ blocks of size $\ell/s_{j}$. For $U \in \R^{r \times n}$ of rank $n$ and $s > 0$, the $s_{j}$ must satisfy $s_{j} \geq s l_{j}(U)$ for all $j$. 
\end{definition}

Notice that in the previous definition, if all $s_{j}$ are equal, $s_{j} = \hat{s}$, then the $s_{j}$-hashing matrix is simply an $\hat{s}$-hashing matrix, and LESS-IND-COL with contiguous blocks is simply an OSNAP-IND-COL/SparseStack.

The LESS-IND-COL construction and name are related to the LESS-IC distribution of \cite{chenakkod_icalp_2025}, where it is analyzed in a different setting. The two definitions are not identical: \cite{chenakkod_icalp_2025} uses approximate leverage scores and allows a shorter last block with a different weight. Our contribution is not the construction itself, but the analysis under weaker assumptions on $U$, in particular, we allow $U$ to have dilation larger than $1$. 

Our analysis uses the following moment properties, which both constructions above satisfy, together with the independence of the summands $Y_{j,k}$ in a LESS-IND-COL matrix and the bound on their norms. Second moments alone are not enough: a rank-one matrix can have the same means, variances and covariances.

\begin{lemma}
\label{lemma:properties_SU}
    Let $\hat{S}$ be an $s_{j}$-hashing or LESS-IND-COL matrix. Then, for any allocation $s_{j}$,
    \begin{align*}
        \ExV{\hat{S}(i,j)} &= 0 \\
        \var{ \hat{S}(i,j) } &= 1/\ell \\
        \cov{ \hat{S}(i_{1}, j_{1}), \hat{S}(i_{2}, j_{2}) } &= 0 && \text{for} \;\; (i_{1}, j_{1}) \neq (i_{2}, j_{2}).
    \end{align*}
    Furthermore, if $s_{j}|\ell$ for all $j$, an $s_{j}$-hashing matrix is a mixture of LESS-IND-COL matrices over uniformly permuted partitions, drawn independently for each column.
\end{lemma}

\begin{proof}
    In both constructions, $\hat{S}(i,j)$ is nonzero with probability $s_{j}/\ell$ and then equals $\pm 1/\sqrt{s_{j}}$ with an independent sign, so it has mean $0$ and variance $1/\ell$; the independent signs make distinct entries uncorrelated. For the mixture, draw for each column $j$ an independent uniform permutation of $[\ell]$, split it into $s_{j}$ consecutive blocks of size $\ell/s_{j}$, and pick one position uniformly in each block. The resulting set has $s_{j}$ distinct elements and its law is invariant under permutations of $[\ell]$, so it is a uniform $s_{j}$-subset, as in $s_{j}$-hashing.
\end{proof}

The following theorem follows the proof of Theorem 3.4 in \cite{chenakkod_optimal_2024}. \Cref{theorem:spectrum_universality} applies to self-adjoint matrices, and the symmetrization of a matrix $Y \in \R^{\ell \times n}$ always has $0$ in its spectrum, so it cannot detect $\sigma_{\min}(Y)$. For this reason \cite{chenakkod_optimal_2024} uses the augmented symmetrization of a matrix, denoted $X_{\lambda} = \mathrm{augsym}(Y, \lambda)$. This is a symmetric matrix of size $2(n + \ell) \times 2(n + \ell)$ built from blocks of $Y$, $Y^{\top}$, and $\mathrm{aug}(Y, \lambda)^{1/2}$. Here $\mathrm{aug}(Y,\lambda) = (\|\ExV{Y^\top Y}\|_2 + 4\lambda^2)I - \ExV{Y^\top Y}$. In our case $\ExV{Y^{\top}Y} = sI$, thus $\mathrm{aug}(Y,\lambda)^{1/2} = 2\lambda I$. We take two results from \cite{chenakkod_optimal_2024}. Lemma 3.5 in \cite{chenakkod_optimal_2024} gives $\sigma_*(X_\lambda)\le 2\sqrt p$ and $\sigma(X_\lambda)\le\sqrt s$; such result relies only on the covariance profile of \cref{lemma:properties_SU}, while the universality theorem also needs independent summands. Lemma 3.6 in \cite{chenakkod_optimal_2024} is deterministic: if the spectra of $X_{\lambda}$ and of its Gaussian model are within Hausdorff distance $\lambda$, the extreme singular values of $Y$ are within $5\lambda$ of those of $\sqrt p\,G$. What we re-derive is the bound $R(X_\lambda)\le 1$, which for LESS-IND-COL requires $s_j \ge s\,l_j(U)$, the choice of $t$ and $\lambda$, and the reduction from $U$ to $Q$.

\begin{theorem}[LESS-IND-COL and $s_{j}$-hashing matrices as subspace embeddings]
    \label{theorem:sj-hashing_LSS_IND_COL_matrices_as_a_non_oblivious_subspace_embeddings}
    Let $U \in \R^{r \times n}$ be deterministic with $\| U^{\top}U - I\|_{2} \leq \varepsilon_{0}$ and known leverage scores $\{ l_{j}(U)\}_{j = 1}^{r}$. Let $\hat{S}\in \R^{\ell \times r}$ be its $s_{j}$-hashing or LESS-IND-COL matrix with parameter $s_{j}$ such that $s_{j}$ divides $\ell$. There exist constants $c_{1}, c_{2}$ such that if 
    \begin{align*}
        \ell &\geq c_{1} \max\left\{ \frac{n}{\varepsilon^{2}}, \frac{\log(4(n + \ell)/\delta)}{\varepsilon^{2}} \right\} & \text{and}\\
        s &\geq c_{2} \log^{4}(4(n+\ell)/\delta)\varepsilon^{-6}
    \end{align*}
    for any $\varepsilon, \delta \in (0, 1)$ and $\varepsilon_{0} \in [0, 1)$ then
    \begin{align*}
        \Prob{ (1-\varepsilon) \sqrt{1 - \varepsilon_{0}} \leq \sigma_{\min}(\hat{S}U) \leq \sigma_{\max}(\hat{S}U) \leq (1+\varepsilon) \sqrt{1 + \varepsilon_{0}} } & \geq 1 - \delta.
    \end{align*}
\end{theorem}

\begin{proof}
    By \cref{lemma:properties_SU} it suffices to treat LESS-IND-COL with fixed partitions. Let $Q = U(U^{\top}U)^{-1/2}$ which has orthonormal columns and is such that $\| Q(j, :) \|_{2}^{2} = l_{j}(U)$. Since $\hat{S}U = \hat{S}Q(U^{\top}U)^{1/2}$, it suffices to show that the singular values of $\hat{S}Q$ lie in the interval $[1 - \varepsilon, 1 + \varepsilon]$ with probability at least $1-\delta$.
    This follows from the proof of Theorem 3.4 in \cite{chenakkod_optimal_2024} with $S = \sqrt{s}\hat{S}$, $p = s/\ell$, $m = \ell$, $d = n$, and $U = Q$. By \cref{lemma:properties_SU}, the entries of $S$ have the covariance profile required by Theorem 3.4 in \cite{chenakkod_optimal_2024}. Using their notation, we take $X_{\lambda} = \text{augsym}(SQ, \lambda)$ which satisfies $\sigma_{*}(X_{\lambda}) \leq 2 \sqrt{p}$ and $\sigma(X_{\lambda}) \leq \sqrt{s}$. By \cref{def:leverage_score_aware_sketches}, $X_{\lambda}$ has independent summands with expectation equal to zero. We also get $\| \sqrt{s}Y_{j,k}Q\|_{2} = \sqrt{s l_{j}(U)/s_{j}} \leq 1$. Hence $R(X_{\lambda}) \leq 1$. 
    
    Since $X_{\lambda} \in \R^{2(n+\ell) \times 2(n + \ell)}$ then taking $t = \log( 4(n+\ell)/\delta )$ makes the failure probability in \cref{theorem:spectrum_universality} equal to $\delta/2$. Using this value of $t$ and due to the previous calculations we get $h(t) \leq 2\sqrt{pt} + s^{1/3}t^{2/3} + t \leq \lambda/c_{0}$. Choosing $\lambda = \varepsilon \sqrt{s}/10$, assuming without loss of generality $c_{0} \geq 1$ (note $t \geq 1$), and letting $c_{1} = \max\{(60c_{0})^{2}, 32\}$, $c_{2} = (30 c_{0})^{6}$ results in $h(t) \leq \lambda/c_{0}$. Thus, for the Gaussian model $\hat{G}$ associated with $X_{\lambda}$, $\Prob{ d_{H}( \text{spec}(X_{\lambda}), \text{spec}(\hat{G}) ) > \lambda } \leq \delta/2$. 

    We now combine our previous result with \cref{lemma:bound_singular_values_Gaussian} and Theorem 3.4 in \cite{chenakkod_optimal_2024} using a union bound to link the singular values of the Gaussian matrix $G$ with those of $X_{\lambda}$. We obtain that for $\tau = \sqrt{n/\ell} + \sqrt{2 \log(4/\delta)/\ell} + \varepsilon/2$,
    \begin{align*}
        \Prob{ 1 - \tau \leq \sigma_{\min}(\hat{S}Q) \leq \sigma_{\max}(\hat{S}Q) \leq 1 + \tau } \geq 1 - \delta.
    \end{align*}
    Since $c_{1} \geq 32$, the condition on $\ell$ gives $\ell \geq 16n\varepsilon^{-2}$ and $\ell \geq 32 \log(4/\delta)\varepsilon^{-2}$, and our final bound is obtained,
    \begin{align*}
        \Prob{ 1 - \varepsilon \leq \sigma_{\min}(\hat{S}Q) \leq \sigma_{\max}(\hat{S}Q) \leq 1 + \varepsilon } \geq 1 - \delta.
    \end{align*}
\end{proof}

\section{Block-diagonal HRHT}
\label{sec:block-diagonal_HRHT}

In this section we show that the block-diagonal randomized Hadamard transform is a leverage score homogenizer, derive the resulting OSE guarantee from \cref{theorem:sj-hashing_LSS_IND_COL_matrices_as_a_non_oblivious_subspace_embeddings}, and discuss the parallelism and computational advantages. 

\subsection{Block-diagonal randomized Hadamard transform as an LSH}
\label{subsec:Block-diagonal_randomized_Hadamard_transform_as_an_LSH}

The block-diagonal randomized Hadamard transform is built using blocks of randomized Hadamard transform matrices. 

\begin{definition}[Block-diagonal randomized Hadamard transform (bd-RHT)]
\label{def:block_diagonal_RHT}
A block-diagonal randomized Hadamard transform (bd-RHT) $\hat{H} \in \R^{m \times m}$ distributed across $p$ processors with $r = m/p$ is defined as
\begin{align}
    \hat{H} &= \begin{bmatrix}
        HD^{1} & \ldots & 0 \\ \vdots & \ddots & \vdots \\ 0 & \ldots & HD^{p}
    \end{bmatrix},
\end{align}
where $H \in \R^{r \times r}$ is a Hadamard matrix and $D^{i} \in \R^{r \times r}$ are independent diagonal Rademacher matrices.
\end{definition}

In \cref{def:leverage_score_homogenizers_(LSH)} and \cref{theorem:sj-hashing_LSS_IND_COL_matrices_as_a_non_oblivious_subspace_embeddings}, $r$ denotes the number of rows of $\hat{H}$; for the bd-RHT this number is $m$, whereas in this section $r = m/p$ denotes the block size, which is the quantity entering $L$.

\begin{lemma}[Block-diagonal randomized Hadamard transform row norms homogenization]
\label{lemma:block_diagonal_randomized_Hadamard_row_norms_homogenization}
Let $\hat{H} \in \R^{m \times m}$ be a bd-RHT defined as before and $A \in \R^{m \times n}$. Then the row norms of $\hat{H}A$ are homogenized with high probability, i.e.
    \[\Prob{ \max_{j \in [m]} \| e_{j}^{\top} \hat{H}A \|_{2}^{2} \leq \frac{1}{r}\left(  \| A \|_{F} + \sqrt{8 \log(m/\delta) }\| A \|_{2} \right)^{2} } \geq 1-  \delta.\]
\end{lemma}

\begin{proof}
This proof follows similar steps to Lemma 3.3 in \cite{tropp_improved_2011} but takes into account the block structure. Start by distributing the rows of $A$ across $p$ processors to get the following block structure $A = \begin{bmatrix} A_{1}^{\top} & \ldots & A_{p}^{\top} \end{bmatrix}^{\top}$. Then for any $j \in [m]$, the product $e_{j}^{\top}\hat{H}A$ is expressed as follows $e_{j}^{\top}\hat{H}A = \hat{e}_{\hat{j}}^{\top}HD^{i}A_{i}$, where $i$ and $\hat{j}$ are such that $(i-1) r + \hat{j} = j$ and $\hat{e}_{\hat{j}}$ is the $\hat{j}$-th canonical vector in $\R^{r}$. Let $x \in \R^{m}$ have the following compatible block structure $x = \begin{bmatrix} x_{1}^{\top} & \ldots & x_{p}^{\top} \end{bmatrix}^{\top}$, where each $x_{i} \in \R^{r}$. Define $f_{j}: \R^{m} \to \R$ as
\begin{align*}
    f_{j}(x) &= \left\| \hat{e}_{\hat{j}}^{\top} H \diag{x_{i}} A_{i}  \right\|_{2} = \left\| x_{i}^{\top} E_{\hat{j}}A_{i} \right\|_{2}, 
\end{align*}
where $E_{\hat{j}} = \diag{ \hat{e}_{\hat{j}}^{\top} H }$, the diagonal matrix with the $\hat{j}$-th row of the scaled $r \times r$ Hadamard matrix. Notice that $ \| \hat{e}_{\hat{j}}^{\top} H \|_{2} = 1 $ for all $\hat{j}$ and that $f_{j}$ is convex and Lipschitz,
\begin{align}
    | f_{j}(x) - f_{j}(y) | &= \left| \left\| x_{i}^{\top} E_{\hat{j}}A_{i} \right\|_{2} - \left\| y_{i}^{\top} E_{\hat{j}}A_{i} \right\|_{2} \right| \label{eqs:Lipschitz_row_homogen_first} \\
    & \leq \| x - y \|_{2} \|E_{\hat{j}}\|_{2} \|A_{i}\|_{2} \\
    &\leq \frac{1}{\sqrt{r}} \| A \|_{2} \| x - y \|_{2}, \label{eqs:Lipschitz_row_homogen_last}
\end{align}
the last inequality holds since all the entries of the Hadamard matrix are $\pm \frac{1}{\sqrt{r}}$ in combination with the interlacing property of singular values. Thus, the Lipschitz constant of $f_{j}$ is $\frac{1}{\sqrt{r}} \| A_{i} \|_{2}$. Next, we calculate the expected value of $f_{j}(\xi)$, where $\xi \in \R^{m}$ is a Rademacher vector with independent entries. 
\begin{align*}
    \ExV{ f_{j}(\xi) } &\leq \left( \ExV{ f_{j}^{2}(\xi) } \right)^{1/2} \\
    &= \| E_{\hat{j}} A_{i} \|_{F} \\
    &\leq \| E_{\hat{j}} \|_{2} \|A_{i} \|_{F} \\
    &= \frac{1}{\sqrt{r}} \| A_{i} \|_{F} \\
    &\leq \frac{1}{\sqrt{r}} \| A \|_{F}
\end{align*}
Using \cref{Prop:Rademacher_tail_bound} with $t = \sqrt{8 \log(m/\delta)}$ and a union bound over $j$ yields the final result.
\end{proof}

\cref{lemma:block_diagonal_randomized_Hadamard_row_norms_homogenization} is a bound for the leverage scores of $\hat{H}V$, with $V \in \R^{m \times n}$ having orthonormal columns. For $U = \hat{H}V$, $U^{\top}U = I$, it can be shown by direct calculation that $\ExV{U} = 0$. Notice that $\hat{H}$ is an orthogonal matrix, fulfilling the second property of the definition of LSH with $\varepsilon_{0} = 0$ and $\delta = 0$. 

\subsection{Block-diagonal HRHT is an OSE}
\label{subsec:Block-diagonal_HRHT_is_an_OSE}

With the previous results, we conclude that the bd-RHT is an LSH. Using this, we formally define the block diagonal hashed randomized Hadamard transform (bd-HRHT).

\begin{definition}[bd-HRHT]
    Let $\hat{H} \in \R^{m \times m}$ be the bd-RHT as previously defined and $S \in \R^{\ell \times m}$ be either an $s$-hashing or OSNAP-IND-COL matrix with $s$ nonzero elements per column. The block diagonal hashed randomized Hadamard transform (bd-HRHT) is defined as $\Omega = S\hat{H} \in \R^{\ell \times m}$.
\end{definition}

Combining \cref{lemma:block_diagonal_randomized_Hadamard_row_norms_homogenization} with \cref{theorem:sj-hashing_LSS_IND_COL_matrices_as_a_non_oblivious_subspace_embeddings} via a union bound yields the following result.

\begin{theorem}[bd-HRHT is an oblivious subspace embedding]
    \label{theorem:bd-HRHT_is_an_oblivious_subspace_embedding}
    Let $V \in \R^{m \times n}$ with $m \geq n$ have orthonormal columns, $\hat{H} \in \R^{m \times m}$ defined as before, and $S \in \R^{\ell \times m}$ an $s$-hashing matrix or an OSNAP-IND-COL independent of $\hat{H}$, with $s \leq \ell$ and $s$ dividing $\ell$. Then there exist constants $c_3, c_4$ such that if
    \begin{align*}
        \ell &\geq c_3 \max\left\{ \frac{n}{\varepsilon^2}, \frac{\log(8(n + \ell)/\delta)}{\varepsilon^{2}} \right\}, & &  \\
        s & \geq \frac{c_{4}}{r \varepsilon^6}\left( \sqrt{n} + \sqrt{8 \log(2m/\delta)} \right)^{2} \log^{4}\left( \frac{8(n+\ell)}{\delta} \right)
    \end{align*}
    then for any $\varepsilon, \delta \in (0,1)$ we have
    \begin{align*}
        \Prob{ 1 - \varepsilon \leq \sigma_{\min}\left( S \hat{H} V \right) \leq \sigma_{\max}\left( S \hat{H} V\right) \leq 1 + \varepsilon } \geq 1 - \delta.
    \end{align*}
\end{theorem}

These conditions come from applying \cref{lemma:block_diagonal_randomized_Hadamard_row_norms_homogenization} with $\delta/2$, which gives $l_{j}(\hat{H}V) \leq (\sqrt{n} + \sqrt{8\log(2m/\delta)})^{2}/r$ for all $j$, and \cref{theorem:sj-hashing_LSS_IND_COL_matrices_as_a_non_oblivious_subspace_embeddings} with $\delta/2$, conditionally on $\hat{H}$, which replaces $\log(4(n+\ell)/\delta)$ by $\log(8(n+\ell)/\delta)$. The constraint $s_{j} = s \geq c_{2}\varepsilon^{-6}\log^{4}(8(n+\ell)/\delta)\, l_{j}(\hat{H}V)$ then holds with $c_{4} = c_{2}$, we take $c_{3} = c_{1}$, and a union bound concludes.

The $\varepsilon^{-6}$ dependency of the sparsity comes from the $s^{1/3}t^{2/3}$ term in the universality bound and appears already for orthonormal $Q$. For the LESS-IC distribution of \cite{chenakkod_icalp_2025}, with its own block structure, weights and parameter conditions, combining \cref{lemma:block_diagonal_randomized_Hadamard_row_norms_homogenization} with Theorem 3.10 in \cite{chenakkod_icalp_2025} yields the improved sparsity $s = \max\{1, \bigOTilde{\varepsilon^{-1} L(n, r, m, \delta)}\}$; transferring this bound to the matrices $S$ considered here requires matching these definitions, where $\tilde{\mathcal{O}}$ hides polylogarithmic factors; see also \cite{chenakkod_optimal_2025} for oblivious constructions with $\bigOTilde{\varepsilon^{-1}\log(n)}$ nonzero elements per column. We state our result using \cref{theorem:sj-hashing_LSS_IND_COL_matrices_as_a_non_oblivious_subspace_embeddings} for consistency with the 1D construction in \cref{sec:1d_constructions}. 

\subsection{Computational cost and parallelism}
\label{subsec:Computational_cost_and_parallelism}

The bd-HRHT can be applied to a matrix $A \in \R^{m \times n}$ in two stages. First, each of the $p$ processors independently computes $HD^{i}A_{i}$, with $A_{i} \in \R^{r \times n}$, in $\bigO{r n \log(r)}$ operations using the fast Walsh--Hadamard transform. After this, the sparse matrix $S$ is applied to the gathered result with $\bigO{s m n}$ operations. 

\section{1D Constructions}
\label{sec:1d_constructions}

In this section we introduce two 1D constructions: the 1D HRHT and the 1D HMKW. The first one is based on \cite{balabanov_block_2022} while the second one is a new way of homogenizing leverage scores. We first discuss why a naive block-column randomized Hadamard transform fails to be an LSH, then derive the OSE guarantee for an appropriately constructed matrix, and finish by discussing the parallelism and computational advantages.

\subsection{Why naive partitioning is not enough}
\label{subsec:Why_naive_partitioning_is_not_enough}
The natural way to extend the HRHT structure to a 1D block structure is
\begin{align*}
    \hat{H} = \begin{bmatrix} HD^{1} & HD^{2}& \ldots & HD^{p} \end{bmatrix}.
\end{align*}
This matrix is not orthogonal. Hence for $V \in \R^{m \times n}$ with orthonormal columns, the leverage scores of $\hat{H}V$ are not simply its squared row norms. Let $m \gg n$ and $r = m/p \geq n$, and partition $V$ block row-wise as $V = \begin{bmatrix} V_{1}^{\top} & \ldots & V_{p}^{\top} \end{bmatrix}^{\top}$, where $V_{i} \in \R^{r \times n}$. We can write $\hat{H}V$ as $\hat{H}V = \sum_{i = 1}^{p} H D^{i} V_{i}$. Due to the interlacing property, $\sigma_{k}^{2}(V_{i}) \in [0, 1]$, and hence $\sigma^{2}_{k}(HD^{i}V_{i}) \in [0,1]$. This rough estimate only tells us that $\sigma^{2}_{i}(\hat{H}V) \in [0, p]$. This orthogonality loss is critical for us for two reasons:

\begin{enumerate}
    \item This can be seen as an accumulated error in the $\varepsilon$-subspace inequality, \cref{eq:epsilon_subspace_embedding}
    \item The identity \cref{eq:murray_leverage_scores_eq} still holds, but without a lower bound on $\sigma_{\min}(\hat{H}V)$ we cannot bound the leverage scores of $\hat{H}V$ by its squared row norms.
\end{enumerate}
A simple example illustrating these problems is given by the following blocks of $V \in \R^{16 \times 4}$:
\begin{align*}
    V_{1} &= \begin{bmatrix}
        1 & 0 \\ 0 & 0 \\ 0 & 0 \\ 0 & 0 \\ 0 & 1 \\ 0 & 0 \\ 0 & 0 \\ 0 & 0
    \end{bmatrix} \begin{bmatrix}
        1 & 0 \\ 0 & 1
    \end{bmatrix} \begin{bmatrix}
        1 & 0 & 0 & 0 \\ 0 & 1 & 0 & 0
    \end{bmatrix} &
    V_{2} &= \begin{bmatrix}
        1 & 0 \\ 0 & 0 \\ 0 & 0 \\ 0 & 0 \\ 0 & 1 \\ 0 & 0 \\ 0 & 0 \\ 0 & 0
    \end{bmatrix} \begin{bmatrix}
        1 & 0 \\ 0 & 1
    \end{bmatrix} \begin{bmatrix}
        0 & 0 & 1 & 0 \\ 0 & 0 & 0 & 1
    \end{bmatrix}.
\end{align*}
Whatever values $D^{1}$ and $D^{2}$ take, 
\begin{align*}
    D^{1} V_{1} + D^{2}V_{2} &= \begin{bmatrix}
        1 & 0 \\ 0 & 0 \\ 0 & 0 \\ 0 & 0 \\ 0 & 1 \\ 0 & 0 \\ 0 & 0 \\ 0 & 0
    \end{bmatrix} \begin{bmatrix}
        \sqrt{2} & 0 \\ 0 & \sqrt{2}
    \end{bmatrix} \begin{bmatrix}
        \xi^{1}_{1}/\sqrt{2} & 0 & \xi^{2}_{1}/\sqrt{2} & 0 \\ 0 & \xi_{5}^{1}/\sqrt{2} & 0 & \xi^{2}_{5}/\sqrt{2}
    \end{bmatrix}
\end{align*}

Note that the structure $\hat{H} = \begin{bmatrix} D^{1}H & D^{2}H & \ldots & D^{p}H \end{bmatrix}$ has similar problems. For every $p \geq 2$, $n \geq 2$ and $r \geq n$, there exists $V \in \R^{m \times n}$ with orthonormal columns such that the naive block column structure satisfies $\sigma_{\min}(\hat{H}V) = 0$ for every realization of $D^{1}, ..., D^{p}$. Hence $S\hat{H}$ is not an $\varepsilon$-subspace embedding for any $\varepsilon$ and any $S$. The construction is similar to the previous example. Choose $k = \lceil n/p \rceil < n \leq r$, let $P = [e_{1}, \ldots, e_{k}] \in \R^{r \times k}$, partition $[n]$ into $p$ groups of at most $k$ elements, and let $B_{i} \in \R^{k \times n}$ map the columns of group $i$ to distinct coordinates of $\R^{k}$ and the other columns to zero, so that $\sum_{i}B_{i}^{\top}B_{i} = I$. For $\hat{H} = [HD^{1}, \ldots, HD^{p}]$ let $V_{i} = PB_{i}$; then $V$ has orthonormal columns and $\hat{H}V = H \sum_{i}D^{i}PB_{i}$, where the sum has row support contained in the support of $P$. For $\hat{H} = [D^{1}H, \ldots, D^{p}H]$ let $V_{i} = H^{\top}PB_{i}$, so that $\hat{H}V = \sum_{i}D^{i}PB_{i}$. In both cases $\text{rank}(\hat{H}V) \leq k$ for every realization of the $D^{i}$, so the last $n - k$ singular values vanish.

\subsection{Unaligning singular vectors via sign flips}
\label{subsec:unaligned_singular_vectors_via_sign_flips}

The first construction we consider to unalign the singular vectors was originally given in \cite{balabanov_block_2022}. The idea is simple: instead of just using one diagonal Rademacher matrix per block, use two independent ones.

\begin{definition}[1D RHT]
    \label{def:1d_rht}
    The 1D randomized Hadamard transform (1D RHT) is the random matrix $\hat{H} \in \R^{r \times m}$, distributed across $p$ processors with $r = m/p$, given by
    \begin{align*}
        \hat{H} &= \begin{bmatrix} \tilde{D}^{1}HD^{1} & \tilde{D}^{2}HD^{2}& \ldots & \tilde{D}^{p}HD^{p} \end{bmatrix},
    \end{align*}
    where $\tilde{D}^{i}$ and $D^{i}$ are independent $r \times r$ diagonal Rademacher matrices and $H$ is the $r \times r$ scaled Hadamard matrix.
\end{definition}

Our results differ from \cite{balabanov_block_2022}: we show that this block structure paired with a sparse one is an OSE with optimal sketching dimension. Our proof is also different, as we focus on bounding its loss of orthogonality with high probability by directly bounding its fourth moments. Throughout this section we consider $V \in \R^{m \times n}$ with $m \geq n$ to have orthonormal columns. For every realization of $D^{1}, ..., D^{p}$, let $a_{k, i} = e_{k}^{\top}HD^{i}V_{i}$ and $A_{k} = \begin{bmatrix} a_{k, 1}^{\top} & \hdots & a_{k, p}^{\top}\end{bmatrix}^{\top} \in \R^{p \times n}$. We first state some properties of this block structure.

\begin{lemma}
    \label{lemma:props_1d_rht}
    Let $V \in \R^{m \times n}$ have orthonormal columns and the following block structure $V = \begin{bmatrix} V_{1}^{\top} & \hdots & V_{p}^{\top}\end{bmatrix}^{\top}$ for $V_{i} \in \R^{r \times n}$, and let $U = \hat{H}V$.
    \begin{enumerate}
        \item Conditionally on $D^{1}, \dots, D^{p}$, the rows $\rho_{k} = e_{k}^{\top}U$ of $U$ are independent.
        \item $\sum_{k = 1 }^{r}A_{k}^{\top}A_{k} = I$
        \item $\sum_{k = 1}^{r} \| A_{k} \|_{F}^{2} = n$
        \item $\ExV{U^{\top}U | D^{1}, ..., D^{p}} = I$
    \end{enumerate}
\end{lemma}

\begin{proof}
We proceed to show the properties one by one.
    \begin{enumerate}
        \item Given the $D^{i}$, each $A_{k}$ is deterministic and $\rho_{k} = e_{k}^{\top} U = \xi_{k}^{\top}A_{k}$, where $\xi_{k} \in \R^{p}$ collects the $k$-th diagonal entries of $\tilde{D}^{1}, \dots, \tilde{D}^{p}$. Since the $\xi_{k}$ are independent, so are the $\rho_{k}$.
        \item Notice that
        \begin{align*}
            A_{k}^{\top}A_{k} &= \begin{bmatrix} a_{k, 1}^{\top} & \hdots & a_{k, p}^{\top} \end{bmatrix} \begin{bmatrix} a_{k, 1} \\ \vdots \\ a_{k, p} \end{bmatrix} \\
            &= \sum_{i = 1}^{p} a_{k, i}^{\top}a_{k, i} \\
            &= \sum_{i = 1}^{p} V_{i}^{\top} D^{i} H e_{k} e_{k}^{\top} H D^{i}V_{i}.
        \end{align*}
        Then
        \begin{align*}
            \sum_{k = 1}^{r} A_{k}^{\top} A_{k} &= \sum_{k = 1}^{r}\sum_{i = 1}^{p} V_{i}^{\top} D^{i} H e_{k} e_{k}^{\top} H D^{i}V_{i} \\
            &= \sum_{i = 1}^{p} V_{i}^{\top} D^{i} H I H D^{i} V_{i} \\
            &= \sum_{i = 1}^{p} V_{i}^{\top} V_{i} \\
            &= I.
        \end{align*}
        \item This follows by taking the trace of $\sum_{k = 1}^{r} A_{k}^{\top}A_{k} = I$.
        \item Notice that $U^{\top}U = \left( \sum_{i=1}^{p}\tilde{D}^{i}HD^{i}V_{i} \right)^{\top}\left( \sum_{i=1}^{p}\tilde{D}^{i}HD^{i}V_{i} \right)$, then conditionally on $D^{1}, ..., D^{p}$ due to independence,
        \begin{align*}
            \ExV{U^{\top}U | D^{1}, ..., D^{p} } &= \ExV{ \left( \sum_{i=1}^{p}\tilde{D}^{i}HD^{i}V_{i} \right)^{\top}\left( \sum_{i=1}^{p}\tilde{D}^{i}HD^{i}V_{i} \right) \Large\lvert D^{1}, ..., D^{p}} \\
            &= \ExV{ \sum_{i = 1}^{p} V_{i}^{\top} D^{i} H \tilde{D}^{i} \tilde{D}^{i} H D^{i}V_{i} \Large\lvert D^{1}, ..., D^{p} } \\
            &= I.
        \end{align*}
    \end{enumerate}
\end{proof}

The following lemma, modified from Proposition 5.2 in \cite{balabanov_block_2022}, shows the row homogenization bound for the 1D RHT. 

\begin{lemma}[1D RHT row norms homogenization, adapted from Proposition 5.2 in \cite{balabanov_block_2022}]
\label{lemma:1d_rht_row_norms_homogenization}
    Let $\hat{H} \in \R^{r \times m}$ be the 1D RHT as in \cref{def:1d_rht} and let $V \in \R^{m \times n}$, $m \geq n$, have orthonormal columns. Then the norms of the rows of $\hat{H}V$ are homogenized with high probability, i.e.
    \begin{align*}
        \Prob{ \max_{k \in [r]} \| e_{k}^{\top} \hat{H}V \|_{2} \leq \sqrt{\frac{n}{r}} + \sqrt{ \frac{8 \log(r/\delta)}{r} } } \geq 1- \delta
    \end{align*}
\end{lemma}

Although the following lemma is similar to \cref{lemma:1d_rht_row_norms_homogenization}, that result is a high-probability bound on $\| \rho_{k} \|_{2} = \| e_{k}^{\top} \hat{H}V\|_{2}$ over both the outer signs $\tilde{D}^{i}$ and the inner signs $D^{i}$. By itself, it does not bound the conditional second moment of $\| \rho_{k} \|_{2}$, which we need later. \Cref{lemma:conditional_second_moment_of_rows} bounds $\| A_{k}\|_{F}$, where $A_{k}$ was defined above and has rows $e_{k}^{\top}HD^{i}V_{i}$. This quantity depends on the $D^{i}$ only, not on the $\tilde{D}^{i}$ and $\|A_{k}\|_{F}^{2} = \ExV{ \| \rho_{k} \|_{2}^{2} | D^{1}, ..., D^{p} }$.

\begin{lemma}[Conditional second moment of rows]
    \label{lemma:conditional_second_moment_of_rows}
    Let $A_{k} \in \R^{p \times n}$ be as previously defined with rows $e_{k}^{\top} H D^{i}V_{i}$. For any $\delta \in (0,1)$
    \begin{align}
        \Prob{ \max_{k \in [r]} \| A_{k} \|_{F}^{2} \leq \frac{1}{r} ( \sqrt{n} + \sqrt{8 \log(r/\delta)} )^{2} } &\geq 1 - \delta.
    \end{align}
\end{lemma}

\begin{proof}
    This proof is similar to that of \cref{lemma:block_diagonal_randomized_Hadamard_row_norms_homogenization} and to that of Proposition 5.2 in \cite{balabanov_block_2022}. Fix $k \in [r]$ and let $E_{k} = \diag{ e_{k}^{\top} H }$. For $x \in \R^{r}$, let $X_{i} = \diag{x_{i,1}, ..., x_{i,r}} = \diag{x_{i}}$; then $e_{k}^{\top} H X = x^{\top} E_{k}$. For $x = [x_{1}^{\top}, ..., x_{p}^{\top}]^{\top} = [x_{1, 1}, x_{1, 2}, ..., x_{p, r}]^{\top}$ define
    \[ f_{k}(x) = \left( \sum_{i = 1}^{p} \| x_{i}^{\top} E_{k} V_{i} \|_{2}^{2} \right)^{1/2}. \]
    Let $\xi \in \R^{m}$ be a Rademacher vector whose entries are the diagonals of $D^{1}, ..., D^{p}$, then $\| A_{k} \|_{F} = f_{k}(\xi)$. Notice that $f_{k}$ is a norm of a linear function of $x$, hence convex. Furthermore, since $H$ is the normalized Hadamard matrix, $\| E_{k} \|_{2} = 1/\sqrt{r}$. Since $V$ has orthonormal columns then due to the interlacing property of singular values, $\|V_{i} \|_{2} \leq \| V \|_{2} = 1$. We now calculate the Lipschitz constant of $f_{k}$ as
    \begin{align*}
        | f_{k}(x) - f_{k}(y) | \leq \left( \sum_{i = 1}^{p} \| (x_{i} - y_{i})^{\top} E_{k}V_{i} \|_{2}^{2} \right)^{1/2} \leq \frac{1}{\sqrt{r}} \| x - y \|_{2}.
    \end{align*}
    Since all the Rademacher entries are independent, then for $\xi_{i} = \diag{D^{i}}$, $\ExV{\xi_{i} \xi_{i}^{\top}} = I$ then
    \begin{align*}
        \ExV{ f_{k}(\xi) } \leq \left( \ExV{f_{k}(\xi)^{2}} \right)^{1/2} = \left( \sum_{i = 1}^{p} \| E_{k}V_{i} \|_{F}^{2} \right)^{1/2} = \frac{1}{\sqrt{r}} \| V \|_{F} = \sqrt{\frac{n}{r}}.
    \end{align*}
    We then use \cref{Prop:Rademacher_tail_bound} with $t = \sqrt{8 \log(r/\delta)}$ to obtain
    \begin{align*}
        \Prob{ \| A_{k} \|_{F} \leq \sqrt{\frac{n}{r}} + \sqrt{ \frac{8 \log(r/\delta)}{r} } } &\geq 1 - \delta/r.
    \end{align*}
    The proof concludes with a union bound over $k \in [r]$.
\end{proof}

To show that the 1D RHT fulfills the second property of the definition of LSH (\cref{def:leverage_score_homogenizers_(LSH)}), let $V \in \R^{m \times n}$ be a tall and skinny matrix with orthonormal columns and let $U = \hat{H}V$. We write $U^{\top}U - I$ as a sum of independent matrices using the rows of $U$ and \cref{lemma:props_1d_rht}. Let $X_{k} = \rho_{k}^{\top}\rho_{k} - A_{k}^{\top}A_{k}$, where $\rho_{k}$ and $A_{k}$ are defined in \cref{lemma:props_1d_rht}. Then $\sum_{k = 1}^{r} X_{k} = U^{\top}U - I$ and $\ExV{X_{k}} = 0$. We use the subexponential case of matrix Bernstein, \cref{theorem:matrix_bernstein_subexponential_case}, to bound $\lambda_{\max}(U^{\top}U - I)$. To do so, we first bound the quantities involved in that result.

\begin{lemma}[Fourth moments, 1D RHT]
    \label{lemma:fourth_moments_1d_rht}
    Conditionally on $D^{1}, ..., D^{p}$, for every $k$ and every $x \in \R^{n}$,
    \begin{align}
        \ExV{\| \rho_{k} \|_{2}^{4} } &\leq 3 \| A_{k} \|_{F}^{4} \label{eq1:lemma_fourth_moments_1d_rht} \\
        \ExV{ \langle \rho_{k}^{\top}, x \rangle^{4} } &\leq 3 (x^{\top}A_{k}^{\top}A_{k}x)^{2} \label{eq2:lemma_fourth_moments_1d_rht}
    \end{align}
    Consequently, $\ExV{X_{k}^{2}} \preceq 3 \| A_{k}\|_{F}^{2} A_{k}^{\top}A_{k}$.
\end{lemma}

\begin{proof}
    Let $M_{k} = A_{k}A_{k}^{\top}$. Since $\rho_{k} = \xi_{k}^{\top}A_{k}$, then
    \begin{align*}
        \ExV{\| \rho_{k} \|_{2}^{4} } &= \ExV{ \| \xi_{k}^{\top}A_{k} \|_{2}^{4} } \\
        &= \ExV{ ( \xi_{k}^{\top} M_{k} \xi_{k} )^{2} } \\
        &= \tr{ M_{k} }^{2} + 2 \sum_{i \neq j} M_{k}^{2}(i, j) \\
        &\leq 3 ( \tr{M_{k}} )^{2}.
    \end{align*}
    For $x \in \R^{n}$, let $a = A_{k}x$, then $\langle \rho_{k}^{\top}, x \rangle = \langle A_{k}^{\top} \xi_{k}, x \rangle = \langle \xi_{k}, a \rangle$. The exact fourth moment of a Rademacher sum is $\ExV{\langle \xi, a \rangle^{4}} = 3 \| a \|_{2}^{4} - 2 \sum_{i} a_{i}^{4} \leq 3 \| a \|_{2}^{4}$. Thus $\ExV{\langle \rho_{k}^{\top}, x \rangle^{4} } \leq 3( x^{\top}A_{k}^{\top}A_{k}x )^{2}$. 
    For any unit vector $x \in \R^{n}$, Cauchy--Schwarz and the previous results give
    \begin{align*}
        x^{\top}\ExV{X_{k}^{2}}x \leq \ExV{ \| \rho_{k} \|_{2}^{2} \langle \rho_{k}^{\top}, x \rangle^{2} } \leq \left( \ExV{\| \rho_{k} \|_{2}^{4}} \right)^{1/2}  \left( \ExV{\langle \rho_{k}^{\top}, x \rangle^{4}} \right)^{1/2} \leq \sqrt{3} \| A_{k} \|_{F}^{2} \sqrt{3} x^{\top}A_{k}^{\top}A_{k}x.
    \end{align*}
    Thus $\ExV{X_{k}^{2}} \preceq 3 \| A_{k}\|_{F}^{2}A_{k}^{\top}A_{k}$.
\end{proof}

We use the sub-exponential (Orlicz) norm throughout our proof. This norm measures the tail decay of a random variable $Y$, such as Rademacher, that decays at least as fast as an exponential distribution.

\begin{definition}[Orlicz norm]
    \label{def:Orlicz_norm}
    Let $Y \in \R$ be a scalar random variable, then the Orlicz norm is defined as
    \begin{align*}
        \| Y \|_{\Psi_{1}} &= \inf\left\{ t > 0 : \ExV{ \expP{ | Y | /t } } \leq 2 \right\}.
    \end{align*}
\end{definition}

Notice that for a random variable $Y$ the following properties are equivalent up to absolute constants: if one of them holds with parameter $K_{i}$, then the others hold with $K_{j} \leq c K_{i}$ for an absolute constant $c$.

\begin{enumerate}
    \item $\| Y \|_{\Psi_{1}} \leq K_{1}$.
    \item $\Prob{ | Y | > s } \leq 2 \expP{-s/K_{2}}$ for all $s \geq 0$.
    \item $\ExV{|Y|^{q}} \leq q! K_{3}^{q}$ for all integers $q \geq 1$.
    \item If $\ExV{Y} = 0$, then $\ExV{\expP{\lambda Y}} \leq \expP{ \lambda^{2} K_{4}^{2} }$ for all $|\lambda| \leq 1/K_{4}$.
\end{enumerate}

The following lemma allows us to use the matrix Bernstein inequality.

\begin{lemma}[Bernstein moment condition]
\label{lemma:bernstein_moment_condition}
    There exist constants $\kappa_{1}, \kappa_{2}$ such that conditionally on $D^{1}, ..., D^{p}$, for every $k$ and every integer $q \geq 2$,
    \begin{align*}
        \ExV{X_{k}^{q}} \preceq \frac{q!}{2}\left( \kappa_{1} \| A_{k} \|_{F}^{2} \right)^{q-2} \left( \kappa_{2} \| A_{k} \|_{F}^{2} A_{k}^{\top} A_{k} \right).
    \end{align*}
    The same bound holds for $\ExV{(-X_{k})^{q}}$.
\end{lemma}

\begin{proof}
    If $A_{k} = 0$ then $X_{k} = 0$ and there is nothing to prove, so assume $A_{k} \neq 0$. Let $Y = \| \rho_{k}\|_{2}^{2} + \| A_{k} \|_{F}^{2}$, so that $\| X_{k}\|_{2}\leq Y$. We apply the Hanson--Wright inequality for Rademacher vectors, \cref{prop:hanson_wright}, to $\| \rho_{k} \|_{2}^{2} = \xi_{k}^{\top} M_{k} \xi_{k} = \xi_{k}^{\top}A_{k}A_{k}^{\top}\xi_{k}$ with $\| M_{k} \|_{F}, \|M_{k}\|_{2} \leq \| A_{k}\|_{F}^{2}$. Let $\kappa' = \min\{\kappa, \log 2\}$. For $s \geq \| A_{k}\|_{F}^{2}$ the minimum below equals $s/\| A_{k}\|_{F}^{2}$, so
    \begin{align*}
        \Prob{ | \| \rho_{k} \|_{2}^{2} - \| A_{k}\|_{F}^{2} | > s } &\leq 2 \expP{ -\kappa \min\{ s^{2}/\|A_{k}\|_{F}^{4}, s/\|A_{k}\|_{F}^{2} \} } \leq 2 \expP{ -\kappa' s/\| A_{k}\|_{F}^{2} }.
    \end{align*}
    For $0 \leq s < \| A_{k}\|_{F}^{2}$ we have $2 \expP{ -\kappa' s/\| A_{k}\|_{F}^{2} } \geq 2e^{-\log 2} = 1$, so the last bound holds trivially. Hence it holds for all $s \geq 0$. Then $\| Y \|_{\Psi_{1}} \leq \kappa_{0} \| A_{k}\|_{F}^{2}$ for some constant $\kappa_{0}$. This implies $\ExV{Y^{s}} \leq s! ( \kappa_{0}' \|A_{k}\|_{F}^{2} )^{s}$ for every integer $s \geq 1$ and some constant $\kappa_{0}'$. For any real $\lambda$ and integer $q \geq 2$, $\lambda^{q} \leq | \lambda|^{q-2} \lambda^{2}$, so by the spectral mapping theorem,
    \begin{align}
        \label{eq1:benstein_moment_condition}
        X_{k}^{q} &\preceq \| X_{k} \|_{2}^{q-2} X_{k}^{2} \preceq Y^{q-2}X_{k}^{2}.
    \end{align}
    But by definition of $X_{k} = \rho_{k}^{\top}\rho_{k} - A_{k}^{\top} A_{k}$ we get
    \begin{align*}
        X_{k}^{2} &\preceq 2 \| \rho_{k}\|_{2}^{2} \rho_{k}^{\top}\rho_{k} + 2A_{k}^{\top}A_{k}A_{k}^{\top} A_{k} \preceq 2 \| \rho_{k} \|_{2}^{2} \rho_{k}^{\top} \rho_{k} + 2 \| A_{k} \|_{F}^{2} A_{k}^{\top} A_{k}.
    \end{align*}
    Then from \cref{eq1:benstein_moment_condition}
    \begin{align*}
        X_{k}^{q} &\preceq Y^{q-2} ( 2 \| \rho_{k} \|_{2}^{2} \rho_{k}^{\top} \rho_{k} + 2 \| A_{k} \|_{F}^{2} A_{k}^{\top}A_{k} ).
    \end{align*}
    Hence for any unit $x \in \R^{n}$,
    \begin{align}
        \label{eq2:benstein_moment_condition}
        x^{\top} \ExV{X_{k}^{q}}x &\leq 2 \ExV{ \| \rho_{k} \|_{2}^{2} Y^{q-2} \langle \rho_{k}^{\top}, x \rangle^{2} } + 2 \| A_{k} \|_{F}^{2} \ExV{Y^{q-2}} x^{\top} A_{k}^{\top}A_{k}x.
    \end{align}
    Using $\| \rho_{k} \|_{2}^{2} \leq Y$ together with \cref{lemma:fourth_moments_1d_rht} and the Cauchy--Schwarz inequality gives
    \begin{align*}
        2 \ExV{ \| \rho_{k} \|_{2}^{2} Y^{q-2} \langle \rho_{k}^{\top} , x \rangle^{2} } &\leq 2 \ExV{ Y^{q-1} \langle \rho_{k}^{\top} , x \rangle^{2} } \\
        &\leq 2 \left( \ExV{Y^{2q-2}} \right)^{1/2}  \left( \ExV{\langle \rho_{k}^{\top}, x \rangle^{4}} \right)^{1/2} \\
        &\leq 2 \sqrt{(2q-2)!} ( \kappa_{0}' \| A_{k} \|_{F}^{2} )^{q-1} \sqrt{3} x^{\top} A_{k}^{\top} A_{k} x \\
        &\leq \sqrt{3} q! ( 2 \kappa_{0}' \| A_{k} \|_{F}^{2} )^{q-1} x^{\top} A_{k}^{\top} A_{k}x.
    \end{align*}
    From the moment bound on $Y$ above, we also get $\ExV{Y^{q-2}} \leq (q-2)! (\kappa_{0}' \| A_{k} \|_{F}^{2})^{q-2}$, thus
    \begin{align*}
        2 \| A_{k} \|_{F}^{2} \ExV{Y^{q-2}} x^{\top} A_{k}^{\top} A_{k}x &\leq 2(q-2)! (\kappa_{0}' \|A_{k} \|_{F}^{2})^{q-2} \| A_{k} \|_{F}^{2} x^{\top} A_{k}^{\top} A_{k}x.
    \end{align*}
    Combining these results with \cref{eq2:benstein_moment_condition} and setting $\kappa_{1} = 2 \kappa_{0}'$ and $\kappa_{2} = 4 \sqrt{3} \kappa_{0}' + 2$ yields
    \begin{align*}
        x^{\top} \ExV{X_{k}^{q}} x &\leq \sqrt{3} q! (2 \kappa_{0}' \| A_{k} \|_{F}^{2} )^{q-1} x^{\top} A_{k}^{\top} A_{k} x + 2(q-2)!(\kappa_{0}' \| A_{k} \|_{F}^{2} )^{q-2} \| A_{k} \|_{F}^{2} x^{\top} A_{k}^{\top} A_{k} x \\
        &= \left( \sqrt{3} q! (2 \kappa_{0}' \| A_{k} \|_{F}^{2} )^{q-1} + 2(q-2)!(\kappa_{0}' \| A_{k} \|_{F}^{2} )^{q-2} \| A_{k} \|_{F}^{2} \right) x^{\top} A_{k}^{\top} A_{k} x \\
        &= \left( q!(2 \kappa_{0}' \|A_{k} \|_{F}^{2} )^{q-2} 2 \sqrt{3} \kappa_{0}' \| A_{k} \|_{F}^{2} + 2 (q-2)! (\kappa_{0}' \| A_{k} \|_{F}^{2} )^{q-2} \| A_{k} \|_{F}^{2} \right) x^{\top} A_{k}^{\top} A_{k} x \\
        &\leq \frac{q!}{2}(\kappa_{1} \| A_{k} \|_{F}^{2} )^{q-2}( \kappa_{2}\| A_{k} \|_{F}^{2} ) x^{\top} A_{k}^{\top} A_{k} x,
    \end{align*}
    which holds for any unit $x \in \R^{n}$ and proves the lemma.
\end{proof}

The following theorem states that for $p \leq c\, m \varepsilon_{0}^{2}(n + \log(m/\delta))^{-1}\log(n/\delta)^{-1}$ and a suitable constant $c$, the 1D RHT is nearly orthogonal. Consequently, the 1D RHT is an LSH.

\begin{theorem}[Loss of orthogonality, 1D RHT]
    \label{theorem:loss_of_orthogonality_1d_rht}
    Let $V \in \R^{m \times n}$ with $m \geq n$ be a matrix with orthonormal columns, $\hat{H} \in \R^{r \times m}$ be the 1D RHT defined as before, and set $U = \Hat{H}V$. Then there exists a constant $\hat{c}_{1}$ such that if
    \begin{align*}
        r \geq \frac{\hat{c}_{1}}{\varepsilon_{0}^{2}} \left( \sqrt{n} + \sqrt{8 \log(2r/\delta)} \right)^{2} \log( 4n/\delta),
    \end{align*}
    then for any $\varepsilon_{0}$, $\delta \in (0, 1)$ we have
    \begin{align*}
        \Prob{\| U^{\top}U - I \|_{2} \leq \varepsilon_{0}} \geq 1 - \delta.
    \end{align*}
\end{theorem}

\begin{proof}
    Define the event
    \begin{align*}
        \mathcal{E} = \left\{ \max_{k \in [r]} \| A_{k}\|_{F}^{2} \leq \frac{1}{r}\left( \sqrt{n} + \sqrt{8 \log(2r/\delta) } \right)^{2} \right\}.
    \end{align*}
    Conditioning on $\mathcal{E}$ and on $D^{1}, ..., D^{p}$ makes $A_{k}$ deterministic. Notice that the hypotheses of the matrix Bernstein bound (\cref{theorem:matrix_bernstein_subexponential_case}) are met:
    \begin{align*}
        \ExV{X_{k}} &= 0 \\
        \ExV{X_{k}^{q}} &\preceq \frac{q!}{2} \underbrace{\left( \kappa_{1} \| A_{k} \|_{F}^{2} \right)^{q-2}}_{\leq R^{q-2}} \underbrace{ \left( \kappa_{2} \| A_{k} \|_{F}^{2} A_{k}^{\top} A_{k} \right) }_{B_{k}^{2}}.
    \end{align*}
    We now calculate the parameter $\sigma^{2} = \| \sum_{k = 1}^{r} B_{k}^{2}\|_{2}$ using \cref{lemma:props_1d_rht}.
    \begin{align*}
        \sigma^{2} &= \| \sum_{k = 1}^{r} B_{k}^{2} \|_{2} \\
        &= \left\| \sum_{k = 1}^{r} \kappa_{2} \| A_{k} \|_{F}^{2} A_{k}^{\top} A_{k} \right\|_{2} \\ 
        &\leq \kappa_{2} \max_{k \in [r]} \| A_{k} \|_{F}^{2} \left\| \sum_{k = 1}^{r} A_{k}^{\top} A_{k} \right\|_{2} \\
        &= \kappa_{2} \max_{k \in [r]} \| A_{k} \|_{F}^{2}.
    \end{align*}
    Then using the matrix Bernstein bound, \cref{theorem:matrix_bernstein_subexponential_case}, we get
    \begin{align*}
        \Prob{ \lambda_{\max}\left( \sum_{k = 1}^{r} X_{k} \right) \geq t | D^{1}, ..., D^{p} } \leq n \exp{ \frac{-t^{2}/2}{\sigma^{2} + Rt} }.
    \end{align*}
    Since \cref{lemma:bernstein_moment_condition} also holds for $-X_{k}$ then we have the two tail bound, which yields
    \begin{align*}
        \Prob{ \| U^{\top}U - I \|_{2} \geq t | D^{1}, ..., D^{p} } \leq 2n \exp{ \frac{-t^{2}/2}{\sigma^{2} + Rt} }.
    \end{align*}
    Let $t = \varepsilon_{0} \in (0,1)$ and $\kappa = \max\{ \kappa_{1}, \kappa_{2}\}$. Since $R = \kappa_{1} \max_{k \in [r]} \|A_{k}\|_{F}^{2}$ and $\sigma^{2}\leq \kappa_{2}\max_{k \in [r]} \| A_{k} \|_{F}^{2}$ then $\sigma^{2} + R\varepsilon_{0} \leq 2 \kappa\max_{k \in [r]} \|A_{k}\|_{F}^{2}$. Then
    \begin{align*}
        \Prob{ \| U^{\top}U - I \|_{2} \geq \varepsilon_{0} | D^{1}, ..., D^{p} } &\leq 2n \exp{ \frac{-\varepsilon_{0}^{2}}{4 \kappa \max_{k \in [r]} \| A_{k} \|_{F}^{2} } } \\
        &\leq 2n \exp{ \frac{-\varepsilon_{0}^{2}r}{4 \kappa \Lambda} },
    \end{align*}
    where $\Lambda = \left( \sqrt{n} + \sqrt{8 \log(2r/\delta)} \right)^{2}$. 
    
    When $r \geq 4 \kappa \varepsilon_{0}^{-2} \Lambda \log(4n / \delta)$, the right-hand side is at most $\delta / 2$ for every realization of $D^{1}, ..., D^{p}$ in $\mathcal{E}$. By \cref{lemma:conditional_second_moment_of_rows} with $\delta/2$, $\Prob{ \mathcal{E}^{c} } \leq \delta/2$. Since $\mathcal{E}$ only depends on $D^{1}, ..., D^{p}$ then 
    \begin{align*}
        \Prob{ \| U^{\top} U - I \|_{2} \geq \varepsilon_{0} } \leq \Prob{ \mathcal{E}^{c} } + \ExV{ \mathbb{I}_{\mathcal{E}}\,\Prob{\|U^\top U-I\|_2\ge\varepsilon_0 \mid D^1,\dots,D^p} } \leq \delta 
    \end{align*}
    which proves the theorem with $\hat{c}_{1} = 4 \kappa.$
\end{proof}

Now that we have shown that the 1D RHT is an LSH, we formally define the 1D hashed randomized Hadamard transform (1D HRHT).

\begin{definition}[1D HRHT]
    Let $\hat{H} \in \R^{r \times m}$ be the 1D randomized Hadamard transform as previously defined and $S \in \R^{\ell \times r}$ be either an $s$-hashing or OSNAP-IND-COL matrix with $s$ nonzero elements per column. The 1D hashed randomized Hadamard transform is defined as $\Omega = S\hat{H}$.
\end{definition}

By \cref{theorem:sj-hashing_LSS_IND_COL_matrices_as_a_non_oblivious_subspace_embeddings}, the 1D HRHT is an oblivious subspace embedding with optimal sketching dimension.

\begin{theorem}[1D HRHT is an oblivious subspace embedding]
\label{theorem:1d_hrht_is_an_oblivious_subspace_embedding}
    Let $V \in \R^{m \times n}$ with $m \geq n$ be a matrix with orthonormal columns, let $\hat{H} \in \R^{r \times m}$ be the 1D RHT as defined above, and let $S \in \R^{\ell \times r}$ be an $s$-hashing or OSNAP-IND-COL matrix independent of $\hat{H}$, with $s \leq \ell$ and $s$ dividing $\ell$. Then there exist constants $c_{5}, c_{6}, c_{7}$ such that if
    \begin{align*}
        \ell &\geq c_{5} \max\left\{ \frac{n}{\varepsilon^{2}}, \frac{\log(12(n + \ell)/\delta)}{\varepsilon^{2}} \right\} \\
        s &\geq \frac{c_{6}}{r\varepsilon^{6}} \left( n + \log(3r/\delta) \right) \log^{4}(12(n+\ell)/\delta) \\
        r &\geq c_{7} \varepsilon^{-2}(n + \log(6r/\delta))\log(12n/\delta)
    \end{align*}
    then for any $\varepsilon, \delta \in (0,1)$ the following holds
    \begin{align*}
        \Prob{1-\varepsilon \leq \sigma_{\min}\left(S\hat{H}V\right) \leq  \sigma_{\max}\left(S\hat{H}V\right) \leq 1 + \varepsilon } \geq 1 - \delta.
    \end{align*}
\end{theorem}

\begin{proof}
    Let $U = \hat{H}V$. \Cref{theorem:loss_of_orthogonality_1d_rht} with $\varepsilon_{0} = \varepsilon/3$ and $\delta/3$ gives $\| U^{\top}U - I \|_{2} \leq \varepsilon/3$ with probability at least $1 - \delta/3$; since $(\sqrt{n} + \sqrt{8\log(6r/\delta)})^{2} \leq 16(n + \log(6r/\delta))$, its condition on $r$ holds for a suitable $c_{7}$. \Cref{lemma:1d_rht_row_norms_homogenization} with $\delta/3$ gives $\max_{k}\| e_{k}^{\top}U \|_{2}^{2} \leq 16(n + \log(3r/\delta))/r$ with probability at least $1 - \delta/3$. On both events, \cref{eq:murray_leverage_scores_eq} and $\| (U^{\top}U)^{-1} \|_{2} \leq 1/(1 - \varepsilon/3) \leq 3/2$ give
    \begin{align*}
        \max_{j} l_{j}(U) \leq \frac{3}{2}\max_{k}\| e_{k}^{\top}U \|_{2}^{2} \leq \frac{24(n + \log(3r/\delta))}{r}.
    \end{align*}
    \Cref{theorem:sj-hashing_LSS_IND_COL_matrices_as_a_non_oblivious_subspace_embeddings}, applied conditionally on $\hat{H}$ with $\varepsilon/3$, $\delta/3$ and every $s_{j}$ equal to $s$, requires $s \geq 3^{6}c_{2}\varepsilon^{-6}\log^{4}(12(n+\ell)/\delta)\max_{j} l_{j}(U)$, which holds with $c_{6} = 24 \cdot 3^{6}c_{2}$; its condition on $\ell$ holds with $c_{5} = 9c_{1}$. It places the singular values of $S\hat{H}V$ in $[(1-\varepsilon/3)^{3/2}, (1+\varepsilon/3)^{3/2}] \subseteq [1-\varepsilon, 1+\varepsilon]$, and a union bound over the three events concludes. In particular, the 1D RHT is an LSH with $\varepsilon_{0} = \varepsilon/3$ and $L = 24(n + \log(3r/\delta))/r$.
\end{proof}

\subsection{Unaligning singular vectors via random Givens rotations}
\label{subsec:unaligned_singular_vectors_via_random_givens_rotations}

The second construction we consider makes use of random Givens rotations and reflections, a modified version of Kac's walk. The idea is to unalign the left singular vectors of the blocks by randomly rotating/reflecting them $N$ times. For each random rotation or reflection, two indices, $a$ and $b$, are selected uniformly at random from $[r]$. We assume that $a < b$. An angle $\theta$ is also uniformly sampled from $(0, 2\pi)$. Then with probability $\frac{1}{2}$ we apply the Givens rotation represented by the matrix $G(a,b, \theta)$ as defined in \cref{def:givens_rotation}. Otherwise, we apply a Givens reflection, $R(a, b, \theta)$ as defined in \cref{def:givens_reflection}.

\begin{definition}[Modified Kac's walk]
    \label{def:modified_kacs_walk} 
    The modified Kac's walk $K_{N} \in \R^{r \times r}$ with independent steps $(a_{t}, b_{t}, \theta_{t})_{t = 1}^{N}$ is defined iteratively as
    \begin{align*}
        K_{1} &= \begin{cases}
            G(a_{1}, b_{1}, \theta_{1}), & \text{ with probability } \frac{1}{2} \\
            R(a_{1}, b_{1}, \theta_{1}), & \text{ with probability } \frac{1}{2}
        \end{cases} \\
        K_{t} &= \begin{cases}
            G(a_{t}, b_{t}, \theta_{t})K_{t-1}, & \text{ with probability } \frac{1}{2} \\
            R(a_{t}, b_{t}, \theta_{t})K_{t-1}, & \text{ with probability } \frac{1}{2},
        \end{cases}
    \end{align*}
    where $G(a_{t}, b_{t}, \theta_{t})$ denotes a Givens rotation, $R(a_{t}, b_{t}, \theta_{t})$ is a Givens reflection, each pair $(a_{t}, b_{t})$ is chosen uniformly at random from the  $\begin{pmatrix} r \\ 2\end{pmatrix} $ possible pairs and $\theta_{t}$ is sampled uniformly from $(0, 2\pi)$.
\end{definition}

Note that applying $K_{N}$ to a vector $x$ rotates or reflects it $N$ times, in random planes and by random angles. Using this way of unaligning left singular vectors, we build the 1D modified Kac's walk matrix, which we later show is an LSH.
    
\begin{definition}[1D MKW]
    \label{def:1d_kw}
    The 1D modified Kac's walk matrix (1D MKW) is the random matrix $\hat{H} \in \R^{r \times m}$, distributed across $p$ processors with $r = m/p$, given by
    \begin{align*}
        \hat{H} = \begin{bmatrix} K_{N}^{1} & K_{N}^{2} & \hdots & K_{N}^{p} \end{bmatrix},
    \end{align*}
    where the $K_{N}^{k}$ are independent modified Kac's walk matrices as previously defined.
\end{definition}

\begin{figure}[!h]
    \centering
    \includegraphics[width=\linewidth]{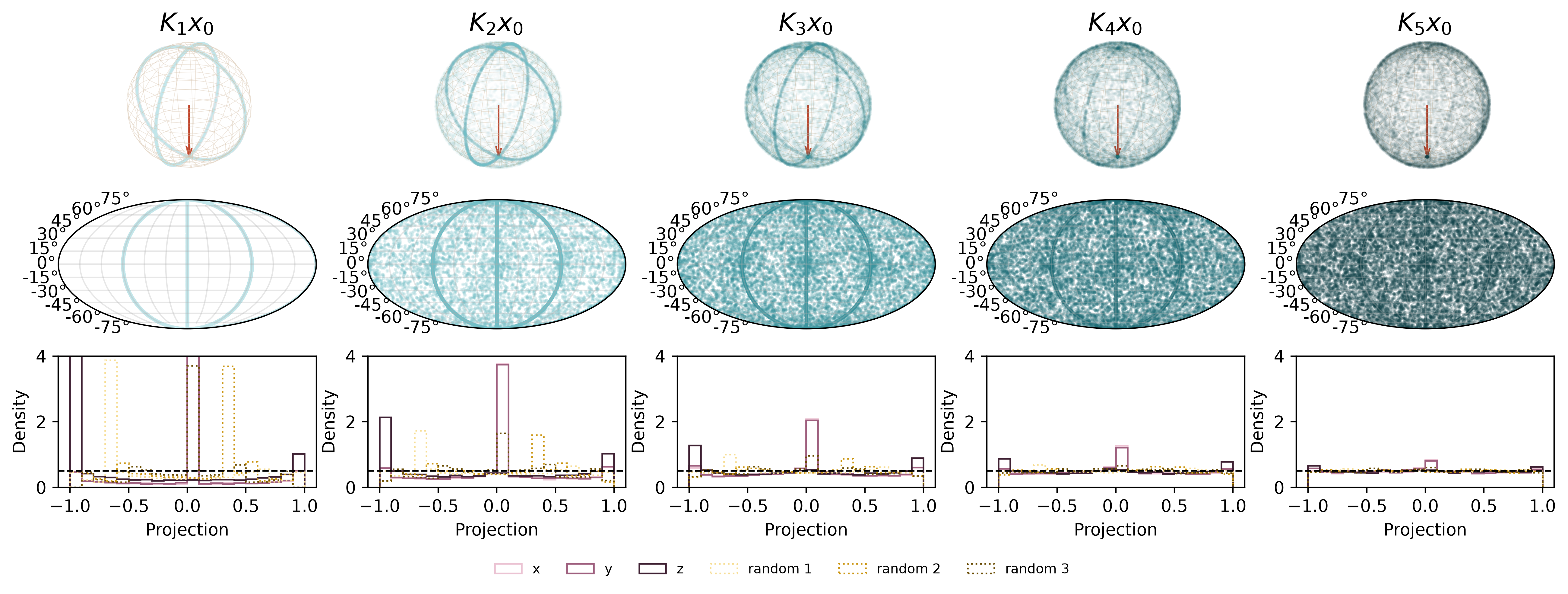}
    \caption{Effect of applying the modified Kac's walk with $N = 1, 2, 3, 4, 5$ to the initial vector $x_{0} = [0, 0, -1]$. For each $N$, we show $10{,}000$ samples of $K_{N}x_{0}$. The first row shows the rotated vectors; the second shows them in a Mollweide (equal-area) projection of the sphere. The third row shows histograms of the inner products $v^{\top}K_{N}x_{0}$ for fixed vectors $v$: $e_{1}, e_{2}, e_{3}$, and three randomly generated unit vectors (the same for every plot).}
    \label{fig:example_3d_kacs}
\end{figure}

To show that the 1D MKW is an LSH, we compare the rotated vectors $K_{N}^{k}x$ with vectors uniformly distributed on the sphere. Since we want this computation to be cheap, we also want $N$ to be as small as possible. \Cref{fig:example_3d_kacs} shows the effect of applying the modified Kac's walk with different values of $N$ in $\R^{3}$. Although this is only a low-dimensional example, it suggests that $N = 4$ or $N = 5$ is already enough to obtain a nearly uniform distribution on the unit sphere. We now formalize this intuition and extend it to higher-dimensional spaces.

In this section, let $\mu$ be the uniform distribution on the $r-1$ unit sphere, $\sphere{r-1}{1}$. Here, $(\sphere{r-1}{1})^{q}$ represents the Cartesian product of $q$ copies of the $r-1$ unit sphere.

\begin{lemma}[Concentration on spheres]
    \label{lemma:concentration_on_spheres}
    Consider $r \geq 2$, $q \geq 1$, and let $f: (\sphere{r-1}{1})^{q} \to \R$ satisfy $| f(x) - f(y) | \leq \| x - y\|_{2}$ and let $Y \sim \mu^{\kron q}$. Then for every $t \geq 0$
    \begin{align}
        \Prob{f \geq \ExV{f} + t} &\leq e^{-(r-1)t^{2}/2} \label{lemma:concentration_on_spheres_eq1} \\
        \Prob{f \leq \ExV{f} - t} &\leq e^{-(r-1)t^{2}/2} \label{lemma:concentration_on_spheres_eq2}\\
        \var{f} &\leq \frac{1}{r-1}. \label{lemma:concentration_on_spheres_eq3}
    \end{align}
\end{lemma}

\begin{proof}
    From (5.7) in \cite{ledoux_concentration_2005}, the log-Sobolev inequality (LSI) holds on the $r-1$ sphere with constant $r-1$ as
    \begin{align*}
        \text{Ent}( f_{i}^{2} ) & \leq \frac{2}{r-1} \int | \nabla f_{i} |^{2} d \mu,
    \end{align*}
    where $\text{Ent}$ denotes the entropy, $\mu$ is the uniform distribution over the $r-1$ sphere and the expectation is taken over this measure. This inequality can also be expressed as
    \begin{align*}
        \ExV{f_{i}^{2} \log(f_{i}^{2}) } - \ExV{f_{i}^{2}} \log(\ExV{f_{i}^{2}}) &\leq \frac{2}{r-1} \int | \nabla f_{i} |^{2} d \mu.
    \end{align*}
    We now tensorize the LSI. By the subadditivity of the entropy, it extends to a Cartesian product of spheres with the same constant as the non-tensorized one. For $f: (\sphere{r-1}{1})^{q} \to \R$,
    \begin{align}
    \label{proof:lemma:concentration_on_spheres:tensorized_lsi}
        \text{Ent}(f^{2}) &\leq \frac{2}{r-1} \int | \nabla f |^{2} d \mu^{q}
    \end{align}
    The Poincaré inequality for a measure $\mu$ and constant $c_{P}$ is
    \begin{align*}
        \var{f} &\leq c_{P} \ExV{|\nabla f |^{2}},
    \end{align*}
    where the variance and the expectation are taken with respect to $\mu^{q}$. Proposition 5.1.3 from \cite{bakry_analysis_2014} states that a measure which satisfies the LSI also satisfies the Poincaré inequality with the same constant. Here, this constant is $\frac{1}{r-1}$. Thus on the Cartesian product of $q$ copies of the $r-1$ unit sphere,
    \begin{align*}
        \var{f} &\leq \frac{1}{r-1} \ExV{|\nabla f |^{2}}.
    \end{align*}
    Now let $f$ satisfy $|f(x) - f(y)| \leq \| x - y\|_{2}$; then $| \nabla f|^{2} \leq 1$, which gives \cref{lemma:concentration_on_spheres_eq3}. 
    Now define the following function on $\lambda > 0$, $H(\lambda) = \ExV{e^{\lambda(f - \ExV{f})}}$ and set $h(\lambda) = e^{\lambda(f - \ExV{f})/2}$. Since $|\nabla f | \leq 1$, then by using the chain rule, $| \nabla h |^{2} = \frac{\lambda^{2}}{4} | \nabla f |^{2} e^{\lambda(f - \ExV{f})} \leq \frac{\lambda^{2}}{4}e^{\lambda(f - \ExV{f})}$. Notice that the entropy can be written as 
    \begin{align*}
        \text{Ent}(e^{\lambda(f - \ExV{f})}) &= \lambda \ExV{ (f - \ExV{f})e^{\lambda(f - \ExV{f})} } - H(\lambda) \log{ H(\lambda) } \\
        &= \lambda H'(\lambda) - H(\lambda)\log{ H(\lambda) }.
    \end{align*}
    Then the LSI, \cref{proof:lemma:concentration_on_spheres:tensorized_lsi}, in this case becomes
    \begin{align*}
        \lambda H'(\lambda) - H(\lambda) \log{ H(\lambda) } &\leq \frac{\lambda^{2}}{2(r-1)} H(\lambda) \\
        \frac{H'(\lambda)}{\lambda H(\lambda)} - \frac{\log{H(\lambda)}}{\lambda^{2}} &\leq \frac{1}{2(r-1)} \\
        \frac{\partial}{\partial\lambda} \left( \frac{\log{H(\lambda)}}{\lambda} \right) &\leq \frac{1}{2(r-1)}
    \end{align*}
    Due to the definition of $H(\lambda)$, we obtain by direct calculation
    \begin{align*}
        \lim_{\lambda \to 0} \log( H(\lambda) ) /\lambda &= \lim_{\lambda \to 0}\log \left( \ExV{e^{\lambda(f - \ExV{f})}}\right) /\lambda  \\
        &= \ExV{f - \ExV{f}} = 0.
    \end{align*}
    Integrating from $0$ to $\lambda$ and considering the above limit gives
    \begin{align*}
        \frac{\log{H(\lambda)}}{\lambda} &\leq \frac{\lambda}{2(r-1)} \\
        \ExV{ e^{\lambda(f - \ExV{f})} } &\leq e^{\lambda^{2}/2(r-1)}.
    \end{align*}
    Then we apply Markov's inequality to $e^{\lambda(f - \ExV{f})}$ and take $\lambda = (r-1)t$ to yield \cref{lemma:concentration_on_spheres_eq1}. A similar argument can be used to obtain \cref{lemma:concentration_on_spheres_eq2}.
\end{proof}

In the following lemma we link the Kac rotated/reflected vectors to vectors uniformly distributed on spheres. Assume we are sketching a tall and skinny matrix with orthonormal columns and block structure $V = \begin{bmatrix} V_{1}^{\top} & \cdots & V_{p}^{\top} \end{bmatrix}^{\top}$. We want the columns of $K_{N}^{k}V_{k}$ to be as uniform on the sphere as possible. Requiring a scaled version of $K_{N}^{k}V_{k}$ to be Haar distributed is too strong. 

\begin{lemma}[Uniform vs Kac]
    \label{lemma:uniform_vs_kac}
    Let $X_{t} \in \R^{r}$ be the modified Kac's walk starting from $u \in \sphere{r-1}{1}$ and having steps $(a_{i}, b_{i}, \theta_{i})_{i=1}^{t}$. That is, $X_{t} = G(a_{t}, b_{t}, \theta_{t})X_{t-1}$ with probability $\frac{1}{2}$ and $R(a_{t}, b_{t}, \theta_{t})X_{t-1}$ with probability $\frac{1}{2}$. Take $Y_{0} \in \R^{r}$ independent and uniformly distributed on $\sphere{r-1}{1}$, $Y_{0} \sim \mu$. Define another modified Kac's walk with the same pairs but different angles $(a_{t}, b_{t}, \theta_{t}')$ starting at $Y_{0}$ with $\theta_{t}' = \theta_{t} \pm (\alpha_{t} - \alpha_{t}')$ where $\alpha_{t} = \arctantwo(X_{t-1}(b_{t}), X_{t-1}(a_{t}))$ and $\alpha_{t}' = \arctantwo(Y_{t-1}(b_{t}), Y_{t-1}(a_{t}))$, with the convention $\arctantwo(0,0) = 0$ and all angles taken modulo $2\pi$. Take $\theta_{t}' = \theta_{t} + (\alpha_{t} - \alpha_{t}')$ if $G(a_{t}, b_{t}, \theta_{t})$ was selected, otherwise take $\theta_{t}' = \theta_{t} - (\alpha_{t} - \alpha_{t}')$. Let $D_{t} \in \R^{r}$ be defined entrywise as $D_{t}(i) = X_{t}^{2}(i) - Y_{t}^{2}(i)$ let $\mathcal{F}_{t-1}$ denote the history $(X_{0}, \dots, X_{t-1}, Y_{0}, \dots, Y_{t-1})$ of both walks, and let $\kappa = 1 - \frac{r+2}{2r(r-1)}$. Then
    \begin{enumerate}
        \item $Y_{t} \sim \mu$ for every $t$ \label{lemma:uniform_vs_kac:item1}
        \item $\ExV{\| D_{t} \|_{2}^{2} | \mathcal{F}_{t-1}} = \kappa \| D_{t-1} \|_{2}^{2}$. Consequently $\ExV{\| D_{N} \|_{2}^{2}} = \kappa^{N} \ExV{\| D_{0} \|_{2}^{2}} \leq 2 \kappa^{N}$ with $\kappa = 1 - \frac{r+2}{2r(r-1)} \leq e^{-1/(2r)}.$ \label{lemma:uniform_vs_kac:item2}
        \item If every coordinate is touched by the walk by time $N$, then $\| X_{N} - Y_{N} \|_{2}^{2} \leq \| D_{N} \|_{1} \leq \sqrt{r} \| D_{N} \|_{2}$. \label{lemma:uniform_vs_kac:item3}
    \end{enumerate}
\end{lemma}

\begin{proof}
    A step of the modified Kac's walk changes only a single pair of coordinates. We start by writing a step of the modified Kac's walk in polar coordinates. For coordinates $a_{t}$ and $b_{t}$ let $\rho_{t} = \sqrt{ X_{t}^{2}(a_{t}) + X_{t}^{2}(b_{t}) }$ and $\rho_{t}' = \sqrt{ Y_{t}^{2}(a_{t}) + Y_{t}^{2}(b_{t}) }$. By definition, $\theta_{t}' \pm \alpha_{t}' = \theta_{t} \pm \alpha_{t}$ modulo $2\pi$, so the resulting angles in $X_{t}$ and $Y_{t}$ are the same. Set $\phi_{t} = \theta_{t} \pm \alpha_{t}$. Notice that $\theta_{t}$ is uniform on $[0, 2\pi)$ and independent of $\mathcal{F}_{t-1}$. By translation invariance of the uniform distribution modulo $2\pi$, $\theta_{t}$ and $\phi_{t}$ are uniform on $[0, 2\pi)$. For each modified random walk we can write these entries in polar coordinates as
    \begin{align*}
        \begin{bmatrix} X_{t}(a_{t}) \\ X_{t}(b_{t}) \end{bmatrix} &= \rho_{t} \begin{bmatrix} \cos(\phi_{t}) \\ \sin(\phi_{t}) \end{bmatrix}, & \begin{bmatrix} Y_{t}(a_{t}) \\ Y_{t}(b_{t}) \end{bmatrix} &= \rho_{t}' \begin{bmatrix} \cos(\phi_{t}) \\ \sin(\phi_{t}) \end{bmatrix}.
    \end{align*}
    
    For \cref{lemma:uniform_vs_kac:item1}, since $\theta_{t}$ is uniform and independent of the past steps, $\theta_{t}'$ is also uniform given $\mathcal{F}_{t-1}$, and the pair and type of step $t$ are independent of $\mathcal{F}_{t-1}$. Hence, given $\mathcal{F}_{t-1}$, $Y_{t}$ is obtained from $Y_{t-1}$ by one step of the modified Kac's walk, and $(Y_{t})_{t \geq 0}$ is a Markov chain whose transition kernel is that step. The uniform measure $\mu$ on the unit sphere is invariant under every fixed rotation and reflection, hence under this kernel, and since $Y_{0} \sim \mu$ we get $Y_{t} \sim \mu$ for every $t$.
    
    We now show \cref{lemma:uniform_vs_kac:item2}. A rotation along the $a_{t}$ and $b_{t}$ coordinates changes only $D_{t-1}(a_{t})$ and $D_{t-1}(b_{t})$. Similarly to $X_{t}$ and $Y_{t}$ we write this in polar coordinates as 
    \begin{align*}
        \begin{bmatrix} D_{t}(a) \\ D_{t}(b) \end{bmatrix} &= (D_{t-1}(a) + D_{t-1}(b)) \begin{bmatrix} \cos^{2}(\phi_{t}) \\ \sin^{2}(\phi_{t}) \end{bmatrix}
    \end{align*}
    
    The other entries of $D_{t}$ are equal to those of $D_{t-1}$, hence
    \begin{align}
        \label{lemma:uniform_vs_kac:eq1}
        \| D_{t} \|_{2}^{2} - \| D_{t-1} \|_{2}^{2} = (D_{t-1}(a_{t}) + D_{t-1}(b_{t}))^{2} ( \cos^{4}(\phi_{t}) + \sin^{4}(\phi_{t}) ) - D_{t-1}(a_{t})^{2} - D_{t-1}(b_{t})^{2}.
    \end{align}
    
    Since $\phi \sim \unif{[0, 2\pi)}$ then $\ExV{\cos^{4}(\phi_{t})} = \ExV{\sin^{4}(\phi_{t})} = 3/8$. Taking the expectation over $\phi_{t}$ and conditioning on $\mathcal{F}_{t-1}$ and on a pair $(a,b)$ yields
    \begin{align}
        \ExV{ \| D_{t} \|_{2}^{2} - \| D_{t-1} \|_{2}^{2} } &= \frac{3}{4} ( D_{t-1}(a) + D_{t-1}(b) )^{2} - D^{2}_{t-1}(a) - D^{2}_{t-1}(b) \nonumber \\
        &= -\frac{1}{4} ( D^{2}_{t-1}(a) + D^{2}_{t-1}(b) ) + \frac{3}{2} D_{t-1}(a)D_{t-1}(b). \label{lemma:uniform_vs_kac:eq2}
    \end{align}
    The pair $(a,b)$ is chosen uniformly from all pairs, so each pair is selected with probability $\frac{2}{r(r-1)}$. Each coordinate lies in $r-1$ pairs, thus
    \begin{align}
        \label{lemma:uniform_vs_kac:eq3}
        \sum_{a< b} ( D^{2}_{t-1}(a) + D^{2}_{t-1}(b) ) = (r-1) \| D_{t-1} \|_{2}^{2}
    \end{align}
    Furthermore, as both $X_{t}$ and $Y_{t}$ are unit vectors, then $\sum_{i = 1}^{r} D_{t-1}(i) = \| X_{t-1} \|_{2}^{2} - \| Y_{t-1} \|_{2}^{2} = 0$. Hence
    \begin{align}
        \label{lemma:uniform_vs_kac:eq4}
        \sum_{a<b} D_{t-1}(a)D_{t-1}(b) = \frac{1}{2} \left( \left( \sum_{i = 1}^{r} D_{t-1}(i) \right)^{2} - \| D_{t-1}\|_{2}^{2} \right).
    \end{align}
    Combining \cref{lemma:uniform_vs_kac:eq2}, \cref{lemma:uniform_vs_kac:eq3}, and \cref{lemma:uniform_vs_kac:eq4} and summing over all pairs yields
    \begin{align*}
        \ExV{ \| D_{t} \|^{2}_{2} - \| D_{t-1} \|_{2}^{2} | \mathcal{F}_{t-1} } &= \frac{2}{r(r-1)} \left( -\frac{r-1}{4} - \frac{3}{4} \right) \| D_{t-1} \|_{2}^{2} \\
        &= -\frac{r+2}{2r(r-1)} \| D_{t-1} \|_{2}^{2}.
    \end{align*}
    This means that $\ExV{\| D_{t} \|_{2}^{2}| \mathcal{F}_{t-1}} = \kappa \| D_{t-1} \|_{2}^{2}$ with $\kappa = 1 - \frac{r+2}{2r(r-1)}$. Furthermore, as $X_{0}$ and $Y_{0}$ are unit vectors, then $\|D_{0}\|_{2}^{2} \leq 2$ thus $\ExV{\| D_{N} \|_{2}^{2}} = \kappa^{N} \ExV{\| D_{0} \|_{2}^{2}} \leq 2 \kappa^{N}$.
    
    To prove \cref{lemma:uniform_vs_kac:item3}, notice that for a touched pair at time $t$ we get $X_{t}(a_{t})Y_{t}(a_{t}) = \rho_{t} \rho_{t}' \cos^{2}(\phi_{t}) \geq 0$ and $X_{t}(b_{t})Y_{t}(b_{t}) = \rho_{t} \rho_{t}' \sin^{2}(\phi_{t}) \geq 0$. A coordinate is kept the same until it is sampled again. So for the last step $N$, touched coordinates we get $X_{N}(i)Y_{N}(i) \geq 0$. For these touched coordinates in the last step we get $| X_{N}(i) - Y_{N}(i) |^{2} \leq | X_{N}^{2}(i) - Y_{N}^{2}(i) |$. If every coordinate in $u$ is touched by time $N$ then also every coordinate of $Y_{0}$ is touched. Summing over all the $r$ coordinates gives $\| X_{N} - Y_{N} \|_{2}^{2} \leq \| D_{N} \|_{1}$. The final inequality follows from Cauchy--Schwarz.
\end{proof}

An interesting difference between the 1D RHT and the 1D MKW is the lack of the diagonal Rademacher matrices in the second one. In the 1D RHT, the outer diagonal Rademacher matrices make $\ExV{U^{\top}U \mid D^{1}, \ldots, D^{p}} = I$ exactly. The following lemma shows that, on the event that every coordinate is touched, the reflections used in the 1D MKW absorb random signs, so adding extra diagonal Rademacher matrices is not needed for our proofs.

\begin{lemma}[Absorbing random signs]
    \label{lemma:absorbing_random_signs}
    Let $K_{N} \in \R^{r \times r}$ be a modified Kac's walk with steps $(a_{t}, b_{t}, \theta_{t})_{t = 1}^{N}$ and let $D = \diag{\xi_{1}, ..., \xi_{r}}$ be a diagonal matrix with independent Rademacher entries and independent of $K_{N}$. Let $\mathcal{E}$ be the event that $K_{N}$ touches every coordinate $[r]$. There exists a modified Kac's walk $K_N'$, with the same pairs $(a_t,b_t)_{t=1}^N$ and the same distribution as $K_N$, such that $DK_N = K_N'$ on $\mathcal{E}$. We also obtain $\Prob{\mathcal{E}^{c}} \leq r(1 - \frac{2}{r})^{N}$.
\end{lemma}

\begin{proof}
    Let the steps of the modified Kac's walk $K_{N}$ be $(a_{t}, b_{t}, \theta_{t})_{t = 1}^{N}$ and let $\hat{R}_{t}$ be the Givens rotations or reflections used.  For every entry $c$ that is touched, let $\tau(c)$ be the last step that touches such index. For $\hat{t} \leq N$ let $E_{\hat{t}}$ be the diagonal matrix whose $c$th entry is $\xi_{c}$ if $c = a_{\hat{t}}$ or $c = b_{\hat{t}}$, and $\tau(c) = \hat{t}$, and $1$ otherwise. Let $E_{u}$ be the diagonal matrix whose $c$th entry is $\xi_{c}$ if $c$ is never touched until step $N$ and $1$ otherwise. Each $\xi_{c}$ appears in exactly one of the diagonal matrices, so $D = E_{u}E_{N}E_{N-1}\cdots E_{1}$.
    Notice that if a coordinate $c$ was last touched at step $s$, for $c = a_{t}$ or $c = b_{t}$ and $t > s$ $E_{s}(a_{t}, a_{t}) = E_{s}(b_{t}, b_{t}) = 1$. After step $s$, the random rotations/reflections $\hat{R}_{t}$ act on only two coordinates at a time, both different from $c$, so $E_{s}$ commutes with $\hat{R}_{t}$ for all $s < t$. Moving $E_{N-1} \cdots E_{1}$ to the right of $\hat{R}_{N}$, then $E_{N-2} \cdots E_{1}$ to the right of $\hat{R}_{N-1}$ and so on gives
    \begin{align*}
        DK_{N} = E_{u} ( E_{N}\hat{R}_{N} )( E_{N-1}\hat{R}_{N-1} ) \cdots ( E_{1}\hat{R}_{1} ).
    \end{align*}
    Now, the matrix $E_{t}$ is the identity outside $(a_{t}, a_{t})$ and $(b_{t}, b_{t})$. Now let's consider the case that $\hat{R}_{t} = G(a_{t}, b_{t}, \theta_{t}) = G_{t}$, and let $c = a_{t}$, then the block changed is
    \begin{align*}
        \begin{bmatrix}
            (E_{t} G_{t})(a_{t}, a_{t}) & (E_{t} G_{t})(a_{t}, b_{t}) \\
            (E_{t} G_{t})(b_{t}, a_{t}) & (E_{t} G_{t})(b_{t}, b_{t})
        \end{bmatrix} &= 
        \begin{bmatrix}
            \xi_{c} \cos(\theta_{t}) & - \xi_{c} \sin(\theta_{t}) \\
            \sin(\theta_{t}) & \cos(\theta_{t}) 
        \end{bmatrix}
    \end{align*}
    Thus, $E_{t} G_{t} = G(a_{t}, b_{t}, \theta_{t})$ if $\xi_{c} = 1$ and $E_{t} G_{t} = R(a_{t}, b_{t}, \pi - \theta_{t})$ if $\xi_{c} = -1$. For $c = b_{t}$ we get
    \begin{align*}
        \begin{bmatrix}
            (E_{t} G_{t})(a_{t}, a_{t}) & (E_{t} G_{t})(a_{t}, b_{t}) \\
            (E_{t} G_{t})(b_{t}, a_{t}) & (E_{t} G_{t})(b_{t}, b_{t})
        \end{bmatrix} &= 
        \begin{bmatrix}
            \cos(\theta_{t}) & - \sin(\theta_{t}) \\
            \xi_{c} \sin(\theta_{t}) & \xi_{c} \cos(\theta_{t}) 
        \end{bmatrix}
    \end{align*}
    Then $E_{t} G_{t} = G(a_{t}, b_{t}, \theta_{t})$ if $\xi_{c} = 1$ and $E_{t} G_{t} = R(a_{t}, b_{t}, -\theta_{t})$ if $\xi_{c} = -1$. If both coordinates $a_{t}$ and $b_{t}$ happened to be touched last at this time step then we have
    \begin{align*}
        \begin{bmatrix}
            (E_{t} G_{t})(a_{t}, a_{t}) & (E_{t} G_{t})(a_{t}, b_{t}) \\
            (E_{t} G_{t})(b_{t}, a_{t}) & (E_{t} G_{t})(b_{t}, b_{t})
        \end{bmatrix} &= 
        \begin{bmatrix}
            \xi_{a_{t}}\cos(\theta_{t}) & - \xi_{a_{t}}\sin(\theta_{t}) \\
            \xi_{b_{t}} \sin(\theta_{t}) & \xi_{b_{t}} \cos(\theta_{t}) 
        \end{bmatrix}
    \end{align*}
    When $\xi_{a_{t}} = \xi_{b_{t}}$ then we obtain $G(a_{t}, b_{t}, \theta_{t})$ or $G(a_{t}, b_{t}, \theta_{t} + \pi)$. When the signs are different we obtain one of the previously discussed cases. In either of these cases the resulting rotation/reflection stays within the Givens family. The case for $\hat{R}_{t} = R(a_{t}, b_{t}, \theta_{t})$ follows similarly. 

    Define $K_N' = (E_N\hat R_N)\cdots(E_1\hat R_1)$, so that $DK_N = E_uK_N'$ and $E_u = I$ on $\mathcal{E}$. Conditionally on the pairs $(a_t,b_t)_{t=1}^N$ and on $D$, the matrices $E_t$ are fixed, and each map $\hat R_t \mapsto E_t\hat R_t$ either keeps the type of the step and shifts its angle by $0$ or $\pi$, or swaps rotation and reflection and maps $\theta_t$ to $\pi-\theta_t$ or $-\theta_t$. These maps preserve the uniform distribution of the type and the angle. Since the types and angles of $K_N$ are i.i.d. and independent of the pairs and of $D$, so are those of $K_N'$. Hence $K_N'$ is a modified Kac's walk with the same distribution as $K_N$.
    
    Finally, a step touches a fixed coordinate with probability $2/r$. A union bound over the $r$ coordinates gives $\Prob{\mathcal{E}^{c}} \leq r(1 - \frac{2}{r})^{N}$.
\end{proof}

Without the absorption event the 1D MKW is not exactly centered. A single step $J$ has zero mean on the selected plane and leaves every other coordinate fixed, so $\ExV{J} = (1 - 2/r)I$ and, by independence of the steps, $\ExV{K_{N}} = a I$ with $a = (1-2/r)^{N}$. For independent blocks $\ExV{(K_{N}^{i})^{\top}K_{N}^{j}} = a^{2}I$ for $i \neq j$, hence
\begin{align*}
    \ExV{U^{\top}U} = (1 - a^{2})I + a^{2}\Big(\sum_{i} V_{i}\Big)^{\top}\Big(\sum_{i} V_{i}\Big),
\end{align*}
which differs from $I$ when $r > 2$. For example $V_{1} = V_{2} = Q/\sqrt{2}$ with $Q^{\top}Q = I$ gives $(1 + a^{2})I$. Since $\| \sum_{i} V_{i} \|_{2}^{2} \leq p$, the bias has norm at most $a^{2}p \leq p e^{-4N/r}$, which is negligible for the values of $N$ below, and our results do not rely on exact isotropy: \cref{theorem:loss_of_orthogonality_1d_mkw} works with the signed matrix provided by \cref{lemma:absorbing_random_signs}.

We now proceed to show that the 1D MKW homogenizes row norms with high probability. 

\begin{theorem}[1D MKW row norms homogenization]
    \label{theorem:1d_mkw_row_norms_homogenization}
    Let $\hat{H} \in \R^{r \times m}$ be the 1D MKW as previously defined and let $V \in \R^{m \times n}$, $m \geq n$, have orthonormal columns. For $\delta \in (0,1)$ and $\varepsilon \in (0,1]$ assume that
    \begin{align*}
        N &\geq 2r \log\left( \frac{8m^{2}r^{2}}{\varepsilon^{4}n^{2}\delta}\right).
    \end{align*}
    Then the norms of the rows of $\hat{H}V$ are homogenized with high probability, i.e.
    \begin{align}
        \Prob{ \max_{k \in [r]} \| e_{k}^{\top}\hat{H}V \|_{2} \leq (1 + \varepsilon)\sqrt{\frac{n}{r}} + \sqrt{\frac{2\log(2r/\delta)}{r-1}} } & \geq 1 - \delta.
    \end{align}
\end{theorem}

\begin{proof}
    Let $U = \hat{H}V$. In this proof, we link $e_{k}^{\top}U$ to a Haar distribution and then use \cref{lemma:uniform_vs_kac} to link it back to random Givens rotations. For the Haar case, let $Q^{i} \in \R^{r \times r}$ be Haar distributed, so that $e_{k}^{\top}Q^{i} \sim \unif{ \sphere{r-1}{1}}$. Then write $\tilde{U} = \begin{bmatrix} Q^{1} & \cdots & Q^{p} \end{bmatrix}V = \sum_{i = 1}^{p}Q^{i}V_{i}$ with $V_{i} \in \R^{r \times n}$. Then $e_{k}^{\top}\tilde{U} = \sum_{i = 1}^{p} e_{k}^{\top}Q^{i}V_{i} = \begin{bmatrix} e_{k}^{\top}Q^{1} & \cdots & e_{k}^{\top}Q^{p} \end{bmatrix}V$. Let $\tilde{z}_{i} = Q^{i\top}e_{k}$ and define $\tilde{z} = \begin{bmatrix} \tilde{z}_{1}^{\top} & \cdots & \tilde{z}_{p}^{\top} \end{bmatrix}^{\top}$. Now define $f: (\sphere{r-1}{1})^{p} \to \R$ as
    \begin{align*}
        f(\tilde{z}_{1}, ..., \tilde{z}_{p}) &= \| V^{\top} \tilde{z} \|_{2} = \| e_{k}^{\top} \tilde{U} \|_{2}.
    \end{align*}
    Since $V$ has orthonormal columns, then $f$ is Lipschitz with constant $1$, $| f(x) - f(y) | \leq \| x - y\|_{2}$. In order to use \cref{lemma:concentration_on_spheres} we need to compute $\ExV{f}$. To do so, we use Jensen's inequality, the independence of the $\tilde{z}_{i}$, and $\ExV{\tilde{z}\tilde{z}^{\top}} = \frac{1}{r}I$. Then
    \begin{align*}
        \ExV{f} &\leq \left( \ExV{f^{2}} \right)^{1/2} = \left( \frac{1}{r} \tr{V^{\top}V} \right)^{1/2} = \sqrt{\frac{n}{r}}.
    \end{align*}
    Using this bound and \cref{lemma:concentration_on_spheres} we get
    \begin{align}
        \label{theorem:1d_mkw_row_norms_homogenization:eq1}
        \Prob{f \geq \sqrt{\frac{n}{r}} + t } \leq e^{-(r-1)t^{2}/2}.
    \end{align}
    A union bound over the $r$ rows and setting $t = \sqrt{\frac{2}{r-1}\log(r/\delta)}$ yields
    \begin{align*}
        \Prob{ \max_{k \in [r]} \| e_{k}^{\top} \tilde{U} \|_{2} \leq \sqrt{\frac{n}{r}} + \sqrt{ \frac{2\log(r/\delta)}{r-1} } } &\geq 1 - \delta.
    \end{align*}
    With this result for uniform distributions on $(\sphere{r-1}{1})^{p}$, we now turn to the modified Kac's walk. First notice that $K^{i}_{N}$ and $K^{i\top}_{N}$ are both modified Kac's walks and they both touch the same indices. Transposing reverses the order in which the rotations/reflections are applied. Furthermore if at step $t$, $G(a_{t}, b_{t}, \theta_{t})$ is applied, then $G(a_{t}, b_{t}, \theta_{t})^{\top} = G(a_{t}, b_{t}, -\theta_{t})$. If, on the other hand, $R(a_{t}, b_{t}, \theta_{t})$ is applied at step $t$, then $R(a_{t}, b_{t}, \theta_{t})^{\top} = R(a_{t}, b_{t}, \theta_{t})$. 
    
    Similarly to before, write $U = \sum_{i = 1}^{p} K_{N}^{i}V_{i}$. Then $e_{k}^{\top}U = \begin{bmatrix} e_{k}^{\top}K_{N}^{1} & \cdots & e_{k}^{\top}K_{N}^{p} \end{bmatrix}V$. Let $z_{i} = K_{N}^{i\top}e_{k}$ and define $z = \begin{bmatrix} z_{1}^{\top} & \cdots & z_{p}^{\top} \end{bmatrix}^{\top}$. Then $\| e_{k}^{\top} U \|_{2} = \| V^{\top}z\|_{2}$. We now make use of \cref{lemma:uniform_vs_kac} with $u = e_{k}$. First notice that 
    \begin{align}
        \label{theorem:1d_mkw_row_norms_homogenization:eq2}
        \|V^{\top}z \|_{2} &\leq \| V^{\top}\tilde{z}\|_{2} + \| z - \tilde{z}\|_{2} ,& \text{with} &&  \| z - \tilde{z} \|_{2}^{2} \leq \sum_{i = 1}^{p} \| z_{i} - \tilde{z}_{i}\|_{2}^{2}.
    \end{align}
    There are three events whose probability we must bound. The first one is $\mathcal{E}_{1} = \{ \text{some } K_{N}^{i} \text{ does not touch some index in } [r] \}$. By \cref{lemma:absorbing_random_signs} and a union bound over the $p$ blocks, $\Prob{\mathcal{E}_{1}} \leq pr(1-2/r)^{N} \leq m e^{-2N/r}$. This event does not depend on $k$.
    
    Let $D_{N}^{(i)}$ be the vector of \cref{lemma:uniform_vs_kac} for block $i$. Outside $\mathcal{E}_{1}$, \cref{lemma:uniform_vs_kac:item3} of \cref{lemma:uniform_vs_kac} gives

    \begin{align*}
        \sum_{i = 1}^{p} \| z_{i} - \tilde{z_{i}} \|_{2}^{2} \leq \sqrt{r} \sum_{i = 1}^{p} \| D_{N}^{(i)} \|_{2}
    \end{align*}

    Let $\mathcal{E}_{2} = \{ \sum_{i = 1}^{p} \|D_N^{(i)}\|_2^2 > \varepsilon^4n^2/(pr^3) \}$. From \cref{lemma:uniform_vs_kac}, $\ExV{ \sum_{i = 1}^{p} \| D_{N}^{(i)} \|_{2}^{2} } \leq 2p\kappa^{N}$. So Markov's inequality gives $\mathbb{P}(\mathcal{E}_{2}) \leq 2p^{2}r^{3}\kappa^{N}/(\varepsilon^{4}n^{2})$. Outside $\mathcal{E}_{1}\cup\mathcal{E}_{2}$, the Cauchy--Schwarz inequality $\sum_{i=1}^{p}\|D_{N}^{(i)}\|_{2} \leq \sqrt{p}\,\big(\sum_{i=1}^{p}\|D_{N}^{(i)}\|_{2}^{2}\big)^{1/2}$ gives $\|z-\tilde z\|_{2}^{2} \le \sqrt{rp}\,\varepsilon^{2}n/(\sqrt{p}\,r^{3/2}) = \varepsilon^{2} n/r$.
    
    The last quantity left to bound in \cref{theorem:1d_mkw_row_norms_homogenization:eq2} is $\| V^{\top}\tilde{z}\|_{2}$. Let $\mathcal{E}_{3} = \{ \| V^{\top}\tilde{z} \|_{2} > \sqrt{\frac{n}{r} } + t \}$. From \cref{theorem:1d_mkw_row_norms_homogenization:eq1}, $\Prob{\mathcal{E}_{3}} \leq e^{-(r-1)t^{2}/2}$.

    Outside of these events and using \cref{theorem:1d_mkw_row_norms_homogenization:eq2}, 
    \begin{align*}
        \| e_{k}^{\top} U \|_{2} &\leq \| V^{\top} \tilde{z} \|_{2} + \| V^{\top} (z - \tilde{z} )\|_{2} \leq \sqrt{\frac{n}{r}} + t + \varepsilon \sqrt{\frac{n}{r}}.
    \end{align*}
    
    We take $t = \sqrt{2 \log(2r/\delta)/(r-1)}$ and apply a union bound over these events and over all the $r$ rows to obtain a failure probability of at most $me^{-2N/r} + 2m^{2}r^{2}\kappa^{N}/(\varepsilon^{4}n^{2}) + \delta/2$. 
    \begin{align*}
        me^{-2N/r} &\leq \frac{\delta}{8} & \text{since} \;\; \frac{2N}{r} \geq \log\left( \frac{8m^{2}r^{2}}{\varepsilon^{4}n^{2}\delta} \right) \\
        \frac{2m^{2}r^{2}\kappa^{N}}{\varepsilon^{4}n^{2}} &\leq \frac{\delta}{4} & \text{since } \kappa^{N} \leq e^{-N/(2r)} \leq \frac{\varepsilon^{4}n^{2}\delta}{8m^{2}r^{2}}
    \end{align*}
\end{proof}

Finally we can conclude that $\Hat{H}$ is near orthogonal via the following theorem. 

\begin{theorem}[Loss of orthogonality, 1D MKW]
    \label{theorem:loss_of_orthogonality_1d_mkw}
    Let $V \in \R^{m \times n}$ with $m \geq n$ be a matrix with orthonormal columns, $\hat{H} \in \R^{r \times m}$ be the 1D MKW defined as before, and set $U = \Hat{H}V$. If
    \begin{align*}
        r &\geq \frac{256}{3\varepsilon_{0}^{2}}\left( n + \log\left( \frac{384r}{\delta^{2}\varepsilon_{0}^{2}} \right) \right) \log\left( \frac{4n}{\delta} \right) & \text{and}\\
        N &\geq 4r \log \left( \frac{40mr}{n\delta\varepsilon_{0}} \right),
    \end{align*}
    then for any $\varepsilon_{0}, \delta \in (0, 1)$ we have
    \begin{align*}
        \Prob{ \| U^{\top}U - I \|_{2} \leq \varepsilon_{0} } &\geq 1 - \delta.
    \end{align*}
\end{theorem}

\begin{proof}
    The strategy of this proof is to associate a signed modified Kac's walk, $D_{i}K_{N}^{i'}$ to each of the 1D MKW's blocks $K_{N}^{i}$ via \cref{lemma:absorbing_random_signs}. Then we condition on the steps $(a_{t}, b_{t}, \theta_{t})_{t = 1}^{N}$ and provide a fourth moment bound using the diagonal Rademacher entries. We use \cref{theorem:1d_mkw_row_norms_homogenization} to bound the quantities required in \cref{theorem:matrix_chernoff} to finally use such bound over the random signs.
    For the $p$ blocks in the 1D MKW consider independent diagonal Rademacher matrices $D^{i}$. Let $\mathcal{E}_{1}$ be the event that every $K_{N}^{i}$ touches every index. 

    Let $U' = [D^1K_N^1 \;\cdots\; D^pK_N^p]V$. By \cref{lemma:absorbing_random_signs} there are independent modified Kac's walks $K_N^{i\prime}$, with the same distribution as $K_N^i$, such that $D^iK_N^i = K_N^{i\prime}$ on $\mathcal{E}_1$. Then $U'' = [K_N^{1\prime} \cdots K_N^{p\prime}]V$ has the same distribution as $U$ and $U'' = U'$ on $\mathcal{E}_1$, so
    
    \begin{align*}
        \Prob{ \| U^{\top}U - I \|_{2} > \varepsilon_{0} } &\leq \Prob{ \| U^{'\top}U' - I \|_{2} > \varepsilon_{0} } + \Prob{\mathcal{E}_{1}^{c}}.
    \end{align*}
    Using a union bound over the $m$ possible indices yields $\Prob{\mathcal{E}_{1}^{c}} \leq m(1 - 2/r)^{N} \leq m e^{-2N/r}$. Since $n \leq r$ and $\varepsilon_{0} < 1$ then the condition on $N$ gives us
    \begin{align*}
        e^{-2N/r} &\leq \left( \frac{n \delta \varepsilon_{0}}{40mr} \right)^{8} \leq \left( \frac{\delta}{40m} \right)^{8},
    \end{align*}
    thus $\Prob{\mathcal{E}_{1}^{c}} \leq \delta/8$. We now proceed to bound $\Prob{ \| U^{'\top}U' - I \|_{2} > \varepsilon_{0} }$.

    For $k \in [r]$, let $\xi_{k} = \begin{bmatrix} \xi_{1, k} & \cdots & \xi_{p, k} \end{bmatrix}^{\top} \in \R^{p}$. Consider $W_{k} \in \R^{p \times n}$ the matrix whose $i$-th row is $e_{k}^{\top}K_{N}^{i}V_{i}$. Define $u_{k}$ as follows
    \begin{align*}
        u_{k} = U^{'\top} e_{k} &= \sum_{i = 1}^{p} \xi_{i,k}V_{i}^{\top}K_{N}^{i\top}e_{k} = W_{k}^{\top} \xi_{k} \\
        \Rightarrow U^{'\top} U' &= \sum_{k = 1}^{r} u_{k}u_{k}^{\top}.
    \end{align*}
    Conditionally on the modified Kac's walks $K_{N}^{i}$, the matrices $W_{k}$ are fixed. All $\xi_{1}, ..., \xi_{r}$ are independent vectors with independent Rademacher entries corresponding to the entries of $D^{i}$. The $u_{k}$ are thus conditionally independent as they are just a fixed matrix times independent Rademacher vectors. Conditionally on the modified Kac's walks, $\ExV{u_{k}u_{k}^{\top}} = W_{k}^{\top}W_{k}$. Similarly to the 1D HRHT case we get that
    \begin{align}
        \label{theorem:loss_of_orthogonality_1d_mkw:eq1}
        \sum_{k = 1}^{r} W_{k}^{\top}W_{k} &= \sum_{i = 1}^{p} V_{i}^{\top} K_{N}^{i\top} \left( \sum_{k = 1}^{r} e_{k}e_{k}^{\top} \right) K_{N}^{i} V_{i} = \sum_{i = 1}^{p} V_{i}^{\top}V_{i} = I.
    \end{align}
    Conditionally on the $K_{N}^{i}$, $\ExV{U^{'\top}U'} = I$ for every $N$. For $x \in \R^{n}$ let $y = W_{k}x \in \R^{p}$. Then
    \begin{align*}
        \ExV{ \langle u_{k}, x \rangle^{4} | K_{N}^{1}, ..., K_{N}^{p} } &= \ExV{ \left( \sum_{i = 1}^{p} \xi_{i, k} y_{i}  \right)^{4}} \\
        &= \sum_{i = 1}^{p} y_{i}^{4} + 3 \sum_{i \neq j}^{p} y_{i}^{2} y_{j}^{2} \\
        &\leq 3 \| W_{k} x \|_{2}^{4}.
    \end{align*}
    Now set $\delta' = \frac{\delta^{2}\varepsilon_{0}^{2}}{192}$, $\eta = \frac{\delta \varepsilon_{0}^{2}}{48}$, $b = 2 \sqrt{\frac{n}{r}} + \sqrt{\frac{2\log(2r/\delta')}{r-1}}$, and the event 
    \begin{align*}
        \mathcal{E}_{2} = \{ \max_{k \in [r]} \| u_{k} \|_{2} \leq b \}.
    \end{align*}
    Because $\delta' = \delta \eta / 4$ we have
    \begin{align*}
        \frac{8m^{2}r^{2}}{n^{2}\delta'} &= \frac{1536 m^{2}r^{2}}{n^{2}\delta^{2}\varepsilon_{0}^{2}} \leq \left( \frac{40 mr}{n\delta \varepsilon_{0}} \right)^{2}.
    \end{align*}
    So the condition on $N$ implies the condition in \cref{theorem:1d_mkw_row_norms_homogenization} with $\varepsilon = 1$ and $\delta = \delta'$. Although $U'$ is not a 1D MKW, \cref{theorem:1d_mkw_row_norms_homogenization} still applies to it: $e_{k}^{\top}U' = \sum_{i} \xi_{i,k} e_{k}^{\top}K_{N}^{i}V_{i}$, so in its proof $z_{i}$ and $\tilde{z}_{i}$ are replaced by $\xi_{i,k}z_{i}$ and $\xi_{i,k}\tilde{z}_{i}$, the latter are still independent and uniform on the sphere, and $\|\xi_{i,k}(z_{i} - \tilde{z}_{i})\|_{2} = \|z_{i} - \tilde{z}_{i}\|_{2}$. Then using this theorem yields $\Prob{\mathcal{E}_{2}} \geq 1 - \delta'$. Define the random variable $Y$ depending on the $K_{N}^{i}$ as $Y = \Prob{ \mathcal{E}_{2}^{c} | K_{N}^{1}, ..., K_{N}^{p} }$. Since $\ExV{Y} = \Prob{\mathcal{E}_{2}^{c}} \leq \delta'$ then using Markov's inequality gives $\Prob{ Y > \eta }\leq \delta'/\eta = \delta/4$. 

    Finally we apply the matrix Chernoff bound over the random signs. Here we condition on a fixed realization of the $K_{N}^{i}$ with $Y \leq \eta$.  Define the following set of independent positive semidefinite matrices
    \begin{align*}
        X_{k} = \begin{cases}
            u_{k}u_{k}^{\top} & \text{ if } \| u_{k}\|_{2}\leq b \\
            0 & \text{otherwise,}
        \end{cases}
    \end{align*}
    where $0$ is the $n \times n$ matrix whose entries are all zero. By construction $\lambda_{\max}(X_{k}) \leq R = b^{2}$, and on $\mathcal{E}_{2}$, we have $\sum_{k}X_{k} = U^{'\top}U'$. Since $u_{k}u_{k}^{\top} \succeq X_{k}$ then from \cref{theorem:loss_of_orthogonality_1d_mkw:eq1} we get $\lambda_{\max}\left( \sum_{k} \ExV{X_{k}} \right) \leq 1$. For any unit vector $x \in \R^{n}$, using the Cauchy--Schwarz inequality and the law of iterated expectation yields
    \begin{align*}
        x^{\top} \ExV{X_{k}} x &\geq \| W_{k} x \|_{2}^{2} - \ExV{ \langle u_{k}, x \rangle^{2} \mathbb{I}_{\mathcal{E}_{2}^{c}} } \\
        &\geq \| W_{k} x \|_{2}^{2} - \sqrt{3} \| W_{k} x \|_{2}^{2} \sqrt{\eta},
    \end{align*}
    where $\mathbb{I}_{\mathcal{E}_{2}^{c}} $ is the indicator of the complement of event $\mathcal{E}_{2}$. Summing this bound over $k$ for a fixed unit vector $x$, using \cref{theorem:loss_of_orthogonality_1d_mkw:eq1}, and then minimizing over $x$ yields
    \begin{align*}
        \lambda_{\min}\left( \sum_{k = 1}^{r} \ExV{X_{k}} \right) &\geq 1 - \sqrt{3 \eta} \\
        &\geq 1 - \varepsilon_{0}\sqrt{\delta}/4 \\
        &\geq 1 - \varepsilon_{0}/4.
    \end{align*}
    Now we have all the required parameters to use \cref{theorem:matrix_chernoff}. For the lower tail we apply it with $\varepsilon_{0}/2$ and use $(1- \varepsilon_{0}/2)(1 - \varepsilon_{0}/4) \geq 1 - \varepsilon_{0}$ and $\mu_{\min} \geq 3/4$. For the upper tail we apply it with $\varepsilon_{0}$ and use $\mu_{\max} \leq 1$, so that $(1+\varepsilon_{0})\mu_{\max} \leq 1 + \varepsilon_{0}$, together with $\mu_{\max} \geq \mu_{\min} \geq 3/4$. We get
    \begin{align}
        \Prob{ \lambda_{\min}\left( \sum_{k = 1}^{r} X_{k} \right) \leq 1 - \varepsilon_{0} } \leq ne^{-3\varepsilon_{0}^{2}/(32R) } \label{theorem:loss_of_orthogonality_1d_mkw:eq2} \\
        \Prob{ \lambda_{\max}\left( \sum_{k = 1}^{r} X_{k} \right) \geq 1 + \varepsilon_{0} } \leq ne^{-\varepsilon_{0}^{2}/(4R) }. \label{theorem:loss_of_orthogonality_1d_mkw:eq3}
    \end{align}
    Then using the condition on $r$ we bound $R$ as
    \begin{align*}
        R = b^{2} \leq \frac{8}{r}\left( n + \log\left(\frac{384r}{\delta^{2}\varepsilon_{0}^{2}}\right) \right) \leq \frac{3 \varepsilon_{0}^{2}}{32 \log\left( 4n/\delta \right)}.
    \end{align*}
    By the condition on $r$, the right-hand sides of \cref{theorem:loss_of_orthogonality_1d_mkw:eq2} and \cref{theorem:loss_of_orthogonality_1d_mkw:eq3} are at most $\delta/4$ each. Since $\sum_{k}X_{k} = U'^{\top}U'$ on $\mathcal{E}_{2}$ and $\Prob{\mathcal{E}_{2}^{c} | K_{N}^{1}, ..., K_{N}^{p} } \leq \eta$, we get
    \begin{align*}
        \Prob{ \| U^{'\top}U' - I\|_{2} > \varepsilon_{0} | K_{N}^{1}, ..., K_{N}^{p} } &\leq \eta + \delta/2.
    \end{align*}
    Then removing the conditioning over the $K_{N}^{i}$ yields the final result,
    \begin{align*}
        \Prob{ \| U^{\top} U - I \|_{2} > \varepsilon_{0} } &\leq \Prob{Y > \eta} + \eta + \frac{\delta}{2} + \Prob{\mathcal{E}_{1}^{c}} \\
        &\leq \frac{\delta}{4} + \frac{\delta \varepsilon_{0}^{2}}{48} + \frac{\delta}{2} + \frac{\delta}{8} \\
        &< \delta. \qedhere
    \end{align*}
\end{proof}

With these results, we conclude that the 1D MKW is an LSH, and we formally define the 1D hashed modified Kac's walk (1D HMKW).

\begin{definition}[1D HMKW]
    Let $\hat{H} \in \R^{r \times m}$ be the 1D modified Kac's walk as previously defined and $S \in \R^{\ell \times r}$ be either an $s$-hashing or OSNAP-IND-COL matrix with $s$ nonzero elements per column. The 1D hashed modified Kac's walk is defined as $\Omega = S\hat{H}$.
\end{definition}

Combining this with \cref{theorem:sj-hashing_LSS_IND_COL_matrices_as_a_non_oblivious_subspace_embeddings} gives an oblivious subspace embedding with optimal sketching dimension.

\begin{theorem}[1D HMKW is an oblivious subspace embedding]
    \label{theorem:1d_hmkw_is_an_oblivious_subspace_embedding}
    Let $V \in \R^{m \times n}$ with $m \geq n$ be a matrix with orthonormal columns, let $\hat{H} \in \R^{r \times m}$ be the 1D MKW as defined above, and let $S \in \R^{\ell \times r}$ be an $s$-hashing or OSNAP-IND-COL matrix independent of $\hat{H}$, with $s \leq \ell$ and $s$ dividing $\ell$. Then there exist constants $c_{8}, c_{9}, c_{10}$ such that, for any $\varepsilon, \delta \in (0, 1)$ if
    \begin{align*}
        \ell &\geq c_{8} \max\left\{ \frac{n}{\varepsilon^{2}}, \frac{\log(12(n + \ell)/\delta)}{\varepsilon^{2}} \right\} \\
        s &\geq \frac{c_{9}}{r\varepsilon^{6}} \left( n + \log(6r/\delta) \right) \log^{4}\left( \frac{12(n + \ell)}{\delta} \right) \\
        r &\geq \frac{c_{10}}{\varepsilon^{2}}\left( n + \log\left( \frac{r}{\delta \varepsilon} \right) \right) \log \left( \frac{4n}{\delta} \right) \\
        N &\geq 4r \log\left( \frac{360mr}{n \delta \varepsilon} \right),
    \end{align*}
    then
    \begin{align*}
        \Prob{ 1 - \varepsilon \leq \sigma_{\min}(S\hat{H}V) \leq \sigma_{\max}(S\hat{H}V) \leq 1 + \varepsilon } &\geq 1 - \delta.
    \end{align*}
\end{theorem}

\begin{proof}
    \Cref{theorem:loss_of_orthogonality_1d_mkw} with $\varepsilon/3$ and $\delta/3$ results in $\| U^{\top}U - I \|_{2} \leq \varepsilon/3$ with probability at least $1 - \delta/3$. For $r \geq 2$ the conditions in such theorem are fulfilled with a suitable $c_{10}$. \Cref{theorem:1d_mkw_row_norms_homogenization} with $1$ and $\delta/3$ results in $\max_{k} \| e_{k}^{\top} U \|_{2}^{2} \leq 8( n + \log(6r/\delta))/r$ with probability at least $1 - \delta/3$. Its condition in $N$ is implied by the condition in $N$ in this theorem. Conditioning on both events yields the leverage scores bound of $U$, as using its characterization from \cref{eq:murray_leverage_scores_eq} yields
    \begin{align*}
        e_{k}^{\top} U (U^{\top}U)^{-1}U^{\top}e_{k} &\leq \frac{3}{2} \| e_{k}^{\top} U \|_{2}^{2} \leq 12(n + \log(6r/\delta))/r.
    \end{align*}
    \Cref{theorem:sj-hashing_LSS_IND_COL_matrices_as_a_non_oblivious_subspace_embeddings}, applied conditionally on $\hat{H}$ with $\varepsilon/3$, $\delta/3$ and every $s_{j}$ equal to $s$, requires $s \geq 3^{6}c_{2}\varepsilon^{-6}\log^{4}(12(n+\ell)/\delta)\max_{j}l_{j}(U)$, which holds with $c_{9} = 12 \cdot 3^{6}c_{2}$; its condition on $\ell$ holds with $c_{8} = 9c_{1}$. It places the singular values of $S\hat{H}V$ in $[(1-\varepsilon/3)^{3/2}, (1+\varepsilon/3)^{3/2}] \subseteq [1-\varepsilon, 1+\varepsilon]$, and a union bound over the three events concludes.
\end{proof}

\subsection{Discussion and practical considerations}
\label{subsec:Discussion_and_practical_considerations}
We proposed the MKW as an alternative to the Hadamard transform. As shown above, such matrix homogenizes row norms with high probability. A block diagonal structure, similar to the bd-HRHT can also be built using blocks of the MKW instead of blocks of the RHT. Proving that combining such construction with a sparse matrix $S$ is an OSE follows from modifying the proof of \cref{theorem:1d_mkw_row_norms_homogenization}.

As seen from the definition of the MKW, such matrix is easier to implement than the fast Hadamard transform. In case of lack of access to an optimized code for the Hadamard transform in the desired programming language, one could naively implement random Givens rotations/reflections quite easily and obtain a reasonably fast code. Optimizing such an implementation is left for future work. Furthermore, $r$ does not need to be a power of two as is the case of Hadamard so worrying about padding with zeros and potentially slowing down code is not an issue for this case.

Applying one step to two rows of a block $V_{i} \in \R^{r \times n}$ costs $6n$ flops, regardless of whether the step is a rotation or a reflection. Each processor applies $K_{N}^{i}$ in $6Nn$ flops. Using the bound on $N$ this is $\bigO{ rn\log(mr/(n\delta\varepsilon_{0})) }$. When $mr/(n\delta\varepsilon_{0})$ is polynomial in $r$, this is the same order as a fast Walsh--Hadamard transform of the block, which is $\bigO{rn\log(r)}$. Each step of the MKW needs a pair, a bit, and an angle. In an efficient implementation, all three, with the angle discretized, can be extracted from a single $64$-bit random word, so each processor independently draws only $N$ random words; our analysis assumes a continuous uniform angle. Communication is the same as the 1D RHT case.

\paragraph{Worst case} Similarly to sparse sketches, the matrix $V$ whose columns are the canonical vectors is a bad case. Suppose $p \geq n$ and let $V \in \R^{m \times n}$ with $m \geq n$ have columns $e_{j_{1}}, ..., e_{j_{n}}$ such that the $j_{k}$ lie in different blocks $i_{k}$. This can be done as there are more blocks than nonzero columns. For an $e_{j_{k}}$ which lies in a block $i_{k}$ let $c_{k} \in [r]$ be its local row index. If $K_{N}^{i_{k}}$ never touches $c_{k}$, then column $k$ of $U$ is $e_{c_{k}}$ as all the $e_{j_{k}}$ lie in different blocks. Then the $c_{k}$ row of $U$ has norm at least $1$, which exceeds the row norm bound $b = (1+\varepsilon)\sqrt{n/r} + \sqrt{2\log(2r/\delta)/(r-1)}$ of \cref{theorem:1d_mkw_row_norms_homogenization} whenever $b < 1$, which we assume from now on. These $n$ events are independent, each one with probability $(1-2/r)^{N}$, so the whole failure probability is at least $1 - ( 1- (1-2/r)^{N} )^{n} \geq 1 - e^{-n(1-2/r)^{N}}$. Writing $q = (1-2/r)^{N}$, for such probability to be at most $\delta \leq 1/2$ we would need $nq \leq \log(1/(1 - \delta)) \leq 2 \delta$. For $r > 2$, translating this bound into a restriction on $N$ gives
\begin{align*}
    N & \geq \frac{\log(n/(2\delta))}{\log(1/(1-2/r))} \geq \left( \frac{r}{2} - 1 \right) \log\left( \frac{n}{2\delta} \right).
\end{align*}
For $r = 2$ every step touches both coordinates, so $q = 0$ for $N \geq 1$. Thus, for $r > 2$, the order $r\log(n/\delta)$ of steps needed for the row norm bound of \cref{theorem:1d_mkw_row_norms_homogenization} cannot be reduced for this $V$. This is a lower bound for row norm homogenization only; it does not by itself show that fewer steps would prevent $S\hat{H}V$ from being a subspace embedding. To show an example in which $p \leq n$ it suffices that $V = \begin{bmatrix} e_{1} & \cdots & e_{n} \end{bmatrix}$. Since $r \geq n$ then the event to bound is $K_{N}^{1}$ never touching some index $c \leq n$. These $n$ events are no longer independent, but two given indices are both untouched with probability at most $q^{2}$, so by the Bonferroni inequality the failure probability is at least $nq - n^{2}q^{2}/2 \geq nq/2$ when $nq \leq 1$. When $nq > 1$, the same bound applied to $\lfloor 1/q \rfloor$ of the indices shows that the failure probability is at least $1/4$. Hence, for $\delta < 1/4$, we again need $nq \leq 2\delta$, which yields the same lower bound on $N$, $N \geq \left( \frac{r}{2} - 1 \right) \log\left( \frac{n}{2\delta} \right)$. In this case $U = K_{N}^{1}V$ has orthonormal columns, so $U^{\top}U = I$ for every $N$; the bound therefore concerns row norm homogenization only and does not show that fewer steps would prevent $S\hat{H}V$ from being a subspace embedding.

\section{Numerical experiments}
\label{sec:Numerical_experiments}
In this section, we demonstrate the benefits of using the previously proposed block-structured sketching matrices through numerical experiments, the effect of increasing the number of blocks $p$, and their comparison to other sketching matrices such as Gaussian and SparseStack \cite{osi_2025}. For different sketching matrices $\Omega$ and matrices $V$ with orthonormal columns, we first show in \cref{subsec:injection_and_dilation} histograms for $\sigma_{\min}(\Omega V)$ and $\sigma_{\max}(\Omega V)$, called injection and dilation parameters. \Cref{subsec:randomized_svd} compares the performance of different sketching matrices when used in the Randomized SVD (RSVD) algorithm. In \cref{subsec:sketch_and_solve}, we then apply our different $\Omega$ to the sketch and solve problem, where we try to approximate the linear least squares problem $\| A x - b\|_{2}$ with the sketched one, $\| \Omega A x - \Omega b\|_{2}$. In all experiments each block of a block-structured sketching matrix is handled by one MPI process, so the number of blocks $p$ is also the number of processes.

\subsection*{Hardware description}
\label{ssec:hardware_description}
All experiments were run on a single compute node of the Merlin7 cluster at the Paul Scherrer Institute (PSI), which is hosted on the Alps infrastructure of the Swiss National Supercomputing Centre (CSCS). A compute node has two 64-core AMD EPYC 7742 (Rome, 2.25\,GHz) processors, that is $128$ physical cores, and $512$\,GB of DDR4-3200 memory on $16$ channels, eight per socket. In double precision the node performs about $4$\,TFLOP/s and its memory delivers at most about $410$\,GB/s. Each job has the whole node and all of its memory to itself, no other job competes for its caches or memory bandwidth, and simultaneous multithreading is disabled, so each MPI process runs on its own physical core. Since every run uses a single node, the processes communicate through shared memory and the network of the cluster plays no role in the timings. We use $p \in \{1, 2, 4, 8, 16, 32\}$ processes in \cref{subsec:injection_and_dilation}, $p \in \{1, 2, 4, 8, 16, 32, 64\}$ in \cref{subsec:sketch_and_solve} and $p = 1$ in \cref{subsec:randomized_svd}.

The experiments are driven by Python 3.12.9 with NumPy 2.5.4 and SciPy 1.18.1. Python generates the test matrices, distributes them among the processes, computes the errors and produces the figures. The computationally intensive kernels are written in C++17: the fast Walsh--Hadamard transform (FWHT) and the block Hadamard, Kac and Givens-based sketching operators. They are compiled with gcc 14.3.0 and linked against OpenBLAS 0.3.28. Parallelism is handled with openmpi 5.0.8; Python calls it through mpi4py 4.1.2 and C++ uses the MPI C API directly.

\subsection{Injection and dilation}
\label{subsec:injection_and_dilation}

For a sketching matrix $\Omega \in \R^{\ell \times m}$ that is an OSE and a matrix $V \in \R^{m \times n}$ with orthonormal columns, we have $1-\varepsilon \leq \sigma_{\min}(\Omega V)$ and $\sigma_{\max}(\Omega V) \leq 1 + \varepsilon$ with high probability. The asymmetric version of the OSE inequality can be stated as $\alpha \leq \sigma_{\min}(\Omega V)$ and $\sigma_{\max}(\Omega V) \leq \beta$, where $\alpha \in (0, 1)$ and $\beta \geq 1$. In this setting, $\alpha$ is referred to as the injectivity parameter and $\beta$ as the dilation parameter. The injectivity parameter ensures that $\Omega$ does not map any vector in the space spanned by $V$ to zero. The dilation parameter, in contrast, is needed to obtain relative-error bounds in different applications, as explained in \cite{townsend_osi_not_enough}. Similarly to \cite{osi_2025}, we report approximations of the injectivity and dilation parameters for different sketching matrices.

\begin{figure}[!htbp]
    \centering
    \includegraphics[width=\linewidth]{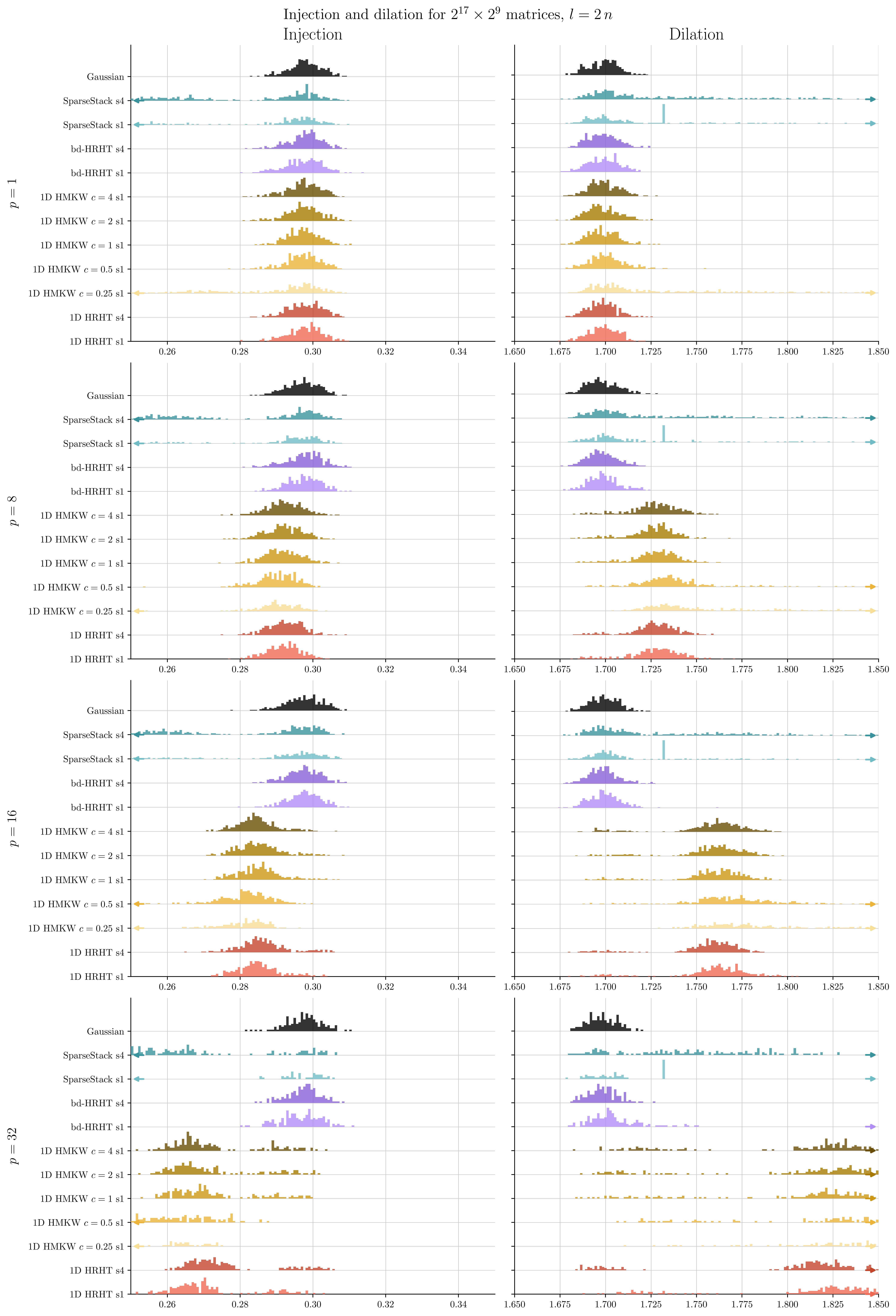}
    \caption{Histograms of the injection parameter $\sigma_{\min}(\Omega V)$ (left) and the dilation parameter $\sigma_{\max}(\Omega V)$ (right) for $15$ matrices $V \in \R^{2^{17} \times 2^{9}}$ with orthonormal columns and $\ell = 2n$. Each row of panels corresponds to a number of blocks $p \in \{1, 8, 16, 32\}$, that is, to a block size $r = m/p$ between $2^{17}$ and $2^{12} = 8n$; the results for $p = 2$ and $p = 4$ are indistinguishable from those for $p = 1$. Arrows indicate values outside the plotted range. The $c$ parameter in the 1D HMKW denotes the constant in $N = c r \log(r)$.}
    \label{fig:injDil_histByP_m131072_n512_kfrac2}
\end{figure}

\begin{figure}[!htbp]
    \centering
    \includegraphics[width=\linewidth]{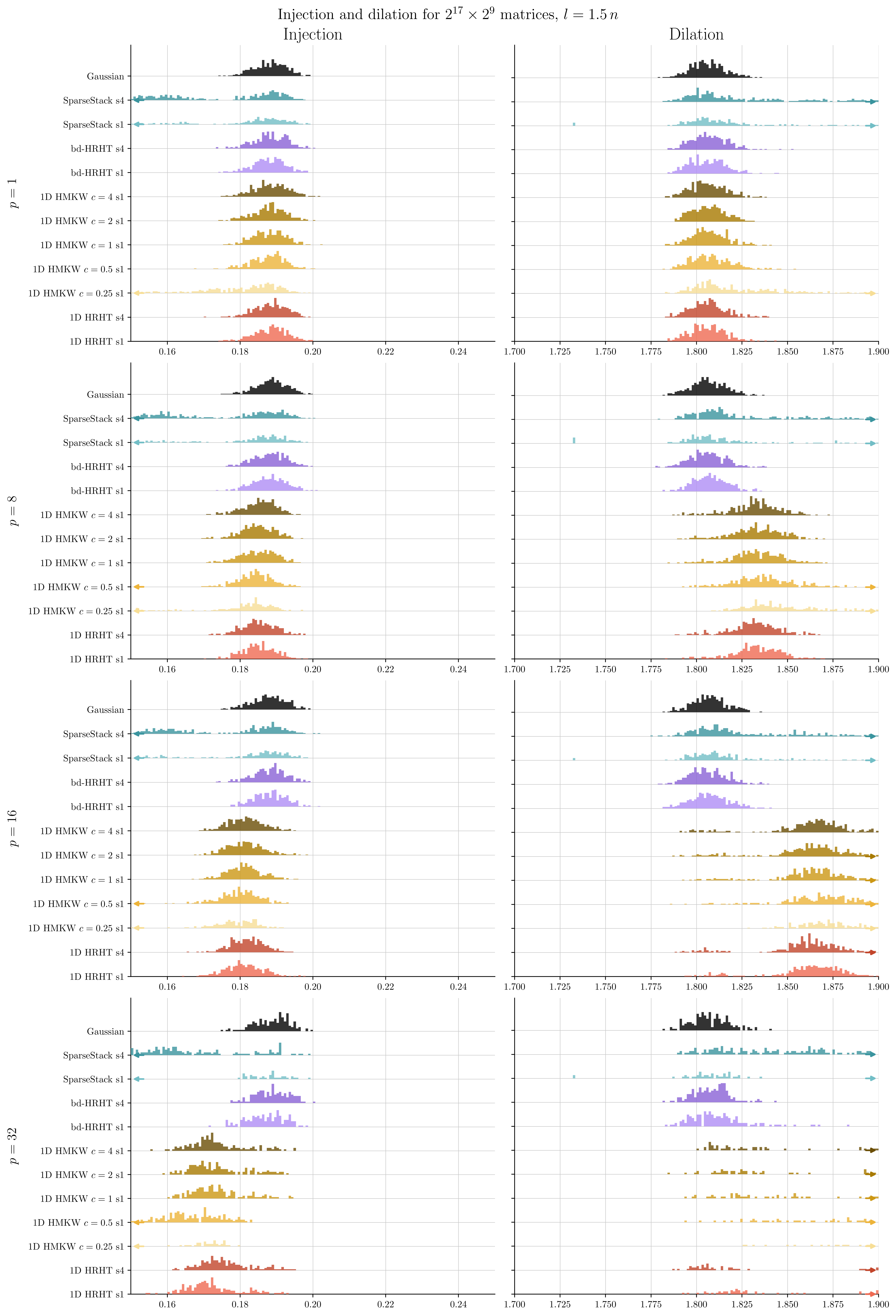}
    \caption{Histograms of the injection parameter $\sigma_{\min}(\Omega V)$ (left) and the dilation parameter $\sigma_{\max}(\Omega V)$ (right) for $15$ matrices $V \in \R^{2^{17} \times 2^{9}}$ with orthonormal columns and $\ell = 1.5n$. Each row of panels corresponds to a number of blocks $p \in \{1, 8, 16, 32\}$; the results for $p = 2$ and $p = 4$ are indistinguishable from those for $p = 1$. Arrows indicate values outside the plotted range. The $c$ parameter in the 1D HMKW denotes the constant in $N = c r \log(r)$.}
    \label{fig:injDil_histByP_m131072_n512_kfrac1_5}
\end{figure}

We consider $15$ matrices $V \in \R^{2^{17} \times 2^{9}}$. Some of these matrices are known to be \say{difficult} cases for sparse sketching matrices such as the SparseStack, CountSketch, $s$-hashing, or OSNAP. These matrices have big gaps in their leverage scores. We consider the following sketching matrices: Gaussian, SparseStack with 4 nonzero elements per column (SparseStack s4), SparseStack with 1 nonzero element per column (SparseStack s1), bd-HRHT with $S$ being SparseStack 4 (bd-HRHT s4), bd-HRHT with $S$ being SparseStack 1 (bd-HRHT s1), 1D HMKW with $S$ being SparseStack 1 and $N = c r\log(r)$ for $c \in \{0.25, 0.5, 1, 2, 4\}$ (1D HMKW $c$ s1), 1D HRHT with $S$ being SparseStack 4 (1D HRHT s4), and 1D HRHT with $S$ being SparseStack 1 (1D HRHT s1). The resulting histograms for both injection and dilation can be found in \cref{fig:injDil_histByP_m131072_n512_kfrac2} for $\ell = 2n$ and in \cref{fig:injDil_histByP_m131072_n512_kfrac1_5} for $\ell = 1.5n$, for $p \in \{1, 8, 16, 32\}$ blocks. The block size $r = m/p$ thus goes from $2^{17}$ down to $2^{12} = 8n$. The histograms for $p = 2$ and $p = 4$ are indistinguishable from those for $p = 1$ and are not shown. We take $\ell = 1.5n$ as the smallest sketching dimension, a high-compression, low-accuracy regime for OSE matrices; larger values of $\ell$ are discussed below.

As seen in \cref{fig:injDil_histByP_m131072_n512_kfrac2}, for $\ell = 2n$ the tails of both SparseStack s1 and SparseStack s4 exceed the limits of the plot for every $p$. This is to be expected in difficult cases for $V$, although the tails are quite low and the bulk of these histograms sits where the Gaussian one does. For $p = 1$, the bd-HRHT and 1D HRHT are the same sketching matrix, hence the similar behavior. For the 1D HMKW, $N = r\log(r)$ already behaves well: the tails and the peak of the histograms do not change much when we use $N = 2r\log(r)$ or $N = 4r\log(r)$, whereas $N = 0.25 r\log(r)$ produces tails comparable to those of the sparse sketches.

The number of blocks separates the constructions. The histograms of the bd-HRHT s4 do not move as $p$ goes from $1$ to $32$, and those of the bd-HRHT s1 only develop a small dilation tail at $p = 32$. The two 1D structures behave differently. At $p = 8$ the peak of their dilation histograms moves from about $1.70$ to about $1.73$, and at $p = 16$ to about $1.76$. At $p = 32$, where $r = 8n$, their histograms split: for a few matrices the injection and dilation parameters stay close to those of the Gaussian sketch, but for most of them the injection parameter drops to about $0.27$ and the dilation parameter exceeds $1.8$. This illustrates the bounds on $p$ in \cref{theorem:1d_hrht_is_an_oblivious_subspace_embedding} and \cref{theorem:1d_hmkw_is_an_oblivious_subspace_embedding}: the 1D constructions require a block size $r$ larger by a factor $\log(n/\delta)$ than the bd-HRHT does, so for a fixed $m$ they tolerate fewer blocks. Increasing the sketching dimension does not remove this effect. With $\ell = 4n$ (not shown) the 1D structures fail at $p = 32$ in the same way, because the condition that is violated is on the block size $r$, not on $\ell$.

\Cref{fig:injDil_histByP_m131072_n512_kfrac1_5} shows the same set of experiments with $\ell = 1.5n$. Compared with \cref{fig:injDil_histByP_m131072_n512_kfrac2}, the injectivity parameter drops for all sketching matrices while the dilation parameter increases. The tail behavior of the SparseStack matrices is still visible here. The shift of both parameters for the 1D structures as $p$ increases is more pronounced: at $p = 16$ the peak of their dilation histograms is near $1.86$, against $1.81$ for the Gaussian sketch, and at $p = 32$ most of their dilation values lie outside the plotted range. The bd-HRHT histograms stay on top of the Gaussian ones for every $p$.

\begin{figure}[!htbp]
    \centering
    \includegraphics[width=\linewidth]{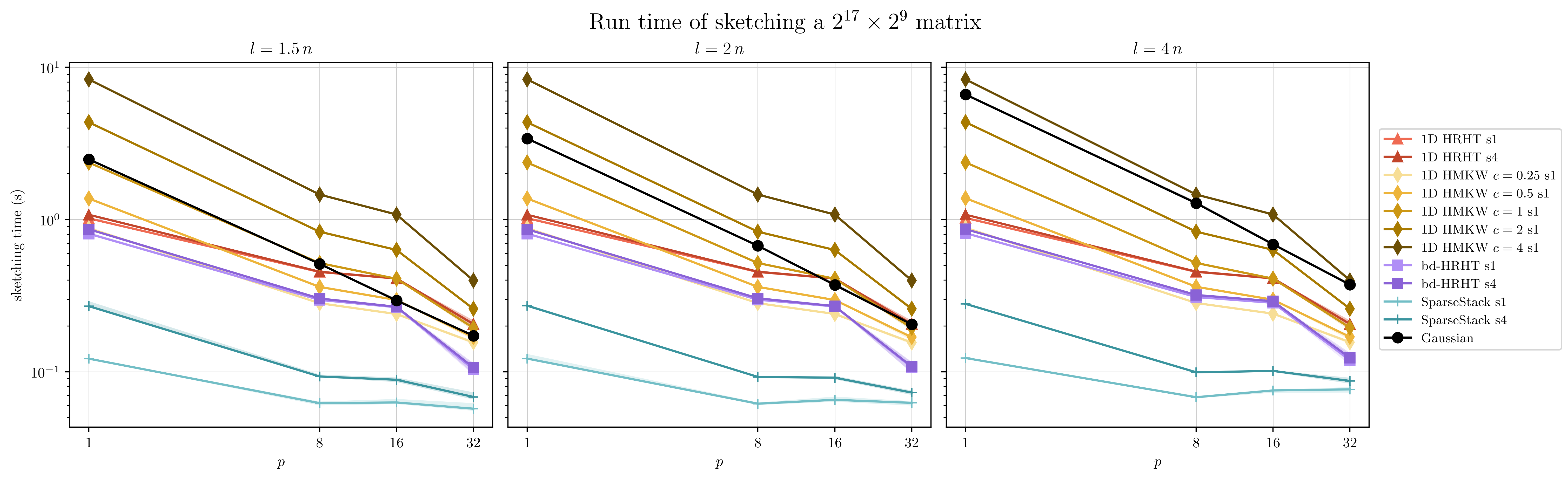}
    \caption{Run time of applying different sketching matrices $\Omega$ to matrices $V \in \R^{2^{17} \times 2^{9}}$ as the number of blocks $p$, which is also the number of MPI processes, varies, for $\ell = 1.5n$, $2n$ and $4n$. The $c$ parameter in the 1D HMKW denotes the constant in $N = c r \log(r)$.}
    \label{fig:injDil_time_vs_p_m131072_n512_grid_logy}
\end{figure}

In terms of run time (\cref{fig:injDil_time_vs_p_m131072_n512_grid_logy}), the SparseStack matrices are the fastest for every $p$ and every $\ell$. For $p = 1$ and $\ell = 2n$, applying the bd-HRHT takes about $0.8$\,s, roughly three times as long as the SparseStack s4 and seven times as long as the SparseStack s1, but four times less than the Gaussian sketch; the 1D HRHT is slightly slower than the bd-HRHT. The gap to the sparse sketches narrows as $p$ grows: for $p = 32$ the bd-HRHT takes about $0.11$\,s against $0.07$\,s for the SparseStack s4. The cost of the 1D HMKW grows linearly with $c$, and the cost of the Gaussian sketch grows with $\ell$. For $p = 32$ and $\ell \leq 2n$ the Gaussian sketch is as fast as the 1D HRHT, while for $\ell = 4n$ it is the second slowest method.

\begin{figure}[!htbp]
    \centering
    \includegraphics[width=\linewidth]{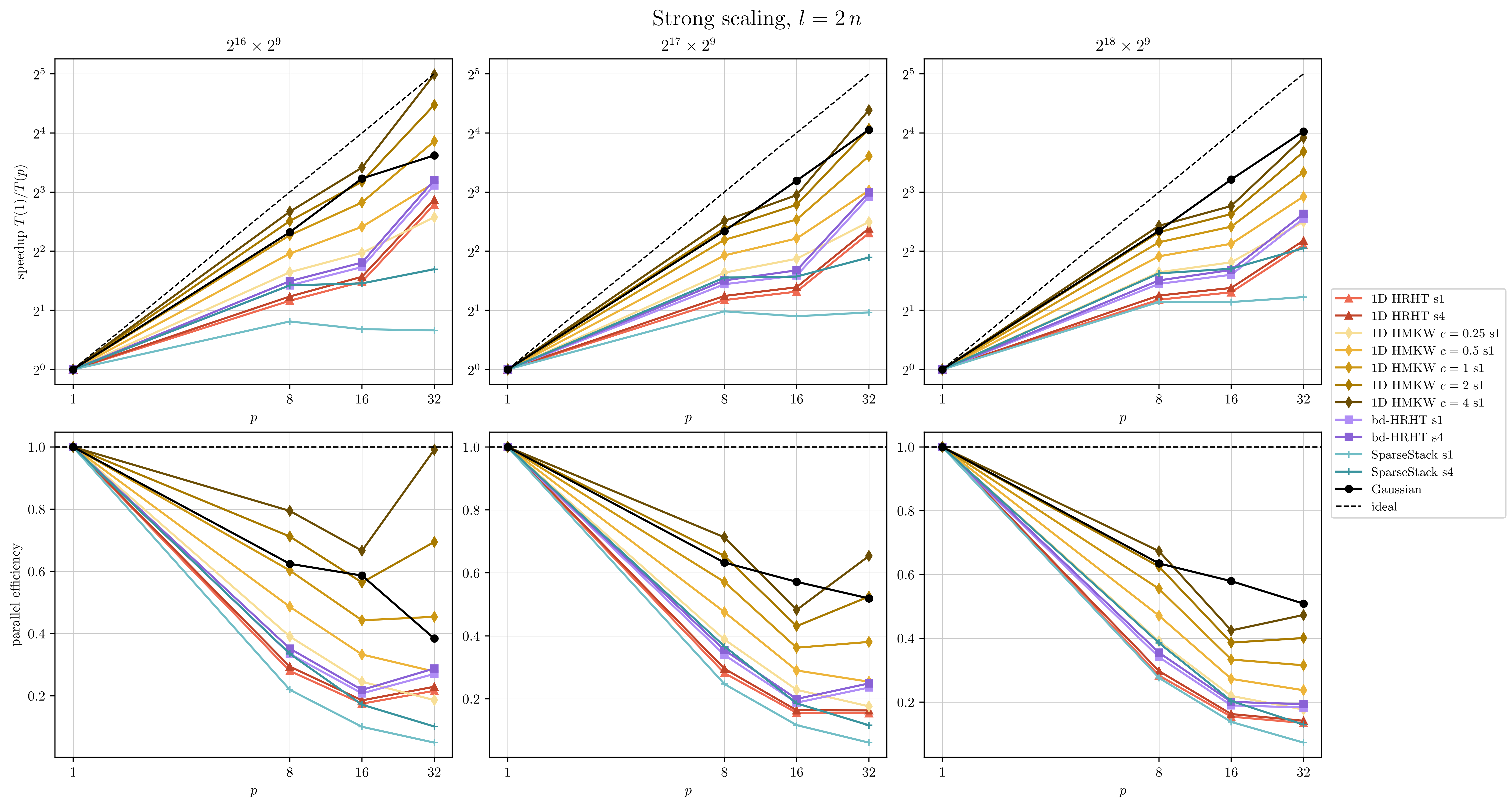}
    \caption{Strong scaling of applying different sketching matrices $\Omega$ to matrices $V \in \R^{m \times 2^{9}}$ for $m = 2^{16}, 2^{17}, 2^{18}$ and $\ell = 2n$, on one node. Top: speedup $T(1)/T(p)$. Bottom: parallel efficiency $T(1)/(p\,T(p))$. The dashed lines show ideal scaling. The $c$ parameter in the 1D HMKW denotes the constant in $N = c r \log(r)$.}
    \label{fig:injDil_strongScaling_kfrac2}
\end{figure}

\Cref{fig:injDil_strongScaling_kfrac2} shows the speedup $T(1)/T(p)$ and the parallel efficiency $T(1)/(p\,T(p))$ for $m = 2^{16}, 2^{17}, 2^{18}$ and $\ell = 2n$; the curves for $\ell = 1.5n$ and $\ell = 4n$ are almost identical. Two remarks help in reading this figure. First, for the block constructions the sketching matrix itself changes with $p$, since the block size $r = m/p$ shrinks. In particular, the total work of the 1D HMKW is $6cnm\log(m/p)$ flops, which decreases as $p$ grows; this is why its speedup is close to the ideal one, and for $m = 2^{16}$ and $c = 4$ even reaches it at $p = 32$. Second, for $m = 2^{16}$ and $m = 2^{17}$ several methods speed up markedly between $p = 16$ and $p = 32$. At $p = 32$ the local block of $V$ occupies $8$ and $16$\,MiB respectively, which is comparable to the L3 cache shared by a group of cores ($16$\,MiB per four-core complex on the EPYC 7742). This is consistent with a large part of the block staying in cache, although we did not control the placement of the processes on the cores. Apart from these effects, the Gaussian sketch keeps a parallel efficiency between $0.4$ and $0.7$ up to $p = 32$, while at $p = 32$ the efficiency of the bd-HRHT and the 1D HRHT is below $0.3$, and that of the SparseStack sketches below $0.15$. The reason is that all processes share the memory bandwidth of the node, which we discuss next.

\begin{figure}[!htbp]
    \centering
    \includegraphics[width=0.6\linewidth]{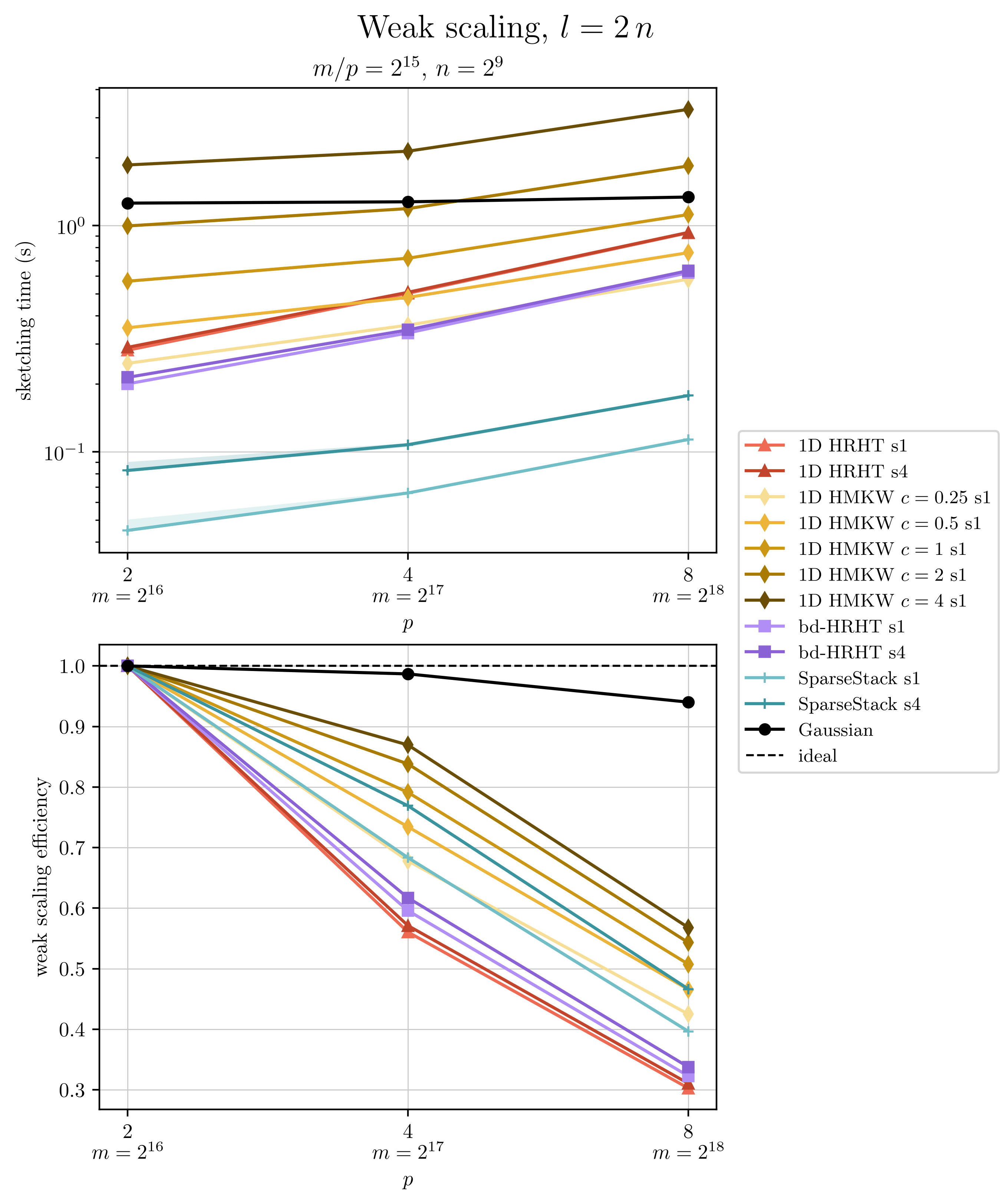}
    \caption{Weak scaling of applying different sketching matrices $\Omega$ with $\ell = 2n$ on one node. Each process holds $m/p = 2^{15}$ rows of $V \in \R^{m \times 2^{9}}$, so $m$ grows from $2^{16}$ for $p = 2$ to $2^{18}$ for $p = 8$. Top: run time. Bottom: weak scaling efficiency $T(2)/T(p)$. The $c$ parameter in the 1D HMKW denotes the constant in $N = c r \log(r)$.}
    \label{fig:injDil_weakScaling_kfrac2}
\end{figure}

\paragraph{Memory-bound and compute-bound kernels}
Whether the shared memory bandwidth limits the parallel performance of a sketch depends on its arithmetic intensity, the number of floating point operations per byte moved between main memory and the cores. With about $4$\,TFLOP/s and $410$\,GB/s, a node needs on the order of ten flops per byte for a kernel to be limited by the cores rather than by memory. The Gaussian sketch multiplies an $\ell \times r$ block of $\Omega$ by the $r \times n$ block $V_{i}$. It performs $2\ell r n$ flops and moves about $8(\ell r + rn + \ell n)$ bytes, which is between about $70$ and $100$ flops per byte for the sizes in this section, considered to be compute-bound. A stage of the FWHT reads and writes every entry of the block once and performs one addition or subtraction per entry, that is, $1/16$ flops per byte. Even an implementation that keeps the block in cache through all $\log_{2}(r)$ stages performs only $\log_{2}(r)$ flops per entry, about one flop per byte for the block sizes we use. A sparse matrix with $s$ nonzero elements per column reads each row of its input once and adds it, scaled, to $s$ rows of the output. This is about $s/4$ flops per byte, plus irregular accesses to the output. The FWHT and the sparse kernels are therefore memory-bound. Once enough processes run to saturate the memory bandwidth, adding processes does not increase the bandwidth, and each process becomes slower. \Cref{fig:injDil_weakScaling_kfrac2} shows this effect directly. There the number of rows per process is fixed, so ideally the run time would not change with $p$. From $p = 2$ to $p = 8$ the Gaussian sketch keeps a weak scaling efficiency of $0.94$, the SparseStack sketches drop to between $0.40$ and $0.47$, and the bd-HRHT and 1D HRHT to between $0.30$ and $0.34$. The same effect flattens the strong scaling curves of the memory-bound sketches in \cref{fig:injDil_strongScaling_kfrac2}. Scaling well does not make the Gaussian sketch fast, though: for every $p$ and $\ell$ in \cref{fig:injDil_time_vs_p_m131072_n512_grid_logy} it remains slower than the bd-HRHT.

\paragraph{Givens rotations move less data per flop}
The random Givens rotations and reflections of the MKW lie between these two extremes. A step reads and writes two rows of the block, $32n$ bytes, and performs $6n$ flops, an intensity of $3/16$ flops per byte. This is three times the intensity of a stage of the FWHT. Moreover, every row of the block is touched on average $2N/r = 2c\log(r)$ times. If the block stays in cache, it is read and written only once and the intensity grows to $3N/(8r) = (3c/8)\log(r)$ flops per byte. For $r = 2^{12}$ and $c = 4$ this exceeds ten flops per byte, the point at which the MKW would become compute-bound. The FWHT cannot reach this regime, since it is limited to about one flop per byte even with perfect cache reuse. In our experiments most blocks do not fit in cache, so the MKW is still memory-bound, but its lower traffic is visible in \cref{fig:injDil_weakScaling_kfrac2}. The 1D HMKW with $c = 0.25$ and the 1D HRHT have the same structure and communication pattern and take about the same time at $p = 2$, $0.25$\,s and $0.29$\,s. From $p = 2$ to $p = 8$, however, the time of the 1D HRHT grows by $0.64$\,s and that of the 1D HMKW by $0.33$\,s. The weak scaling efficiency of the 1D HMKW lies between $0.43$ and $0.57$ and increases with $c$. With $c = 0.5$, the 1D HMKW is slower than the 1D HRHT at $p = 2$ but faster at $p = 8$, and in \cref{fig:injDil_time_vs_p_m131072_n512_grid_logy} it is faster than the 1D HRHT at $p = 32$ for all three values of $\ell$. Hence, besides being easier to implement and not requiring $r$ to be a power of two (\cref{subsec:Discussion_and_practical_considerations}), the Givens-based construction trades memory traffic for flops. This is the favorable trade on many-core nodes, where memory bandwidth per core, rather than floating point throughput, is the scarce resource. The arithmetic intensity of the MKW could be raised further. Every step acts on all $n$ columns of $V_{i}$ in the same way, so the whole sequence of $N$ steps can be applied to a panel of columns that fits in cache before moving on to the next panel, and each entry of $V_{i}$ is then read from and written to memory only once. We leave such an implementation for future work.

\subsection{Randomized SVD}
\label{subsec:randomized_svd}

The randomized SVD (RSVD), introduced in \cite{halko_finding_2010}, is a widely used low-rank randomized method. The idea is to obtain a rank $k$ approximation of a matrix $A \in \R^{m \times n}$ in a fast way. For this algorithm one can sketch from the left or from the right and adapt the steps accordingly. We present the original version of such method in which the sketch is done from the right. First, a random matrix $\Omega^{\top} \in \R^{n \times \ell}$ is drawn in such way that $\ell = k + q$, where $q$ is an oversampling parameter. Usually $q$ is small; in our experiments we take $q = 8$. Then the product is formed, $Y = A \Omega^{\top} \in \R^{m \times \ell}$. The goal of this matrix $Y$ is to capture important directions of the column space of $A$. How well this is done depends on how good of an OSE $\Omega$ is. A rank $\ell$ approximation to $A$ is then $YY^{\dagger}A$ but for numerical stability, $Y$ is orthonormalized first, $Q = \qr{Y}$. A $QB$ approximation of $A$ is then $QQ^{\top}A$. In order to obtain an SVD format, the truncated SVD of $Q^{\top}A$ is computed instead to get $Q^{\top}A \approx \hat{U}\Sigma V^{\top}$. The final factorization is then assembled as $A \approx (Q \hat{U}) \Sigma V^{\top}$.

In our experiments we compare the error of the RSVD with different sketching matrices to the error of the truncated SVD. We use $16$ test matrices: eight of size $2^{17} \times 2^{11}$, one of size $2^{16} \times 2^{13}$ and seven of size $2^{15} \times 2^{13}$. They include synthetic diagonal matrices with polynomially and exponentially decaying singular values and matrices from the SuiteSparse collection. The sketch size ranges from $\ell = 2^{-7}n$ to $\ell = 2^{-2}n$. The experiments thus test our sketching matrices as replacements for a Gaussian sketch in the RSVD, not the effect of the number of blocks.

\begin{figure}[!htbp]
    \centering
    \includegraphics[width=\linewidth]{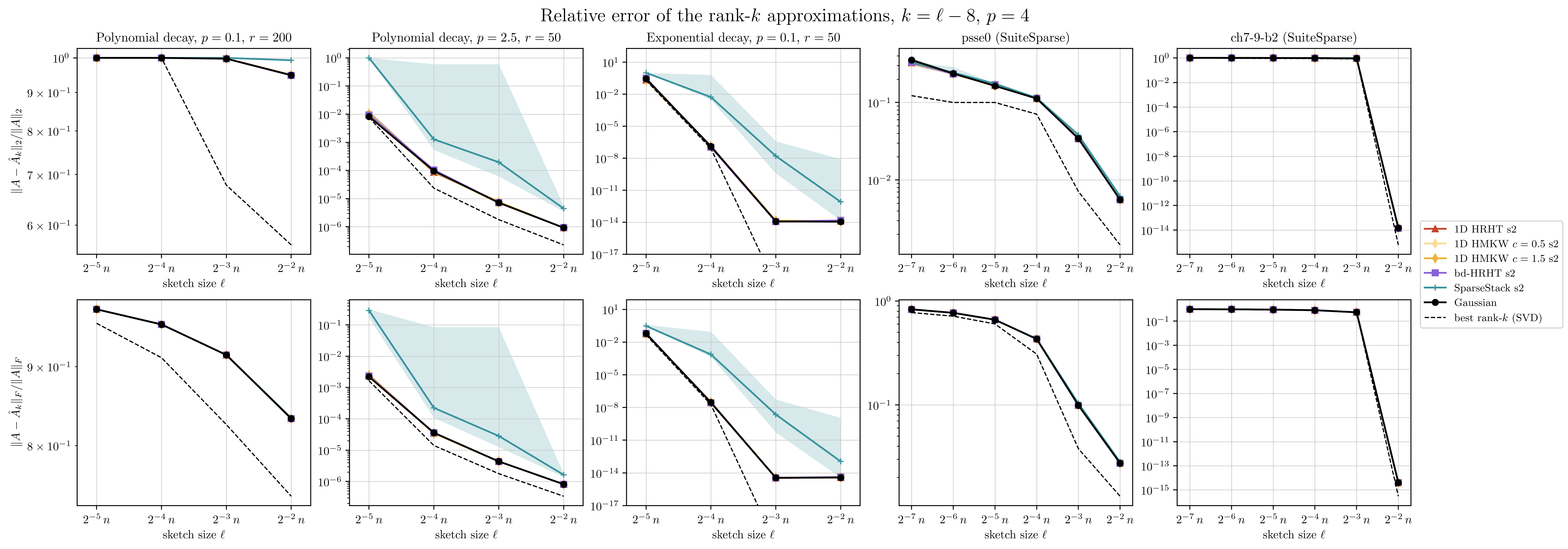}
    \caption{Relative error in the spectral norm (top) and Frobenius norm (bottom) of the rank-$k$ approximation $\hat{A}_{k}$ computed by the RSVD with $k = \ell - 8$ and $p = 4$ blocks, as a function of the sketch size $\ell$, for three synthetic diagonal matrices with coherent rows (left) and two SuiteSparse matrices (right). All sparse matrices have $s = 2$ nonzero elements per column (s2), and $c$ is the constant in $N = c r\log(r)$ for the 1D HMKW. Shaded areas show the spread over independent realizations of $\Omega$. The dashed line is the error of the best rank-$k$ approximation. In the titles of the first three panels, $p$ and $r$ are the parameters $\gamma$ and $r$ of the singular value decay, not the number of blocks and the block size.}
    \label{fig:errRatio_relErr_vs_l_p4}
\end{figure}

\Cref{fig:errRatio_relErr_vs_l_p4} shows five of the sixteen test matrices. The first three are of size $m \times n$ with $m = 2^{17}$ and $n = 2^{11}$ with zeros except on their diagonals, where $A(i,i) = d_{i}$. Their singular values are the $|d_{i}|$ and the best rank-$k$ errors are known exactly.
\begin{itemize}
  \item \emph{Polynomial decay:} $d_{i} = 25$ for $i \le r$ and $d_{i} = 25\,(i-r)^{-\gamma}$ for $i > r$, with the entries placed along the diagonal in a permuted order. We take $(\gamma, r) = (0.1, 200)$, a slowly decaying spectrum with $\sigma_n / \sigma_1 \approx 0.47$, and $(\gamma, r) = (2.5, 50)$, with $\sigma_n / \sigma_1 \approx 5.6 \cdot 10^{-9}$.
  \item \emph{Exponential decay:} $d_{i} = 1$ for $i \le r$ and $d_{i} = 10^{-\gamma (i - r)}$ for $i > r$, with $(\gamma, r) = (0.1, 50)$; the singular values reach the level of rounding errors about $160$ indices after $r$.
\end{itemize}

All nonzero entries of these matrices lie in their first $n$ rows. Since the sketches act on the rows of $A$, their row space is highly coherent: all of its leverage is carried by $2^{11}$ of the $2^{17}$ rows, which are all stored by the same processor. The other two matrices are taken from the SuiteSparse Matrix Collection. Both are stored as dense matrices and padded with zero rows to $m = 2^{15}$, which leaves their singular values unchanged 

The two kinds of test matrices separate the sketches. On the SuiteSparse matrices all the curves in \cref{fig:errRatio_relErr_vs_l_p4} lie on top of each other, the SparseStack s2 included: when the leverage scores are already homogeneous, a sparse sketch with only two nonzero elements per column is as accurate as a Gaussian one, and a homogenizer brings nothing. On the synthetic diagonal matrices this is no longer true. For the polynomial decay with $\gamma = 2.5$ and $\ell = 2^{-5}n$, the SparseStack s2 has a relative spectral error close to $1$, against about $10^{-2}$ for all the other sketches, and in some realizations its error stays above $0.1$ up to $\ell = 2^{-3}n$. For the exponential decay with $\ell = 2^{-3}n$ it reaches about $10^{-8}$, while the other sketches reach the level of rounding errors. The bd-HRHT, 1D HRHT and 1D HMKW follow the Gaussian sketch on every matrix, even though all the leverage lies in one of the four blocks. Thus, when the leverage scores are concentrated, the homogenization step is what makes a sparse sketch reliable.

The polynomial decay with $\gamma = 0.1$ is a failure of the RSVD itself, not of the sketch. In the spectral norm the relative error of every method, the Gaussian sketch included, stays above $0.95$, while the best rank-$k$ error drops to $0.68$ and $0.56$ for $\ell = 2^{-3}n$ and $2^{-2}n$. With such a flat spectrum, the roughly $2000$ trailing singular values together pollute the sketch, and the error of the RSVD is governed by $( \sum_{j > k} \sigma_{j}^{2} )^{1/2}$ rather than by $\sigma_{k+1}$ \cite{halko_finding_2010}; power iterations would be needed to recover the spectral-norm accuracy. In the Frobenius norm, where this tail is part of the optimal error as well, all methods are within about $10\%$ of the best approximation.

\begin{figure}[!htbp]
    \centering
    \includegraphics[width=\linewidth]{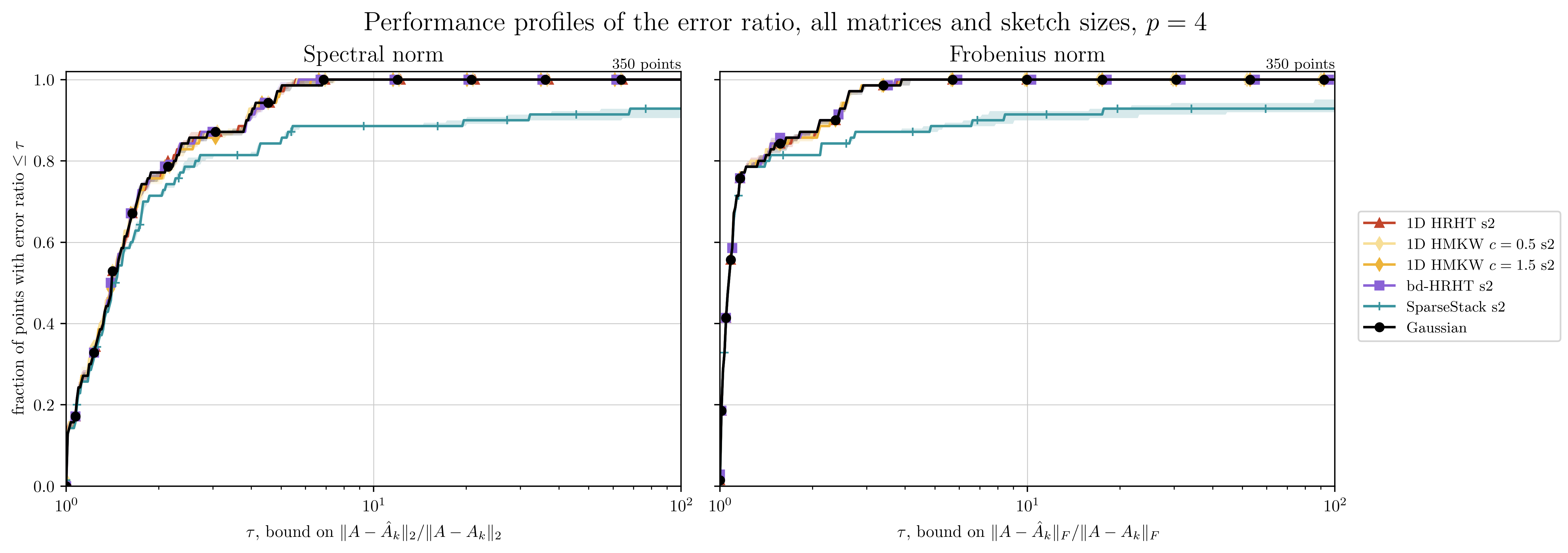}
    \caption{Performance profiles of the RSVD error ratio $\|A - \hat{A}_{k}\|/\|A - A_{k}\|$ in the spectral norm (left) and Frobenius norm (right), where $A_{k}$ is the best rank-$k$ approximation, over all $16$ test matrices and all sketch sizes, with $k = \ell - 8$ and $p = 4$ blocks. Each curve gives the fraction of data points whose error ratio is at most $\tau$; the number of points is shown above each panel. All sparse matrices have $s = 2$ nonzero elements per column, and $c$ is the constant in $N = c r\log(r)$ for the 1D HMKW.}
    \label{fig:errRatio_profile_p4_Merlin}
\end{figure}

\Cref{fig:errRatio_profile_p4_Merlin} summarizes all sixteen test matrices. The profiles of the bd-HRHT, 1D HRHT and 1D HMKW cannot be distinguished from the Gaussian one: all of their errors are within a factor of about $7$ of the optimal one in the spectral norm and $4$ in the Frobenius norm. The profile of the SparseStack s2 stays below the others and levels off, and about $7\%$ of its errors exceed the optimal one by more than a factor of $100$ in both norms. These are the test matrices with concentrated leverage scores.

\begin{figure}[!htbp]
    \centering
    \includegraphics[width=0.6\linewidth]{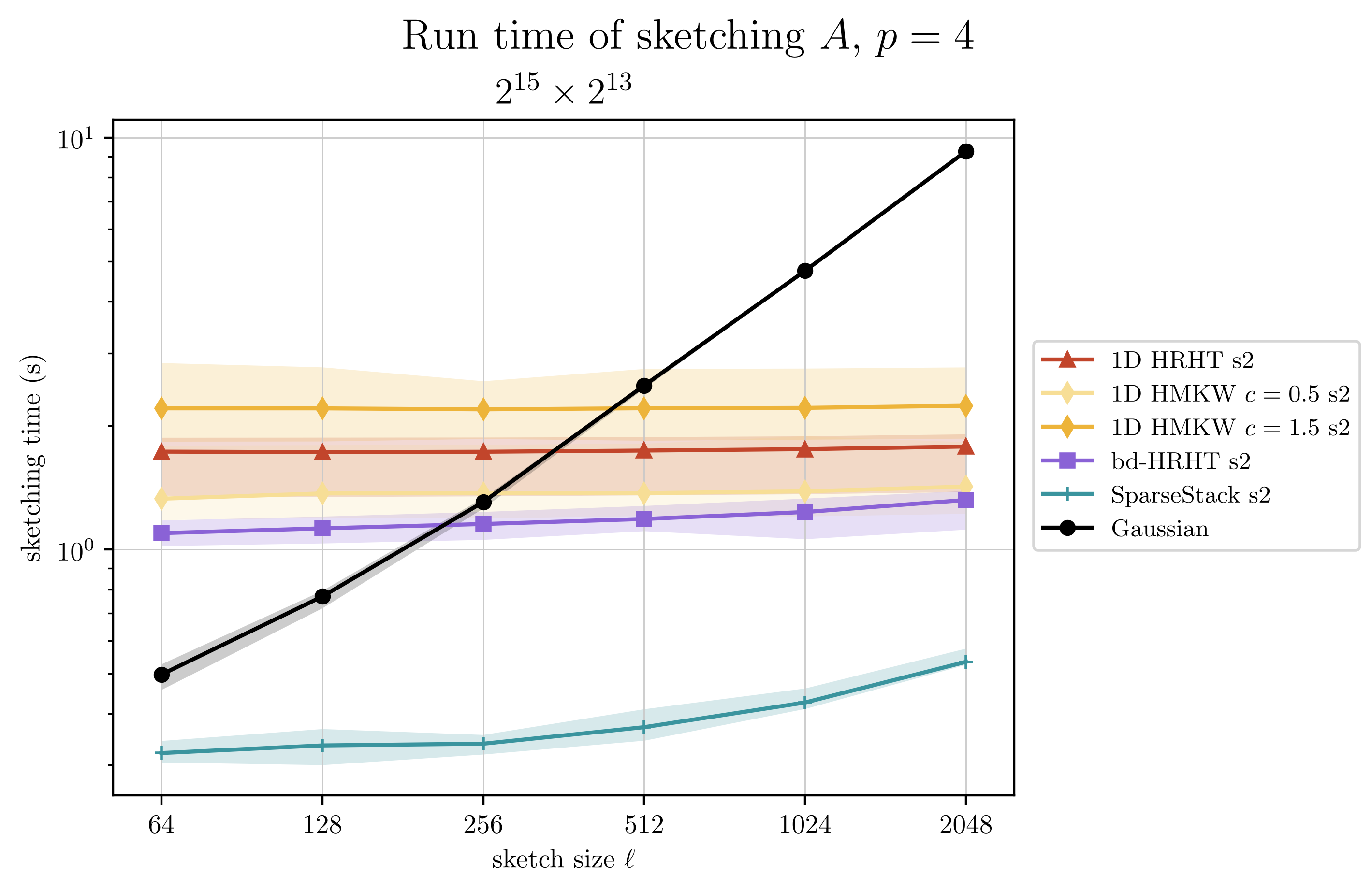}
    \caption{Run time of sketching $A \in \R^{2^{15} \times 2^{13}}$ in the RSVD as a function of the sketch size $\ell$, with $p = 4$ blocks. All sparse matrices have $s = 2$ nonzero elements per column, and $c$ is the constant in $N = c r\log(r)$ for the 1D HMKW. Shaded areas show the spread over repeated runs.}
    \label{fig:errRatio_time_vs_l_p4_Merlin}
\end{figure}

\Cref{fig:errRatio_time_vs_l_p4_Merlin} shows the cost of sketching. The cost of the block structures barely depends on $\ell$, since it is dominated by the application of the homogenizer and only the sparse matrix $S$ depends on $\ell$. The cost of the Gaussian sketch grows linearly with $\ell$. From $\ell = 256$ on, the bd-HRHT is faster than the Gaussian sketch, and for $\ell = 2048$ it is about seven times faster ($1.3$\,s against $9.3$\,s). The SparseStack s2 remains the fastest, between $2.5$ and $3.5$ times faster than the bd-HRHT. As in sketch and solve, a sparse sketch is the cheaper choice when the leverage scores are known to be homogeneous. When they are not, a leverage score homogenizer gives the accuracy of a Gaussian sketch at a fraction of its cost.

\subsection{Sketch and solve}
\label{subsec:sketch_and_solve}

\begin{figure}[!htbp]
    \centering
    \includegraphics[width=\linewidth]{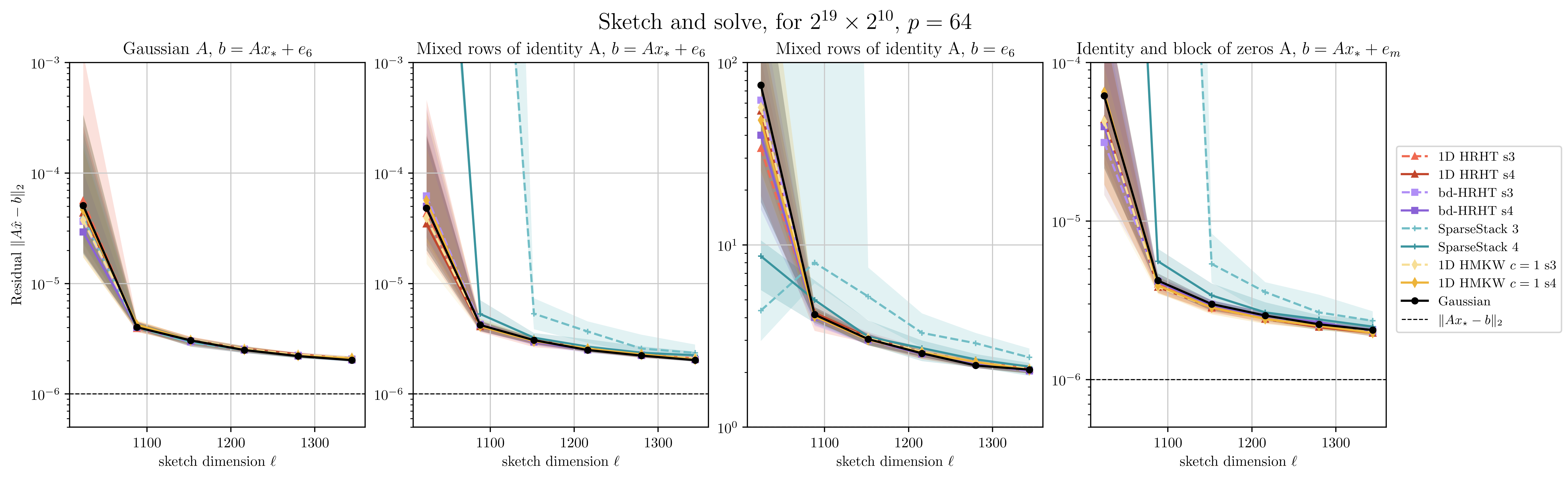}
    \caption{Residual $\| A \hat{x} - b \|_{2}$ obtained in sketch and solve with $A \in \R^{2^{19} \times 2^{10}}$ for different sketching matrices, as a function of $\ell$, with $p = 64$ blocks ($r = 2^{13} = 8n$). The dashed line is the optimal residual $\| Ax_{*} - b\|_{2}$. For the 1D HMKW, $N = r\log(r)$.}
    \label{fig:sketchSolve_res_vs_l_p64}
\end{figure}

Our third set of numerical experiments consists of the sketch and solve problem. Consider the ordinary least squares problem, 
\begin{align*}
    \min_{x} \| Ax - b\|_{2}
\end{align*}
where $A \in \R^{m \times n}$ with $m \geq n$ is full rank. The sketched least squares problem is formulated as 
\begin{align*}
    \min_{x} \| \Omega A x - \Omega b\|_{2}.
\end{align*}
To solve such a problem, $\Omega$ needs to be able to embed the column space of the block matrix $\begin{bmatrix} A & b \end{bmatrix} \in \R^{m \times (n+1)}$. As explained in \cite{townsend_osi_not_enough}, the dilation parameter is key in obtaining relative error bounds in the sketch and solve setting. The OSI matrices which only satisfy one side of the OSE inequality do not require any upper bound in the dilation parameter. Because of this, \cite{townsend_osi_not_enough} builds random matrices that satisfy the OSI property but fail when used for sketch-and-solve. Here, we work with particular OSI matrices, the SparseStack matrices with $s = 3$ and $s = 4$ nonzero elements per column. Our experiments in \cref{fig:sketchSolve_res_vs_l_p64} support the conjecture of \cite{osi_2025} that, for $s = 4$, the SparseStack construction behaves like an OSE.

We consider four examples. In the first one, both $A \in \R^{2^{19} \times 2^{10}}$ and $b$ have i.i.d. Gaussian entries. This serves as our baseline as all sketching matrices should be able to solve this problem, since the leverage scores are already homogeneous with high probability. For the second example, $A$ is taken to be some permutation of the rows of the $2^{10} \times 2^{10}$ identity matrix with the rest of its rows being zero. We chose $A$ so that its sixth row is zero. We took $x_{*}$ to be a scaled Gaussian vector and then set $b = A x_{*} + e_{6}$. The third example uses the same $A$ as the second one but then sets $b = e_{6}$. For the fourth one, $A$ is a block of the $2^{10} \times 2^{10}$ identity matrix followed by zeros. We set $x_{*}$ to be a Gaussian vector and then let $b = Ax_{*} + e_{m}$, where $m = 2^{19}$. We use the bd-HRHT, 1D HRHT, SparseStack and 1D HMKW with $N = r\log(r)$, each with $s \in \{3, 4\}$, and the Gaussian sketch, with $\ell \in \{1024, 1088, \ldots, 1344\}$, that is, from $\ell = n$ to $\ell \approx 1.31n$, and $p \in \{1, 2, 4, \ldots, 64\}$, so that the block size goes down to $r = 2^{13} = 8n$.

\Cref{fig:sketchSolve_res_vs_l_p64} shows the residual for the largest number of blocks, $p = 64$. For $\ell = n = 1024$, $\Omega$ cannot embed the $(n+1)$-dimensional column space of $\begin{bmatrix} A & b \end{bmatrix}$ and every sketch gives a large residual. For Gaussian $A$ all sketches behave the same. For the three other examples, whose leverage scores are concentrated on a few rows, the SparseStack s3 needs $\ell \geq 1152$ before its residual comes close to that of the other sketches and stays above it, and the SparseStack s4 is close to the others from $\ell = 1088$ on but remains slightly worse. The bd-HRHT, 1D HRHT and 1D HMKW follow the Gaussian sketch for every $\ell \geq 1088$, even with $64$ blocks.

\begin{figure}[!htbp]
    \centering
    \includegraphics[width=\linewidth]{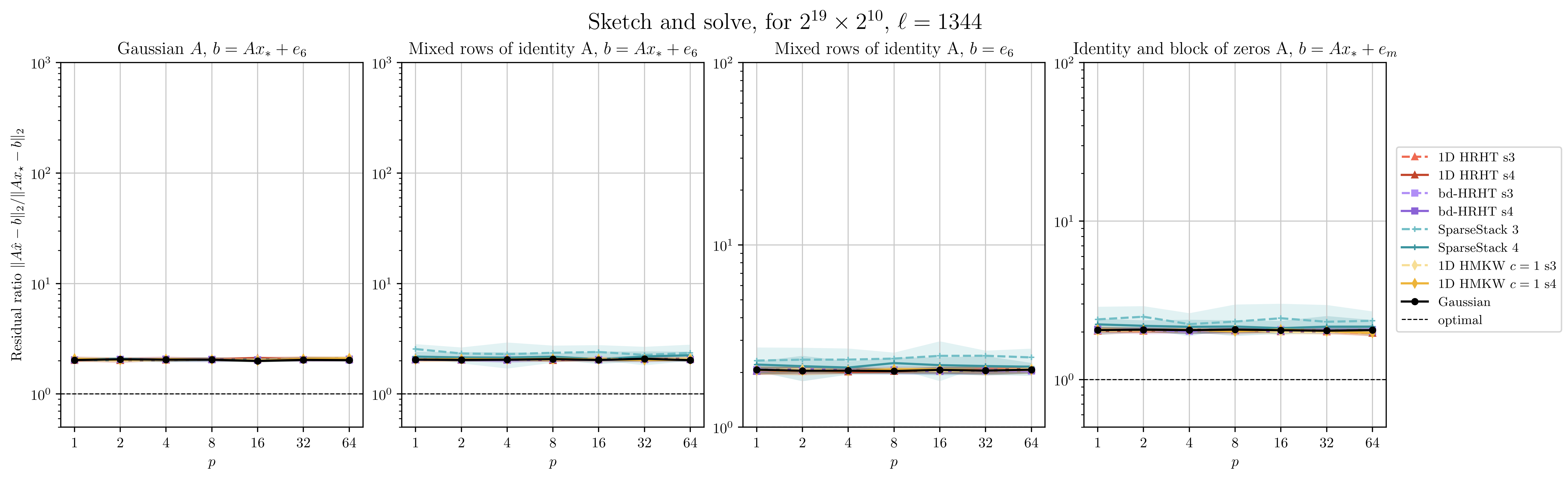}
    \caption{Residual ratio $\|A\hat{x} - b\|_{2}/\|Ax_{*} - b\|_{2}$ obtained in sketch and solve with $A \in \R^{2^{19} \times 2^{10}}$ and $\ell = 1344 \approx 1.31n$, as a function of the number of blocks $p$. The dashed line marks the optimal ratio $1$. For the 1D HMKW, $N = r\log(r)$.}
    \label{fig:sketchSolve_resRatio_vs_p_l1344}
\end{figure}

\Cref{fig:sketchSolve_resRatio_vs_p_l1344} shows that these results do not depend on $p$: for every sketch, the ratio $\|A\hat{x} - b\|_{2}/\|Ax_{*} - b\|_{2}$ is essentially constant from $p = 1$ to $p = 64$. For the block structures and the Gaussian sketch the ratio is about $2.05$. This is the value expected for a Gaussian sketch: since $\hat{x} - x_{*} = (\Omega A)^{\dagger}\Omega(b - Ax_{*})$, the mean of an inverse Wishart matrix gives $\mathbb{E}\|A\hat{x} - b\|_{2}^{2} = \left(1 + n/(\ell - n - 1)\right)\|Ax_{*} - b\|_{2}^{2}$, and $\sqrt{1 + 1024/319} \approx 2.05$. For the SparseStack sketches the ratio is slightly larger and varies more on the three difficult examples. With $p = 64$ the block size is $r = 8n$, the same ratio at which the 1D structures degrade in \cref{fig:injDil_histByP_m131072_n512_kfrac2}. Their accuracy in sketch and solve is nevertheless unaffected for these examples, since a shift of a few percent in the injection and dilation parameters changes the residual very little. The injection and dilation experiments are therefore the more sensitive test of the limit on $p$.

\begin{figure}[!htbp]
    \centering
    \includegraphics[width=\linewidth]{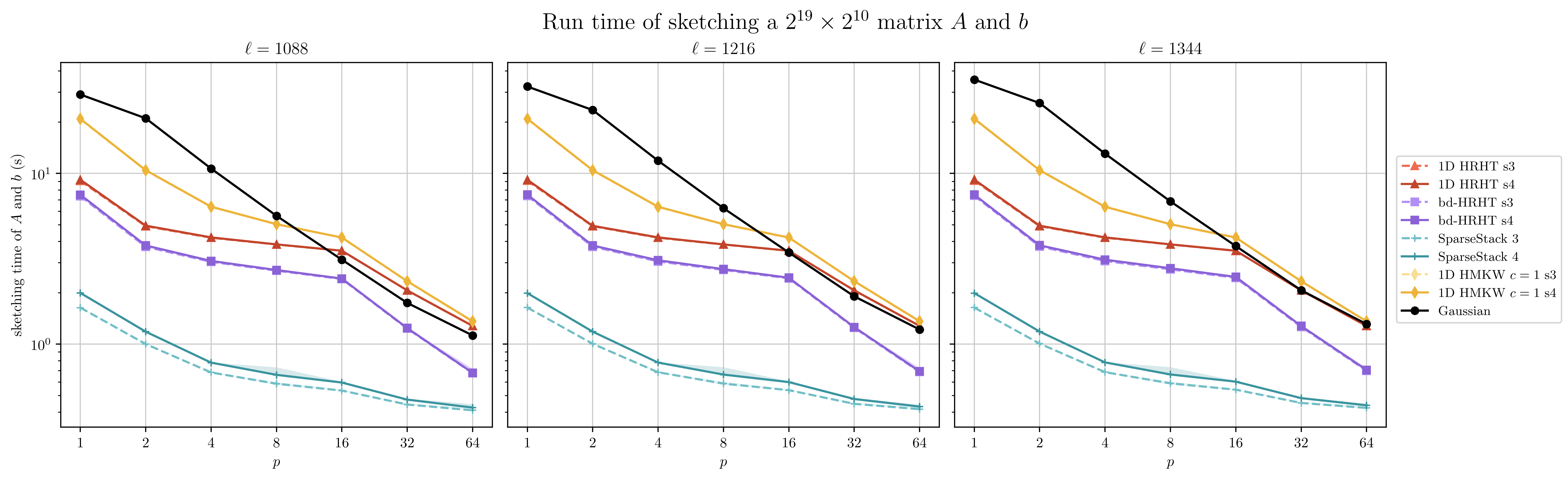}
    \caption{Run time of sketching $A \in \R^{2^{19} \times 2^{10}}$ and $b$ as a function of the number of blocks $p$, for $\ell = 1088$, $1216$ and $1344$. For the 1D HMKW, $N = r\log(r)$.}
    \label{fig:sketchSolve_time_vs_p_grid_logy}
\end{figure}

\Cref{fig:sketchSolve_time_vs_p_grid_logy} shows the cost of sketching $A$ and $b$. As before, the SparseStack sketches are the fastest and the bd-HRHT is the fastest of the block structures. Their gap shrinks as $p$ grows: for $\ell = 1088$ the bd-HRHT is about $3.7$ times slower than the SparseStack s4 for $p = 1$ ($7.4$\,s against $2.0$\,s) and $1.6$ times slower for $p = 64$ ($0.68$\,s against $0.43$\,s). The Gaussian sketch is the slowest method for $p \leq 8$, but, being compute-bound, it scales better, and from $p = 32$ on it is as fast as the 1D HRHT and the 1D HMKW. The bd-HRHT remains faster than the Gaussian sketch for every $p$. In this application the block structures thus give the accuracy of a Gaussian sketch, at a cost between that of the sparse and the Gaussian sketches, up to $p = 64$ blocks. When the leverage scores are known to be homogeneous, or when $\ell$ can be taken somewhat larger, the SparseStack sketches are the cheaper choice.

\section{Conclusions}
\label{sec:conclusions}
This paper introduced three block-structured sketching matrices which propose a solution to achieve an oblivious subspace embedding while keeping the sketching dimension low. We showed that a sequence of $\bigO{r\log(m/(\varepsilon\delta))}$ random Givens rotations and reflections per block suffices to achieve the $\varepsilon$-subspace embedding property, and that order $r\log(n/\delta)$ steps are necessary for its row norm homogenization. Numerical experiments show the trade-off between the structures and compare them with other widely used sketching matrices such as SparseStack and Gaussian. We show how the number of blocks/processors affects the run time and the accuracy. On a 128-core node, the bd-HRHT kept the accuracy of a Gaussian sketch up to the largest number of blocks we tried, $32$ for the injection and dilation experiments and $64$ for sketch and solve, at a cost between that of the sparse and the Gaussian sketches. The 1D structures lost accuracy once the block size dropped to about $8n$; our bounds on $r$ are sufficient conditions and do not predict this exact threshold. Sparse sketches remained the fastest but were unreliable on matrices with non-uniform leverage scores at small $\ell$. Since the FWHT and the sparse kernels are memory-bound, their parallel efficiency on a single node is limited by the shared memory bandwidth. The random Givens rotations and reflections of the 1D MKW move less data per flop than the FWHT, which makes them an attractive alternative on many-core hardware.

\section*{Declaration of generative AI and AI-assisted technologies in the manuscript preparation process}

During the preparation of this work the authors used Claude and Claude Code in order to assist in the validation of some proofs, generation of plots, data management for the JSON files saved for each experiment, renaming variables across files, reviewing grammar and spelling, and modifying the color palette used so that it is as colorblind friendly as possible. 

In particular, Claude was used to refine the bound on the parameter $N$, reducing it from $N  = \bigO{r^{2}\log(r)}$ to $N  = \bigO{r\log(r)}$. Originally, the 1D MKW didn't include rotations. In numerical experiments we observed that adding rotations reduced the $N$ needed in practice; our analysis does not show that both types of steps are necessary, but it uses the mixture of both types for the sign absorption of \cref{lemma:absorbing_random_signs}. Claude was used to refine the pre-existing analysis by replacing a $\frac{1}{4}$-net argument with the matrix Chernoff bound. Claude was also used to assist in the algebraic calculations of \cref{lemma:bernstein_moment_condition}.

Many of the results in this paper were also formally verified in the Lean~4 proof assistant, using \href{https://mathlib.org/}{Mathlib} and the \href{https://google-deepmind.github.io/formal-papers/}{PaperLib} library. Claude and ChatGPT assisted in writing these formalizations. The verified statements cover the algebraic identities, the counterexamples, the constant and probability bookkeeping of the main theorems, and the matrix Chernoff step in the proof of \cref{theorem:loss_of_orthogonality_1d_mkw}. The external probabilistic results we rely on, such as Gaussian universality and concentration on spheres, were not formalized.

After using these tools, the authors reviewed and edited the code and proofs as needed. The authors take full responsibility for the content of the published article.

\bibliographystyle{siamplain}
\bibliography{references}
\end{document}